\documentclass[11pt]{article}

\usepackage{xspace}
\usepackage{url}
\usepackage{mathtools}
\usepackage{amssymb}
\usepackage{amsthm}
\usepackage{amsmath}
\usepackage{empheq}
\usepackage{latexsym}
\usepackage{enumitem}
\usepackage{graphicx}
\usepackage{eurosym}
\usepackage{dsfont}
\usepackage{appendix}
\usepackage{color} 
\usepackage[unicode]{hyperref}
\usepackage{frcursive}
\usepackage[utf8]{inputenc}
\usepackage[T1]{fontenc}
\usepackage{geometry}
\usepackage{multirow}
\usepackage{todonotes}
\usepackage{lmodern}
\usepackage{anyfontsize} 
\usepackage{stmaryrd}
\usepackage{cleveref}
\usepackage[british]{babel}
\usepackage[english=british]{csquotes}
\usepackage{accents}
\usepackage{bm}
\usepackage{subcaption}
\usepackage{algorithm}
\usepackage{algpseudocode}
\usepackage{tikz}
\usetikzlibrary{arrows.meta}
\definecolor{orange}{rgb}{0.80,0.35,0.00}

\definecolor{red}{rgb}{0.7,0.15,0.15}
\definecolor{green}{rgb}{0,0.5,0}
\definecolor{blue}{rgb}{0,0,0.7}
\definecolor{informationrevision}{rgb}{0.5,0,0.5}
\definecolor{momentrevision}{rgb}{0,0.38,0.23}
\definecolor{proofrevision}{rgb}{0.60,0.20,0.06}
\definecolor{metricrevision}{rgb}{0,0.36,0.48}
\definecolor{eulerrevision}{rgb}{0.06,0.16,0.62}
\definecolor{eulerfiltrationrevision}{rgb}{0.65,0.12,0.12}
\hypersetup{colorlinks, linkcolor={red}, citecolor={green}, urlcolor={blue}}

\allowdisplaybreaks

\usepackage{natbib}
\setcitestyle{numbers,open={[},close={]}}

\makeatletter \@addtoreset{equation}{section}

\newtheorem{theorem}{Theorem}[section]
\newtheorem{assumption}[theorem]{Assumption}
\newtheorem{corollary}[theorem]{Corollary}

\newtheorem{lemma}[theorem]{Lemma}
\newtheorem{proposition}[theorem]{Proposition}

\newtheorem{remark}[theorem]{Remark}

\DeclareUnicodeCharacter{014D}{\=o}
\newcommand{\ba}{\begin{array}}
\newcommand{\ea}{\end{array}}
\newcommand{\be}{\begin{equation}}
\newcommand{\ee}{\end{equation}}
\newcommand{\bea}{\begin{eqnarray}}
\newcommand{\eea}{\end{eqnarray}}
\newcommand{\beaa}{\begin{eqnarray*}}
\newcommand{\eeaa}{\end{eqnarray*}}

\def\dbA{\mathbb{A}}

\def\dbE{\mathbb{E}}
\def\dbF{\mathbb{F}}

\def\dbL{\mathbb{L}}

\def\dbN{\mathbb{N}}
\def\dbP{\mathbb{P}}
\def\dbR{\mathbb{R}}

\def\dbT{\mathbb{T}}
\def\dbQ{\mathbb{Q}}

\def\a{\alpha}

\def\d{\delta}
\def\e{\varepsilon}

\def\l{\lambda}
\def\m{\mu}
\def\n{\nu}
\def\si{\sigma}

\def\th{\theta}
\def\o{\omega}

\def\G{\Gamma}
\def\D{\Delta}

\def\O{\Omega}
\def\cA{{\cal A}}
\def\cB{{\cal B}}

\def\cF{{\cal F}}
\def\cG{{\cal G}}

\def\cK{{\cal K}}
\def\cL{{\cal L}}

\def\cN{{\cal N}}

\def\cP{{\cal P}}
\def\cQ{{\cal Q}}

\def\cS{{\cal S}}

\def\cW{{\cal W}}
\def\cX{{\cal X}}

\def\q{\quad}

\def\qed{ \hfill \vrule width.25cm height.25cm depth0cm\smallskip}

\def\bx{{\boldsymbol{x}}}

\def\bX{{\boldsymbol{X}}}

\def\1{\mathbf{1}}
\def\by{{\boldsymbol{y}}}

\def\bZ{{\mathbf{Z}}}

\def\bH{{\boldsymbol{H}}}

\def\balpha{{\boldsymbol{\alpha}}}
\def\bo{{\boldsymbol{\omega}}}

\begin{document}

\title{Convergence rates for path-dependent mean field control: from discrete to continuous time}
\author{Mathieu Laurière\footnote{Shanghai Center for Data Science; NYU-ECNU Institute of Mathematical Sciences at NYU Shanghai; NYU Shanghai, Shanghai,
People’s Republic of China, mathieu.lauriere@nyu.edu} \quad Mehdi Talbi\footnote{Laboratoire de Probabilités, Statistiques et Modélisation, Université Paris-Cité, France, mtalbi@lpsm.paris}}

\date{}

\maketitle

\begin{abstract}
We establish quantitative convergence rates for finite-population approximations of mean field control problems. We first consider finite-horizon discrete-time problems on an unbounded state space, allowing for common noise and interactions through the joint empirical distribution of states and controls. Under Lipschitz regularity of the mean field value functions and uniform second-moment estimates, we derive explicit error bounds for the $N$-particle value functions. 
We also construct a path-dependent example with an explicit optimal feedback, showing that the dependence of the convergence exponent on the number of time steps is sharp.
 Finally, combining these estimates with a uniform time-discretisation argument, we establish a logarithmic convergence rate for continuous-time path-dependent McKean--Vlasov control problems with uncontrolled and possibly degenerate diffusion.
Numerical experiments illustrate the dependence of the discrete-time
rate on path dimension and the effect of common noise in a controlled
Markovian model.
\end{abstract}

\tableofcontents

\section{Introduction}

Mean field control problems arise as limits of cooperative control problems for large systems of interacting agents, or alternatively as the problem of a central planner controlling a large system of interacting agents. The controls are chosen jointly to optimise a common objective, in contrast with mean field games (introduced by Lasry \& Lions \cite{lasry2007mean} and Huang, Caines \& Malhamé \cite{huang2006large}), where the limiting problem describes the equilibrium of a non-cooperative population. The mean field formulation replaces the empirical distribution of the particles by the law of a representative controlled process, conditional on the common noise when present. A natural question is then to quantify the error of this approximation at the level of the value functions. In this paper, we first study this question in discrete time, allowing for common noise and interactions through the joint distribution of states and controls. We then extend our results to the case of continuous-time control problems, including path-dependent dynamics and rewards.

The qualitative convergence of large population control problems towards their mean field counterparts has been established in fairly general settings. Lacker~\cite{lacker2017limit} develops a limit theory based on controlled martingale problems, including the convergence of nearly optimal controls. Djete, Possama\"i and Tan~\cite{djete2022limit} establish a general convergence result with common noise, together with the equivalence between strong, weak and relaxed formulations. From a partial differential equation perspective, Talbi~\cite{talbi2024finite} proves convergence of finite-dimensional approximations of viscosity solutions on Wasserstein space, with an extension to path-dependent equations. These results provide a qualitative justification of particle approximations, but do not yield a convergence rate.

Quantitative results depend substantially on the regularity and structure of the control problem. On a finite state space, Cecchin~\cite{cecchin2021finite} obtains an $N^{-1/2}$ rate for the value functions without a convexity assumption. For equations on Wasserstein space admitting a sufficiently smooth solution, Germain, Pham and Warin~\cite{germain2022rate} derive an $N^{-1}$ particle approximation error by backward stochastic differential equation techniques. Jackson and Lacker~\cite{jackson2025distributed} obtain sharp quantitative comparisons in a displacement convex setting by studying the difference between full-information and distributed controls. Smoothness of the data does not, however, imply global smoothness of the mean field value function. Building on the regularity analysis of Cardaliaguet and Souganidis~\cite{cardaliaguet2023regularity}, Cardaliaguet, Jackson, Mimikos-Stamatopoulos and Souganidis~\cite{cardaliaguet2026sharp} establish an $N^{-1}$ rate on suitable compact subsets of the region of strong regularity.

Global estimates without assuming a smooth mean field value function have been developed along different lines. Cardaliaguet, Daudin, Jackson and Souganidis~\cite{cardaliaguet2023algebraic} prove an algebraic convergence rate in the presence of idiosyncratic and common noises, using uniform regularity estimates for the particle value functions and concentration inequalities. Daudin, Delarue and Jackson~\cite{daudin2024optimal} obtain more precise rates for non-degenerate Markovian problems on the torus through regularisation of the limiting value function: an $N^{-1/2}$ bound under stronger regularity assumptions on the data, and a bound of order $N^{-2/(3d+6)+\eta}$, for every $\eta>0$, under their Wasserstein-Lipschitz and semiconcavity assumptions. Cecchin, Daudin, Jackson and Martini~\cite{cecchin2025quantitative} extend this regularisation approach to common noise and possibly degenerate, state-dependent idiosyncratic diffusion. An alternative analytic approach, based on infimum and supremum convolutions and viscosity comparison on Wasserstein space, is developed by Bayraktar, Ekren and Zhang~\cite{bayraktar2025convergence}.

More recently, Munoz~\cite{munoz2026optimal} obtains the empirical-measure rates $N^{-1/d}$ for $d\ge3$ and $N^{-1/2}\sqrt{\log N}$ for $d=2$ on the torus, with additive non-degenerate diffusion, a regular uniformly convex control cost and merely Wasserstein-Lipschitz mean field costs. The control-theoretic proof uses repeated optimal-transport recouplings and extends to additive common noise.

In discrete time, Gast and Gaujal~\cite{gast2011discrete} prove finite-horizon optimal-value convergence for populations of finite-state agents. Quantitative comparisons with common noise are developed by Motte and Pham~\cite{motte2022mean,motte2023quantitative}.
 Their quantitative analysis concerns discounted infinite-horizon problems with common noise on compact state and action spaces. The value error is bounded by a power of an empirical-measure error, with an exponent reflecting the regularity of the value function. Their argument already relies on a comparison of the finite-population and mean field Bellman operators. Related path-dependent quantitative results are obtained by Bouchard and Tan~\cite{bouchard2025limit} when only the drift is controlled. 
In their setting, mean field controls are adapted only to the common-noise filtration, and the finite-population controller applies an identical signal to all agents.


We also mention the contribution of Bokanowski, Chassagneux, Li and Reisinger~\cite[Theorems~3.6 and~5.2]{bokanowski2026numerical}, who derive bounds for time discretisation and particle approximation, with a particle exponent depending on the dimension of the discretised path space. Their particle approximation uses the same feedback function for every particle, evaluated at that particle's initial state and past Brownian increments.

Our objective is to obtain finite-horizon estimates on an unbounded state space which remain quantitative when the state is enlarged to include the past trajectory. The main assumptions concern Wasserstein-Lipschitz continuity of the mean field value functions, continuity of the particle values, and uniform second-moment estimates. We do not assume differentiability or semiconcavity of the value functions, nor regularity of optimal feedbacks. A central point is that a propagation-of-chaos estimate for a fixed feedback does not suffice to compare the optimised values: the particle controller may use the information contained in the whole particle system. We address this difficulty directly at the level of the dynamic programming equations.

More precisely, let $p$ be the number of time steps and let
\[
 \mu_{\mathbf x}^{N}:=\frac1N\sum_{i=1}^{N}\delta_{x_i},
 \qquad
 m_2^N(\mathbf x):=\frac1N\sum_{i=1}^{N}|x_i|^2.
\]
In the Markovian setting, under an additional absolute-continuity assumption on the one-step conditional transition laws, Theorem~\ref{thm:1} gives
\begin{equation}\label{eq:intro-markov-rate}
 \bigl|V_0^N(\mathbf x)-V_0(\mu_{\mathbf x}^{N})\bigr|
 \le C\bigl(1+m_2^N(\mathbf x)\bigr)pR_{N,d},
\end{equation}
where $V_0$ and $V_0^N$ denote respectively the value functions of the mean field and the finite population problems, and
\[
 R_{N,d}:=
 \begin{cases}
 N^{-1/2}\bigl(\log(1+N)\bigr)^{1/2},&d=1,\\[1mm]
 N^{-1/2}\bigl(\log(1+N)\bigr)^{3/2},&d=2,\\[1mm]
 N^{-1/d},&d\ge3.
 \end{cases}
\]
The constant $C$ is independent of $N$ and $p$ when the regularity and moment constants are uniform in $p$. The estimate allows common noise and dependence on the joint state-control distribution. 

The proof compares the two one-step optimisation problems at empirical measures. At a configuration with pairwise distinct positions, every particle action vector can be realised by a measurable individual-state feedback on that configuration. Conditionally on the current configuration and the next common-noise increment, the subsequent particle positions are independent, but need not have the same distribution. Their average conditional law coincides with the next mean field law. We therefore adapt the empirical Wasserstein estimates of Fournier and Guillin~\cite{fournier2015rate} to independent, non-identically distributed variables and use the Lipschitz continuity of the mean field value functions to control the one-step error. Iterating this comparison gives the factor $p$ in \eqref{eq:intro-markov-rate}. Continuity then extends the estimate to initial configurations with coinciding positions.

For path-dependent dynamics, the same argument is applied to the stopped processes. The main additional issue is to control the constants in the empirical-measure estimate as the dimension $d(p+1)$ of the discrete path space increases. Using the supremum norm on discrete trajectories and adapting the explicit bounds of Fournier~\cite{fournier2023explicit}, we obtain a constant independent of the number of dates. This yields, in Theorem~\ref{thm:1-NM}, the bound
\[
 \bigl|V_0^N(\boldsymbol\omega)-V_0(\mu_{\boldsymbol\omega}^{N})\bigr|
 \le C\bigl(1+m_2^N(\boldsymbol\omega)\bigr)
        pN^{-1/[d(p+1)]}.
\]
The uniformity of $C$ in $p$ is essential for the continuous-time application, in which the number of dates must increase with $N$.

Section~\ref{subsec:explicit-path-feedback-example} presents a scalar
path-dependent example with an explicit optimal feedback over the full
mean field and particle control classes. For midpoint initial
configurations, the value gap has order \(N^{-1/(p+1)}\) for every
fixed \(p\ge2\), attaining the exponent in Theorem~\ref{thm:1-NM}
when \(d=1\). Section~\ref{sec:numerical-experiments} compares
Monte Carlo estimates of this gap with computable finite-\(N\) bounds
and studies controlled Markovian models with and without common noise.

We finally derive a quantitative continuous-time population bound for path-dependent problems without common noise, with a controlled drift and an uncontrolled, possibly degenerate, diffusion. Under Lipschitz assumptions formulated with the $L^2$-norm on paths and a closedness and convexity condition on the attainable drift-reward pairs, we adapt the mean field time-discretisation argument of~\cite{bokanowski2026numerical} to the particle problem and obtain an error of order $h^{1/4}$ with a constant independent of $N$. 
We show that open-loop controls and suitable randomised feedback controls give the same value functions for the time-discretised problems, and establish the required regularity estimates uniformly in the grid.
Combining these estimates gives an explicit bound in both $N$ and $p$, from which we choose the mesh as a function of the population size. For $h=T/p$, the bound is
\[
 \bigl|V_0^N(\mathbf x)-V_0(\mu_{\mathbf x}^{N})\bigr|
 \le C\bigl(1+m_2^N(\mathbf x)\bigr)
       \left(h^{1/4}+pN^{-1/[d(p+1)]}\right).
\]

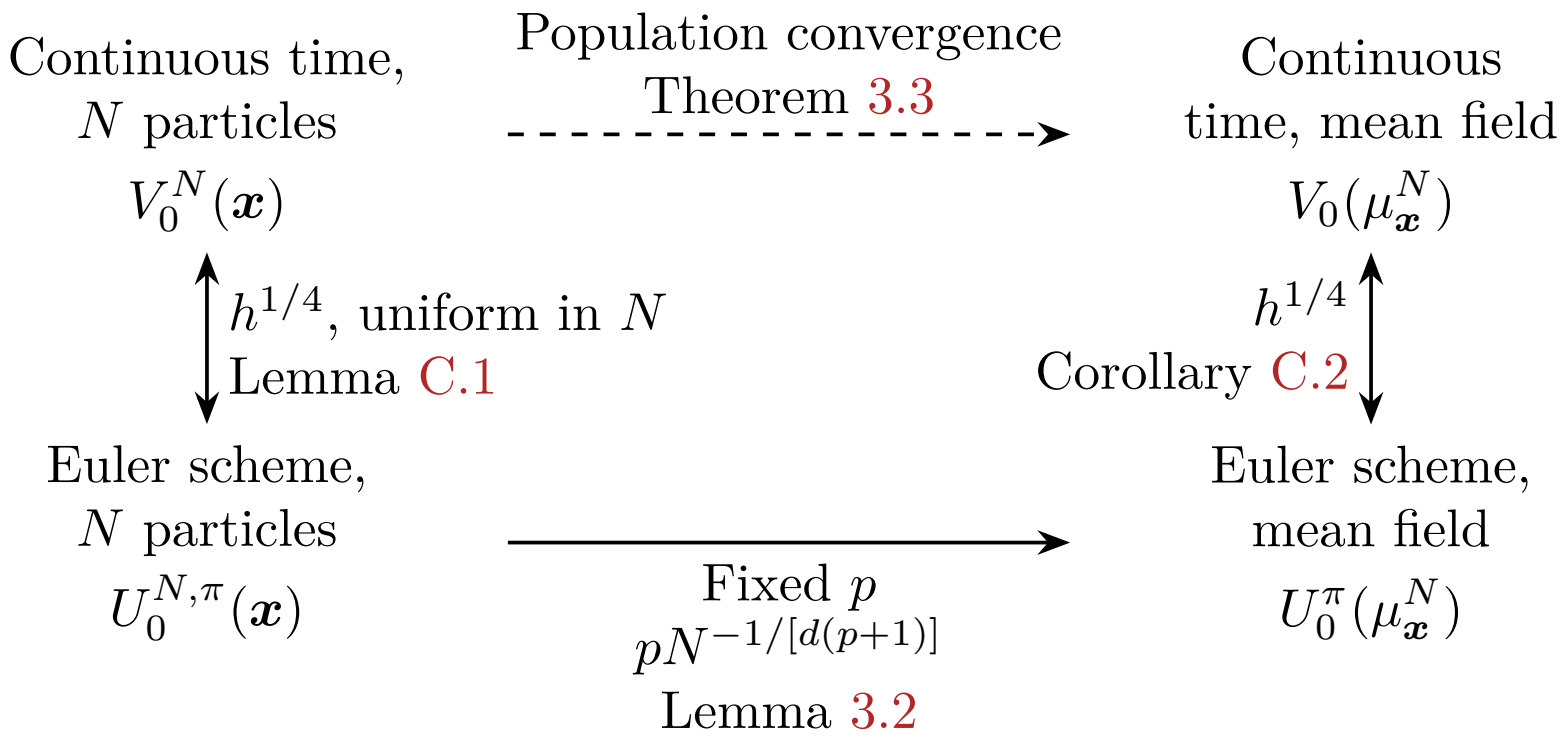
\begin{figure}[htbp]
\centering
\begin{tikzpicture}[
  >=Stealth,
  every node/.style={font=\small},
  every path/.style={draw=black},
  value/.style={align=center,text width=3.7cm},
  line width=0.7pt
]
\node[value] (ctN) at (0,0)
  {Continuous time, $N$ particles\\[3pt]
   $\displaystyle V_0^N(\bx)$};
\node[value] (ctMF) at (7.7,0)
  {Continuous time, mean field\\[3pt]
   $\displaystyle V_0(\mu_\bx^N)$};
\node[value] (dtN) at (0,-2.7)
  {Euler scheme, $N$ particles\\[3pt]
   $\displaystyle U_0^{N,\pi}(\bx)$};
\node[value] (dtMF) at (7.7,-2.7)
  {Euler scheme, mean field\\[3pt]
   $\displaystyle U_0^\pi(\mu_\bx^N)$};

\draw[->,dashed] (ctN.east) --
  node[above,align=center]
  {Population convergence\\Theorem~\ref{thm:uncontrolled-vol-rate}}
  (ctMF.west);
\draw[<->] (ctN.south) --
  node[right,align=left]
  {$h^{1/4}$, uniform in $N$\\Lemma~\ref{lem:filippov-time-discretisation}}
  (dtN.north);
\draw[<->] (ctMF.south) --
  node[left,align=right]
  {$h^{1/4}$\\Corollary~\ref{cor:metric-MF-time-error}}
  (dtMF.north);
\draw[->] (dtN.east) --
  node[below,align=center]
  {Fixed $p$\\$pN^{-1/[d(p+1)]}$\\Lemma~\ref{lem:metric-Euler-values}}
  (dtMF.west);
\end{tikzpicture}
\caption{Comparison of the four optimal values for the path-dependent problem without common noise, with $h=T/p$. Solid arrows give error bounds with the factor $C(1+m_2^N(\bx))$ suppressed, where $C$ is independent of $N$ and $p$. The dashed arrow follows by combining these bounds and choosing $p=p(N)$ so that both error terms vanish.}
\label{fig:population-time-limits}
\end{figure}

Figure~\ref{fig:population-time-limits} summarises the three comparisons leading to this bound. Here $U_0^{N,\pi}$ and $U_0^\pi$ are the value functions of the particle and mean field problems after time discretisation on a uniform grid $\pi$ of step $h=T/p$.

Choosing $p$ of order $\log N/\log\log N$ with a suitable proportionality constant yields
\[
 \bigl|V_0^N(\mathbf x)-V_0(\mu_{\mathbf x}^{N})\bigr|
 \le C\bigl(1+m_2^N(\mathbf x)\bigr)
       \left(\frac{\log\log N}{\log N}\right)^{1/4}
\]
for sufficiently large $N$. This logarithmic estimate reflects the increasing dimension of the discretised path space. We do not claim that it is sharp.

The paper is organised as follows. Section \ref{sec:discrete-time} presents the discrete-time problems and proves the Markovian and path-dependent convergence estimates. Section~\ref{sec:continuous-time} combines our discrete-time rates with time-discretisation error bounds to derive convergence rates for continuous-time problems, including the path-dependent case. Section \ref{sec:numerical-experiments} provides numerical illustrations of the value errors and of the dimension dependence of the empirical path-law approximation. The empirical-measure estimates, the uniform time-discretisation argument, and the randomised Euler formulation are detailed in the appendices.

\textbf{Notations.} 
For a measurable space $E$, we denote by $\dbL^0(E,\dbA)$ the set of
measurable maps from $E$ to $\dbA$. For $q \ge 1$, when $(E, d)$ is a metric space, we denote by $\cP_q(E)$ the $q$-Wasserstein space of probability measures on $E$, endowed with the distance:
$$ \cW_q(\m, \n) := \min_{\dbQ \in \G(\m, \n)} \Big( \int_{E \times E} d^q(x,y) \dbQ(dx,dy)\Big)^{1/q},$$
with $\G(\m, \n)$ the set of couplings of $\m$ and $\n$. Given $\bx := (x_1, \dots, x_N) \in E^N$, we denote by $\mu_{\bx}^N$ the empirical measure on $E$ defined by $\mu_\bx^N := \frac{1}{N} \sum_{k=1}^N \d_{x_k}$. 

\section{Convergence rate for the discrete time problem}\label{sec:discrete-time}

\subsection{The mean field control problem in discrete time}

We fix a finite time horizon $p \in \dbN^*$ and a probability space $(\O, \cF, \dbP)$, endowed with a filtration $\dbF := (\cF_n)_{n \in [p]}$. Let $\{ \e_n \}_{n \in [p]^*}$ and $\{ \e_n^0 \}_{n \in [p]^*}$ be two independent sequences of i.i.d.\ random variables adapted to $\dbF$ and such that $(\e_{n+1}, \e_{n+1}^0)$ is independent of $\mathcal{F}_n$ for all $n \in [p-1]$. We denote by $\lambda_\e$ the common distribution of the $\e_n$, $n \in [p]^*$.

Given $F : [p] \times \dbR^d \times \cP_1(\dbR^d \times \dbA) \times \dbA \times \dbR^K \times \dbR^{K'} \to \dbR^d$, we define the controlled process $X^\alpha : [p] \times \O \to \dbR^d$ by the dynamics:
\begin{eqnarray}\label{MF-dynamics}
	X_{n+1}^\a = F_n(X_n^\a, \n_n^{0,\a}, \a_n,  \e_{n+1}, \e_{n+1}^0), \q  \n_n^{0,\a} :=  \dbP \circ (X_n^\a, \alpha_n | \cF^0_n)^{-1},
\end{eqnarray}

where $X_0\in\dbL^2(\O,\cF_0,\dbP)$, and $\cF_n^0:=\sigma(\e_1^0,\ldots,\e_n^0),
    \cF_0^0:=\{\emptyset,\O\}$.
We also introduce:
\[
    \m_n^{0,\alpha}:=\dbP\circ(X_n^\alpha\mid\cF_n^0)^{-1},
    \qquad n\in[p].
\]
We denote by $\cA$ the class of closed-loop controls of the form
\[
    \alpha_n=a_n(X_n^\alpha,\m_n^{0,\alpha}),\qquad
    a_n:\dbR^d\times\cP_1(\dbR^d)\longrightarrow\dbA,
    \qquad n\in[p-1].
\]
The law $\m_n^{0,\alpha}$ is determined by the controls up to time $n-1$;
it is therefore available before the choice of $\alpha_n$.

Given Borel maps $f_n:\dbR^d\times\cP_1(\dbR^d\times\dbA)
\times\dbA\to\dbR$, $n\in[p-1]$, and
$g:\cP_1(\dbR^d)\to\dbR$, we consider the control problem
\begin{equation}\label{stopping-pb}
 V_n(\mu):=\sup_{\alpha\in\cA}\dbE\left[
 \sum_{k=n}^{p-1}f_k(X_k^\alpha,\nu_k^{0,\alpha},\alpha_k)
 +g(\mu_p^{0,\alpha})\right],
 \qquad \mu_n^{0,\alpha}=\mu\quad\mbox{a.s.}
\end{equation}
The running rewards are assumed integrable under admissible controls,
and all value functions considered below are finite. 
\\
\paragraph*{Dynamic programming principle.}
We justify the existence of a dynamic programming principle for the control problem \eqref{stopping-pb}.
 Observe that the control problem \eqref{stopping-pb} can be rewritten as the standard finite-horizon Markov Decision Process (MDP) problem:
\begin{equation}\label{MDP-pb}
V_0(\m_0^\nu) = \sup_{ (\n_0, \dots, \n_{p-1})} \dbE \left[\sum_{k=0}^{p-1} r_k(\n_k) + g(\mu_p^\nu) \right],
\end{equation}
with state process $\mu^\nu$ driven by:
 \bea\label{defPhi}
 \mu_{n+1}^\n &=& \Big( (x,a,z) \mapsto F_n(x, \n_n, a, z, \e_{n+1}^0) \Big)_\#( \nu_n(dx, da) \otimes \l_\e(dz)) \nonumber \\ 
 &=:& \Phi_n(\n_n, \e_{n+1}^0),
 \eea
 actions $\nu_n \in \G(\mu^\n_n)$, where $\G(\mu) := \{ (\operatorname{Id}, a(\cdot, \mu))_\# \mu : a \in \dbL^0(\dbR^d \times \cP_1(\dbR^d),\dbA)\}$, and 
\[
    r_n(\nu)
    :=
    \int_{\dbR^d\times\dbA}
        f_n(x,\nu,a)\,\nu(dx,da).
\]
Then, under standard measurability and integrability assumptions, we have the Bellman equation for the MDP problem:
\[
    V_n(\mu)
    =
    \sup_{\nu\in\Gamma(\mu)}
    \left\{
        r_n(\nu)
        +
        \dbE\!\left[
            V_{n+1}\!\left(
                \Phi_n(\nu,\varepsilon_{n+1}^0)
            \right)
        \right]
    \right\}.
\]
By definition of $\G(\m)$, this yields immediately the dynamic programming principle:
\begin{equation}\label{DPP}
V_n(\m) = \sup_{a \in \dbL^0(\dbR^d \times \cP_1(\dbR^d),\dbA)} \dbE\Big[ f_n(X_n^\a, \n_n^\a, a(X_n, \m)) + V_{n+1}(\Phi_n(\n_n^\a, \e^0)) | X_n^\a, \e^0_\cdot \Big],
\end{equation}
where $\n_n^\a = \dbP \circ \big(X_n^\a, a(X_n^\a, \m) \mid \e^0\big)^{-1}$.

\subsection{The \texorpdfstring{$N$}{N}-particle problem in discrete time}

For $N \in \dbN^*$, we define the $N$-particle problem:
\begin{equation}\label{stopping-pb-N}
\begin{aligned}
 V_n^N(\bx):=\sup_{\balpha\in\cA_N}\dbE\Bigg[
 &\frac1N\sum_{i=1}^N\sum_{k=n}^{p-1}
 f_k\big(X_k^{i,\balpha},\mu_{(\bX_k^{\balpha},\balpha_k)}^N,
             \alpha_k^i\big)
 +g(\mu_{\bX_p^{\balpha}}^N)\Bigg],
\end{aligned}
\end{equation}
where $\bX^\balpha := (X^{\balpha, 1}, \dots, X^{\balpha,N})$ is a solution to:
\begin{eqnarray}\label{N-dynamics}
	X_{m+1}^{\balpha, j} = F_m(X_m^{\balpha, j}, \m_{(\bX_m^\balpha, \balpha_m)}^N, \a_m^j, \e_{m+1}^j, \e_{m+1}^0), \q \bX_n^{\balpha}=\bx.
\end{eqnarray}
with $(\e^j)_{j\in[N]^*}$ i.i.d.\ copies of $\e$, independent of the
common-noise sequence. Denote by $\cA_N$ the set of Markovian feedback controls
\[
    \balpha_n=\boldsymbol a_n(\bX_n^{\balpha}),\qquad
    \boldsymbol a_n:(\dbR^d)^N\longrightarrow\dbA^N
    \quad\mbox{measurable},\qquad n\in[p-1].
\]

\subsection{Convergence rate}

\begin{assumption}\label{assum:thm1}
	{\rm (i)} $\bx \mapsto V_0^N(\bx)$ is continuous, and there exists a constant $L$ such that:
	$$ \sup_{n \in [p]} |V_n(\m) - V_n(\n)| \le L\cW_1(\m, \n) \q \mbox{for all} \ \m, \n \in \cP_1(\dbR^d). $$
    {\rm (ii)} There exists a constant $C\ge0$, independent of $N$ and $p$,
    such that, for every $N\ge1$ and $\bx\in(\dbR^d)^N$,
    \[
        \sup_{\balpha\in\cA_N}\frac1N\sum_{k=1}^N
        \dbE\Big[\sup_{n\in[p]}|X_n^{k,\balpha}|^2\Big]
        \le C\big(1+m_2^N(\bx)\big),
    \]
    where $m_2^N(\bx):=N^{-1}\sum_{k=1}^N|x_k|^2$ and the particle system
    starts from $\bX_0^{\balpha}=\bx$. \\
	  {\rm (iii) } For every $n$, every $(x,\mu,a,z)$, the law of $F_n(x,\mu,a,\cdot,z)_\# \lambda_\e$ is absolutely continuous with respect to the Lebesgue measure on $\mathbb R^d$.
\end{assumption}
\begin{theorem}\label{thm:1}
	Let Assumption \ref{assum:thm1} hold. Then we have, for some constant $C \ge 0$:
	$$ | V_0(\m^N_{\bx}) - V_0^N(\bx) | \le C(1+m_2^N(\bx))pR_N, \q \mbox{for all} \ \bx \in (\dbR^d)^N, $$
	where:
	\begin{eqnarray*}
		R_N := \left\{\begin{array}{ll}
			N^{-1/2}(\log(1+N))^{1/2} \quad & \mbox{if} \ d = 1, \\[1mm]
			N^{-1/2}(\log(1+N))^{3/2} \quad & \mbox{if} \ d = 2, \\[1mm]
			N^{-1/d} \quad                  & \mbox{if} \ d \ge 3.
		\end{array}\right.
	\end{eqnarray*}
\end{theorem}
\proof
We write the proof for $f_n=0$ to simplify the notation. Let us fix $\bx = (x_1, \dots, x_N) \in (\dbR^d)^N$. 
\textit{Step 1:} We first assume that
$\bx\in\mathbb X_{\neq}^N:=\{\by\in(\dbR^d)^N:y_i\neq y_j
\text{ for all }i\neq j\}$.
For each $\balpha\in\cA_N$, we consider the particle system
\eqref{N-dynamics} starting from $\bX_0^{\balpha}=\bx$.
Conditionally on $\sigma(\bX_n^{\balpha})\vee\cF_{n+1}^0$, the
positions at time $n+1$ are independent and their laws are absolutely
continuous by Assumption \ref{assum:thm1}{\rm (iii)}, implying that
these positions coincide with probability zero. Thus,
$\bX_n^{\balpha}\in\mathbb X_{\neq}^N$ almost surely for all $n\in[p]$.

Now, for all $n \in [p]$ and $\by \in (\dbR^d)^N$, we define
$$ 
    \D_n^N(\by) := | V_n(\m^N_{\by}) - V_n^N(\by) |, 
$$
where $V_n$ and $V_n^N$ respectively correspond to the value functions \eqref{stopping-pb} and \eqref{stopping-pb-N} starting from time $n$. 
Let $n\in[p-1]$, and let $\balpha$ be an arbitrary admissible control
prefix up to time $n-1$. For $\boldsymbol{a} \in \dbA^N$, we denote by $\balpha\oplus_n\boldsymbol a$ the process defined on $[n] \times \O$ by $(\balpha\oplus_n\boldsymbol a)_m = \balpha_m \1_{m \le n-1} + \boldsymbol a\1_{m = n}$. We also set:
\[
    \cG_{n+1}^{\balpha}:=\sigma(\bX_n^{\balpha})\vee\cF_{n+1}^0.
\]

Recall also the map $\Phi_n$ defined in \eqref{defPhi}. By \eqref{DPP} and the classical dynamic programming principle for \eqref{stopping-pb-N}, we have:
\begin{align}\label{DPP1}
    \D_n^N(\bX_n^{\balpha})
    =\Bigg|{}&\sup_{a\in\dbL^0(\dbR^d\times\cP_1(\dbR^d),\dbA)}\dbE\Big[
        V_{n+1}\big(\Phi_n(\n_n^a,\e_{n+1}^0)\big)
        \,\Big|\,\bX_n^{\balpha}\Big]\nonumber\\
    &-\sup_{\boldsymbol a\in\dbA^N}\dbE\Big[
        V_{n+1}^N\big(\bX_{n+1}^{\balpha\oplus_n\boldsymbol a}\big)
        \,\Big|\,\bX_n^{\balpha}\Big]\Bigg|,
\end{align}
with, for $a\in\dbL^0(\dbR^d \times \cP_1(\dbR^d),\dbA)$, $\n_n^a := \big(\operatorname{Id},a(\cdot,\m_{\bX_n^\balpha}^N)\big)_\#\m_{\bX_n^{\balpha}}^N$. We also write: $$\boldsymbol a(\by):=(a(y_1, \m_\by^N),\ldots,a(y_N, \m_\by^N)).$$ Then:
\[
    \n_n^a
    =\frac1N\sum_{k=1}^N\delta_{(X_n^{k,\balpha},a(X_n^{k,\balpha}, \m_{\bX_n^\balpha}^N))},
\]
and the definition of $\Phi_n$ gives
\[
    \Phi_n(\n_n^a,\e_{n+1}^0)
    =\frac1N\sum_{k=1}^N\dbP\circ\Big(
       X_{n+1}^{k,\balpha\oplus_n\boldsymbol a(\bX_n^{\balpha})}
       \,\Big|\,\cG_{n+1}^{\balpha}\Big)^{-1}.
\]
Since $\bX_n^{\balpha}\in\mathbb X_{\neq}^N$ almost surely, every
vector $(a_1,\ldots,a_N)\in\dbA^N$ can be realised, at each fixed
configuration, by setting $a(X_n^{k,\balpha}, \m_{\bX_n^{\balpha}}^N)=a_k$. Hence, setting
\[
    \m_{n+1}^{0,\balpha,\boldsymbol a}
    :=\frac1N\sum_{k=1}^N\dbP\circ\Big(
       X_{n+1}^{k,\balpha\oplus_n\boldsymbol a}
       \,\Big|\,\cG_{n+1}^{\balpha}\Big)^{-1},
\]
we may unify the two suprema in \eqref{DPP1} and obtain:

\begin{align*}
    \D_n^N(\bX_n^{\balpha})
    &\le \sup_{\boldsymbol a\in\dbA^N}\dbE\Big[
       \big|V_{n+1}(\m_{n+1}^{0,\balpha,\boldsymbol a})
       -V_{n+1}^N(\bX_{n+1}^{\balpha\oplus_n\boldsymbol a})\big|
       \,\Big|\,\bX_n^{\balpha}\Big]\\
    &\le \sup_{\boldsymbol a\in\dbA^N}\dbE\Big[
       L\cW_1\big(\m_{n+1}^{0,\balpha,\boldsymbol a},
                     \m_{\bX_{n+1}^{\balpha\oplus_n\boldsymbol a}}^N\big)
       +\D_{n+1}^N(\bX_{n+1}^{\balpha\oplus_n\boldsymbol a})
       \,\Big|\,\bX_n^{\balpha}\Big],
\end{align*}
where we used Assumption \ref{assum:thm1}{\rm (i)}.
Conditionally on $\cG_{n+1}^{\balpha}$, the next particle positions
are independent, with average conditional law
$\m_{n+1}^{0,\balpha,\boldsymbol a}$. Applying
the second-moment estimate
\eqref{eq:FG-second-moment} of Lemma \ref{lem:FG}, with $q=1$ and $q'=2$,
and then the tower property, gives
\begin{align}\label{one-step-M}
    \D_n^N(\bX_n^{\balpha})
    \le \sup_{\boldsymbol a\in\dbA^N}\dbE\Big[
       C M_2^{1/2}(\m_{n+1}^{0,\balpha,\boldsymbol a})R_N
       +\D_{n+1}^N(\bX_{n+1}^{\balpha\oplus_n\boldsymbol a})
       \,\Big|\,\bX_n^{\balpha}\Big],
\end{align}
where:
$$
    M_2(\m_{n+1}^{0,\balpha,\boldsymbol a}) := \int_{\dbR^d}|x|^2\m_{n+1}^{0,\balpha,\boldsymbol a}(dx)=\frac1N\sum_{k=1}^N\dbE\Big[
        |X_{n+1}^{k,\balpha\oplus_n\boldsymbol a}|^2
        \,\Big|\,\cG_{n+1}^{\balpha}\Big].
$$
Fix now $\delta>0$. Let
$\boldsymbol a_n^\delta:(\dbR^d)^N\to\dbA^N$ be a measurable map which is
$\delta/p$-optimal for the entire supremum in \eqref{one-step-M}.
Write $\boldsymbol a^\delta:=\boldsymbol a_n^\delta(\bX_n^{\balpha})$.
 Taking expectations, we obtain
\begin{align*}
    \dbE\big[\D_n^N(\bX_n^{\balpha})\big]
    \le CR_N\dbE\big[
        M_2^{1/2}(\m_{n+1}^{0,\balpha,\boldsymbol a^\delta})\big]+\dbE\big[\D_{n+1}^N(
        \bX_{n+1}^{\balpha\oplus_n\boldsymbol a^\delta})\big]
        +\frac\delta p.
\end{align*}
By Jensen's inequality, the tower property, and
Assumption \ref{assum:thm1}{\rm (ii)}, we obtain:
\begin{align*}
    \dbE\big[M_2^{1/2}(
        \m_{n+1}^{0,\balpha,\boldsymbol a^\delta})\big]
    &\le \left(\frac1N\sum_{k=1}^N\dbE\big[
       |X_{n+1}^{k,\balpha\oplus_n\boldsymbol a^\delta}|^2\big]
       \right)^{1/2}\\
    &\le C\big(1+m_2^N(\bx)\big)^{1/2}
     \le C\big(1+m_2^N(\bx)\big).
\end{align*}
where $C$ denotes in each inequality a generic nonnegative constant, independent of $p$ and $N$. Therefore,
\begin{align}\label{iteration-M}
    \dbE\big[\D_n^N(\bX_n^{\balpha})\big]
    \le C\big(1+m_2^N(\bx)\big)R_N
       +\dbE\big[\D_{n+1}^N(
          \bX_{n+1}^{\balpha\oplus_n\boldsymbol a^\delta})\big]
       +\frac\delta p.
\end{align}
Iterating this construction, and
observing that $\D_p^N=0$, we obtain by backward induction:
\[
    \D_0^N(\bx)
    \le C\big(1+m_2^N(\bx)\big)pR_N
       +\sum_{n=0}^{p-1}\frac\delta p
    =C\big(1+m_2^N(\bx)\big)pR_N+\delta.
\]
Letting $\delta\to0$ yields
\[
    \D_0^N(\bx)\le C\big(1+m_2^N(\bx)\big)pR_N.
\]

\textit{ Step 2:} We now assume $\bx \notin \mathbb{X}_{\neq}^N$. Then, for $\eta$ arbitrarily small, we may construct $\bx^\eta$ such that $\bx^\eta \in \mathbb{X}_{\neq}^N$ and $| \bx - \bx^\eta | \le \eta$. Then, applying the result of Step 1, we have:
$$ \D_0^N(\bx^\eta) \le C(1+ m_2^N(\bx^\eta))pR_N.  $$
Letting $\eta\to0$ gives the desired inequality, as $m_2^N$ and $V_0^N$
are continuous, while
$\cW_1(\m_{\bx^\eta}^N,\m_{\bx}^N)
\le N^{-1}\sum_{k=1}^N|x_k^\eta-x_k|\to0$
and $V_0$ is Lipschitz by Assumption \ref{assum:thm1}{\rm (i)}.
 
\qed

\subsection{Extension to the path-dependent case}

We now extend our results to the case where the controlled dynamics are not Markovian.
For \(n\in[p]\), set
\[
	E_n := (\dbR^d)^{n+1}, \qquad
	|\omega|_{\infty,n}:=\max_{0\le k\le n}|\omega_k|.
\]
Denote by $\cW_{1,\infty,n}$ the Wasserstein distance induced by
$|\cdot|_{\infty,n}$ and, for $m\in\cP_2(E_n)$, set
\[
    M_{2,\infty,n}(m):=\int_{E_n}|\omega|_{\infty,n}^2m(d\omega).
\]
For \(\boldsymbol\omega=(\omega^1,\ldots,\omega^N)\in E_n^N\), define
\[
    m_2^N(\boldsymbol\omega):=\frac1N\sum_{k=1}^N|\omega^k|_{\infty,n}^2
    =M_{2,\infty,n}(\m_{\boldsymbol\omega}^N).
\]
We also set
\[
	E_{n,\neq}^N
	:=
	\Big\{
	(\omega^1,\ldots,\omega^N)\in E_n^N:
	\omega^i\neq \omega^j \ \mbox{for all } i\neq j
	\Big\}.
\]
For every $n \in [p-1]$, let $F_n:E_n\times\cP_1(E_n \times \dbA)\times\dbA\times\dbR^K\times\dbR^{K'} \to\dbR^d$.
Let $X^\a$ be defined by the dynamics:
\begin{equation}\label{MF-dynamics-NM}
	X_{n+1}^\a = F_n(X_{\cdot \wedge n}^\a, \n_n^{0,\a}, \a_n,  \e_{n+1}, \e^0_{n+1}), \q \n_n^{0,\a} = \dbP \circ (X_{\cdot \wedge n}^\a, \a_n | \e^0_\cdot)^{-1},
\end{equation}
where $X_0\in\dbL^2(\O,\cF_0,\dbP)$. Also set:
\[
    m_n^{0,\alpha}:=\dbP\circ(X_{\cdot\wedge n}^\alpha\mid\e^0)^{-1},
    \qquad n\in[p].
\]
In this subsection, $\cA$ denotes the class of feedback controls:
\[
    \alpha_n=a_n(X_{\cdot\wedge n}^\alpha,m_n^{0,\alpha}),\qquad
    a_n:E_n\times\cP_1(E_n)\longrightarrow\dbA,
    \qquad n\in[p-1].
\]

Given Borel running rewards
$f_k:E_k\times\cP_1(E_k\times\dbA)\times\dbA\to\dbR$
and $g:\cP_1(E_p)\to\dbR$, the value function of the path-dependent mean field control problem is
\begin{equation}\label{stopping-pb-NM}
 V_n(m):=\sup_{\alpha\in\cA}\dbE\left[
 \sum_{k=n}^{p-1}f_k(X_{\cdot\wedge k}^\alpha,
                         \nu_k^{0,\alpha},\alpha_k)
 +g(m_p^{0,\alpha})\right],
 \qquad m_n^{0,\alpha}=m\quad\mbox{a.s.}
\end{equation}

For $a\in\dbL^0(E_n \times \cP_1(E_n),\dbA)$, let
\begin{align*}
    &\nu^{m,a}:=\big(\operatorname{Id},a(\cdot, m)\big)_\#m,\\
    &\Phi_n(\n^{m,a},z^0)
    := \Big( (\o, a, z) \mapsto \o \oplus_{n+1} F_n(\o, \nu^{m,a}, a, z, z^0) \Big)_\# (\nu^{m,a}(d\o, da) \otimes \l_\e(dz)),
\end{align*}
where 
$\omega\oplus_{n+1} x:=(\omega_0,\ldots,\omega_n,x)\in E_{n+1}$ for
$\omega\in E_n$. Therefore:
\[
    m_{n+1}^{0,\alpha}
    =\Phi_n\big(\n^{m,a},\e_{n+1}^0\big),
\]
and, as in the Markovian case, the following dynamic programming principle holds:
\begin{equation}\label{path-dep-DPP}
    V_n(m) = \sup_{a \in \dbL^0(E_n \times \cP_1(E_n),\dbA)} \dbE\Big[ f_n(X_{\cdot \wedge n}^\a, \n^{m,a}, a(X_{\cdot \wedge n}, m)) + V_{n+1}(\Phi_n(\n^{m,a}, \e^0)) | X_{\cdot \wedge n}^\a, \e^0_\cdot \Big].
\end{equation}

Again, we define the corresponding $N$-particle problem:
\begin{equation}\label{stopping-pb-N-NM}
\begin{aligned}
 V_n^N(\bo):=\sup_{\balpha\in\cA_N}\dbE\Bigg[
 &\frac1N\sum_{i=1}^N\sum_{k=n}^{p-1}
 f_k\big(X_{\cdot\wedge k}^{i,\balpha},
        \m_{(\bX_{\cdot\wedge k}^{\balpha},\balpha_k)}^N,\alpha_k^i\big)
 +g(\m_{\bX_\cdot^{\balpha}}^N)\Bigg]
\end{aligned}
\end{equation}
where $\bX^\balpha := (X^{\balpha, 1}, \dots, X^{\balpha,N})$ is a solution to:
\begin{eqnarray}\label{N-dynamics-NM}
	X_{t+1}^{\balpha, j} = F_t(X_{\cdot \wedge t}^{\balpha, j}, \m_{(\bX_{\cdot \wedge t}^\balpha, \balpha_t)}^N, \a_t^j, \e_{t+1}^j, \e_{t+1}^0), \q \bX_{\cdot\wedge n}^{\balpha}=\bo.
\end{eqnarray}
with \((\e^j)_{j \in [N]^*}\) i.i.d.\ copies of \(\e\). Again, \(\cA_N\) is the set of closed-loop controls: for each \(n\), \(\balpha_n=\boldsymbol a_n(\bX_{\cdot\wedge n}^{\balpha})\), where \(\boldsymbol a_n:E_n^N\to\dbA^N\) is measurable. 

\begin{assumption}\label{assum:thm1-NM}
    {\rm (i)} $\bo\mapsto V_0^N(\bo)$ is continuous, and there exists a constant $L$ such that:
    \[
        |V_n(m)-V_n(m')|\le L\cW_{1,\infty,n}(m,m')
        \quad\text{for all }n\in[p],\ m,m'\in\cP_1(E_n).
    \]
    {\rm (ii)} There exists a constant $C\ge0$, independent of $N$ and $p$,
    such that, for every $n\in[p]$, $N\ge1$ and
    $\bo=(\omega^1,\ldots,\omega^N)\in E_n^N$,
    \[
        \sup_{\balpha\in\cA_N}\frac1N\sum_{k=1}^N
        \dbE\Big[|X_{\cdot}^{k,\balpha}|_{\infty,p}^2\Big]
        \le C\big(1+m_2^N(\bo)\big),
    \]
    with $\bX_{\cdot\wedge n}^{\balpha}=\bo$.
\end{assumption}
Note that no absolute-continuity assumption is needed here: distinct stopped
paths remain distinct after extension, even if their current
positions coincide.

We now present our convergence rate for the discrete time non-Markovian problem. We assume without loss of generality that $p \ge 2$.
\begin{theorem}\label{thm:1-NM}
	Let Assumption \ref{assum:thm1-NM} hold. Then we have, for some constant $C \ge 0$,
    for all $\bo\in E_0^N$:
	$$
		| V_0(m^N_{\bo}) - V_0^N(\bo) | \le C(1+m_2^N(\bo))pN^{-\frac{1}{d(p+1)}}.
	$$
\end{theorem}
\proof
As in the proof of Theorem~\ref{thm:1}, we write the argument for
$f_k=0$. 
We fix \(\bo=(\omega^1,\ldots,\omega^N)\in E_{0,\neq}^N\). For every
\(n\in[p]\) and every \(\widetilde\bo\in E_n^N\), we define
\[
	\D_n^N(\widetilde\bo)
	:=
	\big|V_n(\m_{\widetilde\bo}^N)-V_n^N(\widetilde\bo)\big|.
\]
For any particle control \(\balpha\in\cA_N\), we consider the particle
system starting from \(\bX_{\cdot\wedge0}^{\balpha}=\bo\). Since the initial paths
\(\omega^1,\ldots,\omega^N\) are pairwise distinct, we have $\bX_{\cdot\wedge n}^{\balpha}\in E_{n,\neq}^N$ for all $n\in[p],$
almost surely, as two distinct paths in \(E_n\) remain distinct after being
extended to paths in \(E_{n+1}\).

Let \(n\in[p-1]\), and let \(\balpha\) be an arbitrary admissible control
prefix up to time \(n-1\).
Set
\[
    \cG_{n+1}^{\balpha}
    :=\sigma(\bX_{\cdot\wedge n}^{\balpha})\vee\cF_{n+1}^0.
\]
By \eqref{path-dep-DPP} and the classical dynamic programming principle for \eqref{stopping-pb-N-NM}, we have:
\begin{align}\label{DPP1-NM}
    \D_n^N\big(\bX_{\cdot\wedge n}^{\balpha}\big)
    =\Bigg|{}\sup_{a\in\dbL^0(E_n\times\cP_1(E_n),\dbA)}\dbE\Big[
        V_{n+1}\big(\Phi_n(\n_n^a,\e_{n+1}^0)\big)
        \,\Big|\,\bX_{\cdot\wedge n}^{\balpha}\Big]-\sup_{\boldsymbol a\in\dbA^N}\dbE\Big[
        V_{n+1}^N\big(
            \bX_{\cdot\wedge n+1}^{\balpha\oplus_n\boldsymbol a}\big)
        \,\Big|\,\bX_{\cdot\wedge n}^{\balpha}\Big]\Bigg|,
\end{align}
where $\nu_n^a := \big(\operatorname{Id},a(\cdot, \m_{\bX_{\cdot\wedge n}}^N)\big)_\#\m_{\bX_{\cdot\wedge n}^{\balpha}}^N$.
For $a\in\dbL^0(E_n \times \cP_1(E_n),\dbA)$, set
\[
    \boldsymbol a(\boldsymbol\omega):=(a(\omega^1, \m_{\bo}^N),\ldots,a(\omega^N, \m_{\bo}^N)).
\]
Then
\[
    \n_n^a
    =\frac1N\sum_{k=1}^N
      \delta_{(X_{\cdot\wedge n}^{k,\balpha},
                     a(X_{\cdot\wedge n}^{k,\balpha},\m_{\bX_{\cdot\wedge n}}^N ))},
\]
and
\[
    \Phi_n(\n_n^a,\e_{n+1}^0)
    =\frac1N\sum_{k=1}^N\dbP\circ\Big(
       X_{\cdot\wedge n+1}^{k,\balpha\oplus_n
                           \boldsymbol a(\bX_{\cdot\wedge n}^{\balpha})}
       \,\Big|\,\cG_{n+1}^{\balpha}\Big)^{-1}.
\]
Since $\bX_{\cdot\wedge n}^{\balpha}\in E_{n,\neq}^N$ almost surely,
any prescribed vector of actions can be realised by a measurable $a$
on the finite set of distinct stopped paths. Thus, at each time $n$, the two action sets in \eqref{DPP1-NM} may be
identified. For
$\boldsymbol a\in\dbA^N$, we write
\[
    m_{n+1}^{0,\balpha,\boldsymbol a}
    :=\frac1N\sum_{k=1}^N\dbP\circ\Big(
       X_{\cdot\wedge n+1}^{k,\balpha\oplus_n\boldsymbol a}
       \,\Big|\,\cG_{n+1}^{\balpha}\Big)^{-1}.
\]

It then follows from \eqref{DPP1-NM} that
\begin{align*}
	\D_n^N\big(\bX_{\cdot\wedge n}^{\balpha}\big)
	\le{}&
	\sup_{\boldsymbol a\in\dbA^N}
	\dbE\Bigg[
	\Big|
	V_{n+1}\big(m_{n+1}^{0,\balpha,\boldsymbol a}\big)
	-
	V_{n+1}^N\big(
	\bX_{\cdot\wedge n+1}^{\balpha\oplus_n\boldsymbol a}
	\big)
	\Big|
	\,\Big|\,
	\bX_{\cdot\wedge n}^{\balpha}
	\Bigg]
	\\
	\le{}&
	\sup_{\boldsymbol a\in\dbA^N}
	\dbE\Bigg[
	L\cW_{1,\infty,n+1}\Big(
		m_{n+1}^{0,\balpha,\boldsymbol a},
		m_{\bX_{\cdot\wedge n+1}^{\balpha\oplus_n\boldsymbol a}}^N
	\Big)
	+
	\D_{n+1}^N\big(
	\bX_{\cdot\wedge n+1}^{\balpha\oplus_n\boldsymbol a}
	\big)
	\,\Big|\,
	\bX_{\cdot\wedge n}^{\balpha}
	\Bigg].
\end{align*}
Set $R_N:=N^{-\frac1{d(p+1)}}$.
By Assumption \ref{assum:thm1-NM}{\rm (i)} and Lemma
\ref{lem:FG-path-uniform}, applied conditionally on
\(\cG_{n+1}^{\balpha}\),
we obtain
\begin{align}\label{one-step-NM}
	\D_n^N\big(\bX_{\cdot\wedge n}^{\balpha}\big)
	\le
	\sup_{\boldsymbol a\in\dbA^N}
	\dbE\Bigg[{}
	&C
    M_{2,\infty,n+1}^{1/2}
    \big(m_{n+1}^{0,\balpha,\boldsymbol a}\big)R_N+
	\D_{n+1}^N\big(
	\bX_{\cdot\wedge n+1}^{\balpha\oplus_n\boldsymbol a}
	\big)
	\,\Big|\,
	\bX_{\cdot\wedge n}^{\balpha}
	\Bigg],
\end{align}
 where we used the fact that the
constant-extension map
\[
 \iota_{n+1,p}(\omega_0,\ldots,\omega_{n+1})
 :=(\omega_0,\ldots,\omega_{n+1},\omega_{n+1},\ldots,\omega_{n+1})
\]
is an isometry from $(E_{n+1},|\cdot|_{\infty,n+1})$ into
$(E_p,|\cdot|_{\infty,p})$. Lemma \ref{lem:FG-path-uniform}, applied to
the push-forward conditional laws under $\iota_{n+1,p}$, therefore gives
the rate $N^{-1/[d(p+1)]}$ with a constant depending only on the physical
dimension $d$. Moreover,
\[
    M_{2,\infty,p}\big((\iota_{n+1,p})_\#m\big)
    =M_{2,\infty,n+1}(m),
    \qquad m\in\cP_2(E_{n+1}),
\]
so the moment appearing in Lemma \ref{lem:FG-path-uniform} is exactly the
one associated with $|\cdot|_{\infty,n+1}$. In particular, the constant
$C$ in \eqref{one-step-NM} is independent of $p$.

Thus,
\begin{align*}
    M_{2,\infty,n+1}(m_{n+1}^{0,\balpha,\boldsymbol a})
    &=\int_{E_{n+1}}|\omega|_{\infty,n+1}^2
       m_{n+1}^{0,\balpha,\boldsymbol a}(d\omega)\\
    &=\frac1N\sum_{k=1}^N\dbE\Big[
       |X_{\cdot\wedge n+1}^{k,\balpha\oplus_n\boldsymbol a}|_{\infty,n+1}^2
       \,\Big|\,\cG_{n+1}^{\balpha}\Big].
\end{align*}

Fix $\delta>0$. By the measurable-selection convention stated above,
choose a measurable map $\boldsymbol a_n^\delta:E_n^N\to\dbA^N$
which is $\delta/p$-optimal for the entire supremum in
\eqref{one-step-NM}. Setting
$\boldsymbol a^\delta:=\boldsymbol a_n^\delta(\bX_{\cdot\wedge n}^{\balpha})$
and taking expectations gives
\begin{align*}
    \dbE\big[\D_n^N(\bX_{\cdot\wedge n}^{\balpha})\big]
    \le{}& CR_N\dbE\big[
       M_{2,\infty,n+1}^{1/2}(m_{n+1}^{0,\balpha,\boldsymbol a^\delta})\big]\\
    &+\dbE\big[\D_{n+1}^N(
       \bX_{\cdot\wedge n+1}^{\balpha\oplus_n\boldsymbol a^\delta})\big]
       +\frac\delta p.
\end{align*}
By Jensen's inequality, the tower property, and
Assumption \ref{assum:thm1-NM}{\rm (ii)}, we obtain:
\begin{align*}
    \dbE\big[M_{2,\infty,n+1}^{1/2}(
       m_{n+1}^{0,\balpha,\boldsymbol a^\delta})\big]
    &\le\left(\frac1N\sum_{k=1}^N\dbE\Big[
       |X_{\cdot\wedge n+1}^{k,\balpha\oplus_n\boldsymbol a^\delta}|_{\infty,n+1}^2
       \Big]\right)^{1/2}\\
    &\le C\big(1+m_2^N(\bo)\big)^{1/2}
     \le C\big(1+m_2^N(\bo)\big).
\end{align*}
Consequently,
\begin{align}\label{iteration-NM}
    \dbE\big[\D_n^N(\bX_{\cdot\wedge n}^{\balpha})\big]
    \le C\big(1+m_2^N(\bo)\big)R_N
       +\dbE\big[\D_{n+1}^N(
         \bX_{\cdot\wedge n+1}^{\balpha\oplus_n\boldsymbol a^\delta})\big]
       +\frac\delta p.
\end{align}
As in the proof of Theorem \ref{thm:1}, using the fact that
$\D_p^N=0$, we obtain:
\[
    \D_0^N(\bo)
    \le C\big(1+m_2^N(\bo)\big)pR_N
       +\sum_{n=0}^{p-1}\frac\delta p
    =C\big(1+m_2^N(\bo)\big)pR_N+\delta.
\]
Letting $\delta\to0$, we conclude that
\[
    |V_0(m_\bo^N)-V_0^N(\bo)|
    \le C\big(1+m_2^N(\bo)\big)pN^{-\frac1{d(p+1)}}.
\]
The extension to $\bo\notin E_{0,\neq}^N$ follows by an argument similar to that in Step~2 of the proof of Theorem~\ref{thm:1}.

\qed

\subsection{An explicit feedback example with a full path-law rate}
\label{subsec:explicit-path-feedback-example}

We construct a path-dependent model in the full control classes of
\eqref{stopping-pb-NM} and \eqref{stopping-pb-N-NM}, with an explicit
optimal feedback and a value gap of order \(N^{-1/(p+1)}\) for fixed \(p\).

Fix $p\ge2$, set $D=p+1$, and write $U_D$ for the uniform law on $[0,1]^D$.
In the notation of \eqref{MF-dynamics-NM}--\eqref{stopping-pb-NM}
and their $N$-particle counterparts \eqref{N-dynamics-NM}--
\eqref{stopping-pb-N-NM}, take $d=K=K'=1$, the action space
$\dbA=[-A,A]$, idiosyncratic noises
$\e_{n+1}=\xi_{n+1}\sim U[0,1]$ independent across dates and particles,
and the degenerate common noise $\e_{n+1}^0=0$. Let
$B_n,\phi_n:E_n\to\dbR$ be nonanticipative maps whose supremum norms
and Lipschitz constants are bounded uniformly in $n$ and $p$, with
$|\phi_n|\le A$.
For example, both maps may be nonzero multiples of
$\tanh(\max_{0\le k\le n}\omega_k)$. For
$\omega\in E_n$, $\nu\in\cP_1(E_n\times\dbA)$,
$a\in\dbA$, and $z,z^0\in\dbR$, the transition map is
\begin{equation}\label{eq:explicit-path-feedback-dynamics}
 \begin{aligned}
 F_n(\omega,\nu,a,z,z^0)&:=B_n(\omega)+a+z,\\
 X_{n+1}^\alpha
 &=F_n(X_{\cdot\wedge n}^\alpha,\nu_n^{0,\alpha},
          \alpha_n,\xi_{n+1},0)
   =B_n(X_{\cdot\wedge n}^\alpha)+\alpha_n+\xi_{n+1},\\
 X_{n+1}^{i,\balpha}
 &=B_n(X_{\cdot\wedge n}^{i,\balpha})+\alpha_n^i+\xi_{n+1}^i,
 \qquad i=1,\ldots,N.
 \end{aligned}
\end{equation}

For the terminal reward, use the fixed set of integer resolutions
\[
 \cS:=\{\lceil 2^{k/4}\rceil:k=0,1,2,\ldots\}
       =\{1,2,3,4,5,6,7,8,10,\ldots\}.
\]
For $q\in\cS$, let $\cQ_q$ be the cubes of side $h_q=1/q$ in the regular
partition of $[0,1]^D$. If
$Q=\prod_{\ell=0}^{p}[b_\ell,b_\ell+h_q]$, define the tent
function on $\dbR^D$ by
\[
 \psi_{q,Q}(z)
 :=\Big(\min_{0\le\ell\le p}
       \{z_\ell-b_\ell,\,b_\ell+h_q-z_\ell\}\Big)_+,
 \qquad
 H_D(\n):=\sup_{q\in\cS}\sum_{Q\in\cQ_q}
 \left|\int\psi_{q,Q}\,d(\n-U_D)\right|.
\]
The functional $H_D$ compares the joint path law with $U_D$ using
smoothed histograms. The tents replace bin indicators and downweight
paths near cell boundaries; absolute values prevent cancellation between
cells, and the supremum selects the largest discrepancy. The resolution
set $\cS$ is independent of $N$, contains all dyadic powers, and includes
intermediate scales.
Each signed sum $\sum_{Q\in\cQ_q}s_Q\psi_{q,Q}$, $s_Q\in\{-1,1\}$,
is $1$-Lipschitz for the maximum norm: the tents have disjoint interiors
and vanish on their boundaries. Consequently,
\begin{equation}\label{eq:multiscale-path-lipschitz}
 |H_D(\n)-H_D(\n')|\le\cW_{1,\infty,p}(\n,\n'),
 \qquad 0\le H_D(\n)\le\cW_{1,\infty,p}(\n,U_D).
\end{equation}
The integral of one tent under $U_D$ is
\begin{equation}\label{eq:multiscale-tent-integral}
 \int\psi_{q,Q}\,dU_D=\frac{h_q^{D+1}}{2(D+1)}.
\end{equation}

For $\omega\in E_p$, define its residual path $R(\omega)\in\dbR^D$ by
\[
 R_0(\omega)=\omega_0,\qquad
 R_{n+1}(\omega)
 =\omega_{n+1}-B_n(\omega_{0:n})-\phi_n(\omega_{0:n}).
\]
The states $X_n$ take values in $\dbR$. Under the feedback
$\alpha_n=\phi_n(X_{\cdot\wedge n})$, the residual path is
$R(X_{0:p})=(X_0,\xi_1,\ldots,\xi_p)$ and lies in $[0,1]^D$ when
$X_0\in[0,1]$. Other controls may move residuals outside this cube, where
the tents vanish. Since the tents are defined on all of $\dbR^D$,
$H_D(R_\#m)$ is well defined for every admissible path law.
Choose $\lambda>0$ and $\rho>\lambda$. For
$\omega\in E_n$, $\nu\in\cP_1(E_n\times\dbA)$,
$a\in\dbA$, and $m\in\cP_1(E_p)$, the rewards in
\eqref{stopping-pb-NM} and \eqref{stopping-pb-N-NM} are
\begin{equation}\label{eq:explicit-path-feedback-rewards}
 f_n(\omega,\n,a)=-\rho|a-\phi_n(\omega)|,
 \qquad g(m)=-\lambda H_D(R_\#m).
\end{equation}
This is a calibration problem with costly interventions: $B_n$ is a
history-based prediction, $\phi_n$ the preferred action, and the later
coordinates of $R$ are the innovations inferred after subtracting both.
The terminal reward compares the joint law of the initial position and
inferred shocks with independent uniforms, while the running reward
charges deviations from $\phi_n$. Under the preferred feedback and a
uniform $X_0$, the residual law is exactly $U_D$; the midpoint grid used
below approximates this initial law. A particle controller might improve
empirical calibration by changing actions, but $\rho>\lambda$ makes the
intervention cost dominant. This is a stylised model in which the law dependence is
in the terminal reward, and the value gap isolates path-law sampling.

In the notation of the framework, with no common noise,
$\nu_n^{0,\alpha}=\cL(X_{\cdot\wedge n}^\alpha,\alpha_n)$ and
$m_n^{0,\alpha}=\cL(X_{\cdot\wedge n}^\alpha)$,
and $m_p^{0,\alpha}=\cL(X_{0:p}^\alpha)$ in the notation above. The
admissible controls are:
\[
 \alpha_n=a_n(X_{\cdot\wedge n}^\alpha,m_n^{0,\alpha}),
 \qquad
 \balpha_n=\boldsymbol a_n(\bX_{\cdot\wedge n}^{\balpha}),
\]
where $a_n:E_n\times\cP_1(E_n)\to\dbA$ and
$\boldsymbol a_n:E_n^N\to\dbA^N$ are measurable. In particular,
$\boldsymbol a_n$ may use the whole stopped-path configuration. For an
initial law $m\in\cP_2(E_0)$ and initial configuration
$\bx\in E_0^N$, with $\cL(X_0^\alpha)=m$ and
$\bX_0^{\balpha}=\bx$, the two problems specialise to
\begin{equation}\label{eq:explicit-path-feedback-values}
 \begin{aligned}
 V_0(m)
 &=\sup_{\alpha\in\cA}\left\{
   -\rho\dbE\sum_{n=0}^{p-1}
      |\alpha_n-\phi_n(X_{\cdot\wedge n}^\alpha)|
   -\lambda H_D\big(R_\#\cL(X_{0:p}^\alpha)\big)\right\},\\
 V_0^N(\bx)
 &=\sup_{\balpha\in\cA_N}\dbE\left[
   -\frac{\rho}{N}\sum_{i=1}^N\sum_{n=0}^{p-1}
      |\alpha_n^i-\phi_n(X_{\cdot\wedge n}^{i,\balpha})|
   -\lambda H_D\big(R_\#m_{\bX_\cdot^{\balpha}}^N\big)\right].
 \end{aligned}
\end{equation}

\begin{proposition}[Full feedback optimiser and path-law exponent]
\label{prop:explicit-path-feedback-gap}
For the full control problems \eqref{eq:explicit-path-feedback-values},
with data \eqref{eq:explicit-path-feedback-dynamics} and
\eqref{eq:explicit-path-feedback-rewards}, the feedback
\[
 a_n^\star(\omega,m)=\phi_n(\omega),\qquad
 \boldsymbol a_n^\star(\boldsymbol\omega)
 =(\phi_n(\omega^1),\ldots,\phi_n(\omega^N))
\]
is optimal in the full mean-field and $N$-particle control classes, for
every admissible initial law and every initial particle configuration. Assumption
\ref{assum:thm1-NM} holds with constants independent of $p$ and $N$.

In particular, take the deterministic initial configuration
$x_i=(i-\tfrac12)/N$, $1\le i\le N$, and set
\[
 \bar\n_N:=m_{\bx}^N\otimes U[0,1]^p,\qquad
 \widehat\n_N:=\frac1N\sum_{i=1}^N
       \delta_{(x_i,\xi_1^i,\ldots,\xi_p^i)}.
\]
Then the value gap of Theorem~\ref{thm:1-NM} is exactly
\begin{equation}\label{eq:explicit-path-feedback-gap}
 \Delta_N(p):=V_0(m_{\bx}^N)-V_0^N(\bx)
 =\lambda\big\{\dbE[H_D(\widehat\n_N)]-H_D(\bar\n_N)\big\}\ge0.
\end{equation}
For $D=p+1\ge3$, define
\[
 C_D^{\rm dense}:=
 \frac{4}{\sqrt{2D(D+1)}(1-2^{1-D/2})}+\frac{16}{D},
 \qquad c_p:=\frac{\lambda e^{-5/3}}{8(p+2)}.
\]
Whenever $N^{p/(p+1)}\ge2(p+2)e^{5/3}$,
\begin{equation}\label{eq:explicit-path-feedback-rate}
 c_p N^{-1/(p+1)}\le\Delta_N(p)
 \le\lambda C_D^{\rm dense}N^{-1/(p+1)}.
\end{equation}
The upper bound holds for every $N\ge1$. Moreover,
$C_D^{\rm dense}\le C_3^{\rm dense}$ for all $D\ge3$, so the upper
constant can be chosen independently of $p$.
\end{proposition}

The proof is given in Appendix~\ref{app:explicit-path-feedback-proof}.


Under the optimal feedback, the residual paths are
$(x_i,\xi_1^i,\ldots,\xi_p^i)$. For $N=q^D$ and $q\in\cS$, each path
cube of side $h=1/q$ has $q^{D-1}$ particles whose initial positions
lie in its first-coordinate interval. Each places its remaining
coordinates in the cube with probability $q^{-(D-1)}$. The expected
occupancy is one, and the probability of being empty is
\[
 \big(1-q^{-(D-1)}\big)^{q^{D-1}}\longrightarrow e^{-1}
 \qquad\text{as }q\to\infty.
\]
Each empty cube contributes $h^{D+1}/[2(D+1)]$ to the discrepancy.
Summing over the $q^D$ cubes gives an expected contribution of order
$h=N^{-1/D}$, explaining the exponent.
Retaining $n+1$ residual coordinates gives $q^{n+1}$ cells with
average occupancy $N/q^{n+1}$; each additional coordinate divides this
occupancy by $q$. The target $U_D$ is independent of $N$, and the
midpoint initial law contributes an $O(N^{-1})$ correction by
\eqref{eq:explicit-path-feedback-initial-error}. For fixed $p$, the
proposition bounds $N^{1/(p+1)}\Delta_N(p)$ above and away from zero
for sufficiently large $N$. The maximising resolution may vary with $N$.

Corollary~\ref{cor:explicit-path-feedback-finite-bounds} in
Appendix~\ref{app:explicit-path-feedback-bounds} gives computable bounds
on \(\Delta_N(p)\) for every \(N\ge1\) and \(p\ge2\), using finitely many
resolutions and a deterministic bound for the remaining ones.
Figure~\ref{fig:explicit-path-feedback-finite-bounds} compares them
with Monte Carlo estimates.


\section{Convergence rate for continuous time problems}\label{sec:continuous-time}

We combine the discrete-time particle convergence rates of Theorems~\ref{thm:1} and~\ref{thm:1-NM} with time-discretisation error bounds to obtain quantitative convergence rates for continuous-time control problems.

\subsection{The path-dependent control problems}
\label{subsec:uncontrolled-volatility}

For $\omega\in\cX:=C([0,T];\dbR^d)$, set
\[
 |\omega|_2:=\left(\int_0^T|\omega_s|^2ds\right)^{1/2},\qquad | \o |_\infty := \sup_{s \in [0,T]} | \o_s |,
\]
and define the Wasserstein distances:
\begin{align*}
 &\cW_{1,2}(m,m'):=\inf_{\gamma\in\Pi(m,m')}
      \int_{\cX\times\cX}|\omega-\omega'|_2\,
             \gamma(d\omega,d\omega'), \\
&\cW_{1,\infty}(m,m'):=\inf_{\gamma\in\Pi(m,m')}
      \int_{\cX\times\cX}|\omega-\omega'|_\infty\,
             \gamma(d\omega,d\omega'),
\end{align*}
Unless stated differently, the measurable structure of $\cP_1(\cX)$ is associated with $\cW_{1,\infty}$. Also note that:
\begin{equation}\label{eq:metric-bridge}
 \cW_{1,2}(m,m')\le\sqrt T\,\cW_{1,\infty}(m,m'),\qquad
 \cW_{1,2}^2(\m_\bo^N,\m_{\bo'}^N)
 \le\frac1N\sum_{i=1}^N|\omega^i-(\omega')^i|_2^2.
\end{equation}
Here $\cW_{1,\infty}$ is induced by $|\cdot|_\infty$. \\

We work on a probability space carrying a $d$-dimensional Brownian motion
$W$ and an initial sigma-field $\cG$, independent of $W$.
For each initial law $\mu\in\cP_1(\dbR^d)$, we take a
$\cG$-measurable random variable $X_0$ with law $\mu$, and require
that $\cG$ also contain a uniform random variable independent of
$X_0$. We denote by $\dbF=(\cF_t)_{0\le t\le T}$ the usual
augmentation of $\cG\vee\sigma(W_s:0\le s\le t)$, and by
$\cA$ the set of $\dbF$-progressively measurable $\dbA$-valued
controls.

For $b : [0,T] \times \cX \times \cP_1(\cX) \times \dbA \to \dbR^d$ and $\sigma : [0,T] \times \cX \times \cP_1(\cX) \to \cS_d$, consider the dynamics
\begin{equation}\label{uncontrolled-vol-dynamics}
 X_t^\alpha=X_0+\int_0^t b_s(X_{\cdot\wedge s}^\alpha,m_s^\alpha,
                           \alpha_s)ds
       +\int_0^t\sigma_s(X_{\cdot\wedge s}^\alpha,m_s^\alpha)dW_s,
 \qquad m_s^\alpha:= \dbP \circ (X_{\cdot\wedge s}^\alpha)^{-1},
\end{equation}
for $\a \in \cA$. Given $f : [0,T] \times \cX \times \cP_1(\cX) \times \dbA \to \dbR$ and $g : \cP_1(\cX) \to \dbR$, we define the value function:
\begin{equation}\label{uncontrolled-vol-pb}
 V_0(\mu):=\sup_{\alpha\in\cA}\dbE\left[
 \int_0^T f_t(X_{\cdot\wedge t}^\alpha,m_t^\alpha,\alpha_t)dt
 +g(m_T^\alpha)\right], \qquad \mu = \dbP \circ X_0^{-1}.
\end{equation}
The corresponding $N$-particle problem is defined by dynamics and value functions:
\begin{align}\label{N-uncontrolled-vol-dynamics}
 X_t^{i,\balpha}={}&x_i+\int_0^t
 b_s(X_{\cdot\wedge s}^{i,\balpha},
          m_{\bX_{\cdot\wedge s}^{\balpha}}^N,\alpha_s^i)ds
 +\int_0^t\sigma_s(X_{\cdot\wedge s}^{i,\balpha},
          m_{\bX_{\cdot\wedge s}^{\balpha}}^N)dW_s^i, \q i \in [N]^*,
\end{align}
\begin{equation}\label{N-uncontrolled-vol-pb}
 V_0^N(\bx):=\sup_{\balpha\in\cA_N}\dbE\left[
 \frac1N\sum_{i=1}^N\int_0^T
 f_t(X_{\cdot\wedge t}^{i,\balpha},
          m_{\bX_{\cdot\wedge t}^{\balpha}}^N,\alpha_t^i)dt
 +g(m_{\bX_\cdot^{\balpha}}^N)\right].
\end{equation}
Here the $W^i$ are independent $d$-dimensional Brownian motions and
$\cA_N$ consists of open-loop controls adapted to their joint
filtration. 

\begin{assumption}\label{assum:filippov-time-discretisation} We assume the following:
\begin{enumerate}[label={\rm(\roman*)}]
\item $\dbA$ is compact. 
\item $b$ is continuous in $a \in \dbA$. Moreover, there is a constant $L\ge0$ such that, for all $t,t', \o, \o', m, m',a$:
\begin{align*}
|b_t(\omega,m,a)-b_{t'}(\omega',m',a)|
 +&|\sigma_t(\omega,m)-\sigma_{t'}(\omega',m')| \\ &\le L\big(
 |t-t'|^{1/4}+|\omega_{\cdot\wedge t}
                 -\omega'_{\cdot\wedge t'}|_2
                 +\cW_{1,2}(m,m')\big),
\end{align*}
and $\sup_{t\le T,\,a\in\dbA} \big(|b_t(0,\delta_0,a)|+\|\sigma_t(0,\delta_0)\|_F\big)\le L$.

\item $f$ is continuous in $a$. Moreover, there is a constant $L\ge0$ such that, for all $t,t', \o, \o', m, m',a$:
\begin{align*}
 |f_t(\omega,m,a)-f_{t'}(\omega',m',a)|
 &\le L\big(|t-t'|^{1/4}
       +|\omega_{\cdot\wedge t}-\omega'_{\cdot\wedge t'}|_2
       +\cW_{1,2}(m,m')\big),\\
 |g(m)-g(m')|&\le L\cW_{1,2}(m,m'),
\end{align*}
and $\sup_{a\in\dbA}|f_0(0,\delta_0,a)|+|g(\delta_0)|\le L$;
\item For every $(t,\omega,m)$, the set
\begin{equation}\label{eq:filippov-convex-set}
 \cK(t,\omega,m):=\left\{
 \begin{pmatrix}b_t(\omega,m,a)\\ f_t(\omega,m,a)-\eta\end{pmatrix}
 :a\in\dbA,\ \eta\ge0\right\}
\end{equation}
is closed and convex in $\dbR^{d+1}$.
\end{enumerate}
\end{assumption}

\subsection{Discrete time approximations}\label{subsec:discrete-time-approximations}
Fix a uniform grid $\pi=\{t_k=kh:0\le k\le p\}$, with $h=|\pi|=T/p$.
We denote by $\cA^\pi$ the controls in $\cA$ which are
constant on each interval $[t_k,t_{k+1})$. For $n\in[p]$,
let $\ell_{\pi,n}:E_n\to\cX$ be the affine interpolation through
$t_0,\ldots,t_n$, extended constantly on $[t_n,T]$, and set
$\ell_\pi=\ell_{\pi,p}$. These maps are also applied componentwise to
vectors of paths. For
$\alpha^\pi\in\cA^\pi$, consider the dynamics:
\begin{equation}\label{eq:metric-MF-euler}
\begin{aligned}
 X^{\pi,\alpha}_{t_{k+1}}
 &=X^{\pi,\alpha}_{t_k}
   +h\,b_{t_k}\bigl(\ell_{\pi,k}(X^{\pi,\alpha}),
                    m^{\pi,\alpha}_{t_k},\alpha^\pi_{t_k}\bigr)\\
 &\quad+\sigma_{t_k}\bigl(\ell_{\pi,k}(X^{\pi,\alpha}),
                    m^{\pi,\alpha}_{t_k}\bigr)\Delta W_{t_{k+1}},
 \qquad
 m^{\pi,\alpha}_{t_k}
 :=\dbP \circ \bigl(\ell_{\pi,k}(X^{\pi,\alpha})\bigr)^{-1},
\end{aligned}
\end{equation}
where $\Delta W_{t_{k+1}}=W_{t_{k+1}}-W_{t_k}$.
We then define the control problem, for $m \in \cP_1(E_n)$:
\begin{equation}\label{eq:metric-MF-euler-value}
 U_n^\pi(m):=\sup_{\alpha^\pi\in\cA^\pi}
 \dbE\!\left[
 h\sum_{k=n}^{p-1}
 f_{t_k}\bigl(\ell_{\pi,k}(X^{\pi,\alpha}),
               m^{\pi,\alpha}_{t_k},\alpha^\pi_{t_k}\bigr)
 +g\bigl(m^{\pi,\alpha}_T\bigr)\right], \qquad m_{t_n}^{\pi, \a} = m.
\end{equation}

For the particle problem, let $\cA_N^\pi$ be the set of elements of $\cA_N$ constant on each $[t_k, t_{k+1})$, $k=0,\ldots,p-1$. For
$\balpha^\pi\in\cA_N^\pi$, consider the dynamics:
\begin{equation}\label{eq:metric-N-euler}
\begin{aligned}
 X^{i,\pi,\balpha}_{t_{k+1}}
 &=X^{i,\pi,\balpha}_{t_k}
 +h\,b_{t_k}\bigl(\ell_{\pi,k}(X^{i,\pi,\balpha}),
          \m^N_{\ell_{\pi,k}(\bX^{\pi,\balpha})},
          \alpha^{i,\pi}_{t_k}\bigr)\\
 &\quad+\sigma_{t_k}\bigl(\ell_{\pi,k}(X^{i,\pi,\balpha}),
          \m^N_{\ell_{\pi,k}(\bX^{\pi,\balpha})}\bigr)
          \Delta W^i_{t_{k+1}}.
\end{aligned}
\end{equation}
Here $\bX^{\pi,\balpha}=(X^{1,\pi,\balpha},\ldots,
X^{N,\pi,\balpha})$. We then define, for $\bo \in E_n^N$, the control problem:
\begin{equation}\label{eq:metric-N-euler-value}
\begin{aligned}
 U_n^{N,\pi}(\bo):=
 \sup_{\balpha^\pi\in\cA_N^\pi}
 \dbE\!\Bigg[\frac hN\sum_{i=1}^N\sum_{k=n}^{p-1}
 f_{t_k}\bigl(\ell_{\pi,k}(X^{i,\pi,\balpha}),
         \m^N_{\ell_{\pi,k}(\bX^{\pi,\balpha})},\alpha^{i,\pi}_{t_k}\bigr)+g\bigl(m^N_{\ell_\pi(\bX^{\pi,\balpha})}\bigr)\Bigg],
\end{aligned}
\end{equation}
where $\bX_{\cdot \wedge n}^{\pi, \balpha} = \bo$.

The problems \eqref{eq:metric-MF-euler-value} and \eqref{eq:metric-N-euler-value} use open-loop controls. Proposition~\ref{prop:C-identification} shows that their value functions coincide with those obtained using suitable randomised feedback controls. Together with the regularity estimates in Appendix~\ref{sec:metric-Euler-regularity}, this allows us to apply the discrete-time comparison of Theorem~\ref{thm:1-NM} and obtain the following bound, with a constant uniform in the grid.

 \begin{lemma}[Particle convergence for the discrete time problems]
\label{lem:metric-Euler-values}
Let Assumption~\ref{assum:filippov-time-discretisation} hold. There is a constant $C\ge0$, depending only on
$T$, $d$ and the constants in that assumption, such that, for every
$N\ge1$, every uniform grid with $p\ge2$ and $h=T/p\le1$, and every
$\bx\in(\dbR^d)^N$,
\begin{equation}\label{ineq1-path-dep}
 \bigl|U_0^{N,\pi}(\bx)-U_0^\pi(m_\bx^N)\bigr|
 \le C\bigl(1+m_2^N(\bx)\bigr)\,p\,N^{-1/[d(p+1)]}.
\end{equation}
In particular, $C$ is independent of $N$, $p$ and $\bx$.
\end{lemma}

\subsection{Main result}

\begin{theorem}\label{thm:uncontrolled-vol-rate}
Let Assumption~\ref{assum:filippov-time-discretisation} hold. For every
$N\ge1$, every uniform grid with $p\ge2$ and $| \pi|\le1$, and every
$\bx\in(\dbR^d)^N$, we have, for a constant $C$ independent of $\pi$, $N$ and $\bx$:
\begin{equation}\label{eq:metric-two-parameter-rate}
 |V_0^N(\bx)-V_0(m_\bx^N)|
 \le C\big(1+m_2^N(\bx)\big)
       \left(h^{1/4}+pN^{-1/[d(p+1)]}\right).
\end{equation}
In particular, for every $N\ge3$:
\begin{equation}\label{eq:metric-final-rate}
 |V_0^N(\bx)-V_0(m_\bx^N)|
 \le C(1+m_2^N(\bx))R_N,
 \qquad
 R_N:=\left(
 \frac{\log(\log(N))}{\log(N)}\right)^{1/4}.
\end{equation}
\end{theorem}
\proof
Lemma~\ref{lem:metric-Euler-values} gives the population estimate \eqref{ineq1-path-dep} for the time-discretised problems.

Lemma~\ref{lem:filippov-time-discretisation} and
Corollary~\ref{cor:metric-MF-time-error} give, respectively,
\begin{align*}
 |V_0^N(\bx)-U_0^{N,\pi}(\bx)|
 &\le C(1+m_2^N(\bx))h^{1/4},\\
 |V_0(\mu)-U_0^\pi(\mu)|
 &\le C(1+m_2(\mu))^{1/2}h^{1/4},
 \qquad \mbox{for all}\ \mu\in\cP_2(\dbR^d).
\end{align*}
The triangle inequality proves \eqref{eq:metric-two-parameter-rate}.
For large $N$, take
\[
 p_N=\left\lfloor\frac{\log N}{2d\log\log N}\right\rfloor.
\]
Then $p_N\ge\max\{2,T\}$ for sufficiently large $N$,
\[
 p_N^{-1/4}
 =O\left(\left(\frac{\log\log N}{\log N}\right)^{1/4}\right),
 \qquad
 p_NN^{-1/[d(p_N+1)]}
 =O\left(\frac{1}{\log N\log\log N}\right).
\]
This proves \eqref{eq:metric-final-rate}. \qed

\begin{remark}
For fixed $N$, refining the time grid decreases $h^{1/4}=(T/p)^{1/4}$ but increases the population bound $pN^{-1/[d(p+1)]}$ in \eqref{eq:metric-two-parameter-rate}. The factor $p$ accounts for the accumulation of one-step errors, while the exponent reflects the dimension $d(p+1)$ of the discrete path space. The choice $p=p_N$ in the proof tends to infinity slowly enough that both terms vanish. Along this choice, the population term is of smaller order than the time-discretisation term, giving the logarithmic upper bound in \eqref{eq:metric-final-rate}.
\end{remark}

\subsection{The Markovian case}\label{subsec:markovian-case}

We now discuss how our convergence rates improve under Markovian structure. Assume that
\[
 b_t(\omega,m,a)=b_t(\omega_t,m_t,a),\quad
 \sigma_t(\omega,m)=\sigma_t(\omega_t,m_t),
 \quad
 f_t(\omega,m,a)=f_t(\omega_t,m_t,a), \quad g(m) = g(m_T).
\]
We assume the Markovian analogue of
Assumption~\ref{assum:filippov-time-discretisation}, with the path
distances replaced by the Euclidean distance and $\cW_1$, and with the
time regularity strengthened to
\[
 \begin{aligned}
 &|b_t(x,\mu,a)-b_s(x',\mu',a)|
 +\|\sigma_t(x,\mu)-\sigma_s(x',\mu')\|_F  \\
 &\qquad
 +|f_t(x,\mu,a)-f_s(x',\mu',a)|
 \le
 C\Big(
 |t-s|^{1/2}+|x-x'|+\cW_1(\mu,\mu')
 \Big).
 \end{aligned}
\]
The compactness and Filippov convexity assumptions are unchanged.
We also assume that the Euler transition kernels are absolutely
continuous; this holds, for instance, if
\[
 \sigma_t(x,\mu)\sigma_t(x,\mu)^\top
 \ge \lambda I_d
\]
for some $\lambda>0$.

There are two differences with the path-dependent case. First, the
state space of the discrete-time problem is now $\dbR^d$, independently
of the number of time steps. The randomisation argument of
Appendix~\ref{sec:metric-Euler-regularity}, with the current state in
place of the stopped path, therefore allows us to apply
Theorem~\ref{thm:1}. Hence
\[
 \big|U_0^{N,\pi}(\bx)-U_0^\pi(m_\bx^N)\big|
 \le
 C\big(1+m_2^N(\bx)\big)pR_{N,d},
\]
where
\[
 R_{N,d}:=
 \begin{cases}
 N^{-1/2}\big(\log(1+N)\big)^{1/2}, & d=1,\\[1mm]
 N^{-1/2}\big(\log(1+N)\big)^{3/2}, & d=2,\\[1mm]
 N^{-1/d}, & d\ge3.
 \end{cases}
\]

Second, the time-discretisation estimate can be improved from order
$|\pi|^{1/4}$ to order $|\pi|^{1/2}$. Indeed, in the
Markovian setting, the state comparison may be performed directly at
the grid points. If
\[
 e_k:=
 \frac1N\sum_{i=1}^N
 \dbE\!\left[
 |X_{t_k}^{i,\alpha}-\overline X_{t_k}^{i,\pi}|^2
 \right],
\]
then the path-dependent argument of Appendix~\ref{sec:filippov-time-discretisation}
leads to
\[
 e_{k+1}
 \le (1+C|\pi|)e_k
 +C\bigl(1+m_2^N(\bx)\bigr)|\pi|^{3/2}
 +C|\pi|^2\sum_{\ell=0}^k e_\ell.
\]
In the Markovian case, this is replaced by
\[
 e_{k+1}
 \le (1+C|\pi|)e_k
 +C\bigl(1+m_2^N(\bx)\bigr)|\pi|^2,
\]
as there is no longer any error coming from the reconstruction of
the past trajectory. Moreover, the integrated centred drift residuals
arising from the Filippov projection can be kept as discrete martingale
increments: their conditional means vanish and their second moments are
of order $|\pi|^2$. Together with the $1/2$-H\"older regularity in time,
this gives the local error of order $|\pi|^2$ above. Discrete Gronwall
therefore yields
\[
 \max_{0\le k\le p}e_k
 \le C\bigl(1+m_2^N(\bx)\bigr)|\pi|.
\]
The Lipschitz continuity of the running and terminal rewards then gives
a value error of order $|\pi|^{1/2}$. Together with the $1/2$-H\"older
regularity in time and the Lipschitz assumptions, this yields, uniformly
in $N$,
\[
 \big|V_0^N(\bx)-U_0^{N,\pi}(\bx)\big|
 +
 \big|V_0(m_\bx^N)-U_0^\pi(m_\bx^N)\big|
 \le
 C\big(1+m_2^N(\bx)\big)|\pi|^{1/2}.
\]

Therefore, we obtain
\[
 \big|V_0^N(\bx)-V_0(m_\bx^N)\big|
 \le
 C\big(1+m_2^N(\bx)\big)
 \left(
 | \pi |^{1/2}+\frac{R_{N,d}}{| \pi |}
 \right).
\]
Choosing $h$ of order $R_{N,d}^{2/3}$ gives
\[
 \big|V_0^N(\bx)-V_0(m_\bx^N)\big|
 \le
 C\big(1+m_2^N(\bx)\big)
 \begin{cases}
 N^{-1/6}\big(\log(1+N)\big)^{1/6}, & d=1,\\[1mm]
 N^{-1/6}\big(\log(1+N)\big)^{1/2}, & d=2,\\[1mm]
 N^{-1/(3d)}, & d\ge3.
 \end{cases}
\]

For $d\ge3$, the exponent $1/(3d)$ is reminiscent of the
dimension-dependent rates obtained in the Markovian mean field control
literature. In particular, Daudin, Delarue and Jackson
\cite{daudin2024optimal} obtain, up to an arbitrarily small loss in the exponent,
the rate $N^{-2/(3d+6)}$ in a more structured setting: the state space
is the torus $\dbT^d$, the idiosyncratic volatility is constant and
non-degenerate, the control enters additively in the drift, and the
Hamiltonian is uniformly convex in the momentum variable, while the
interaction costs are assumed Lipschitz and semiconcave with respect
to the $1$-Wasserstein distance. Their rate is sharper than the one
obtained here. On the other hand, the present argument is set on
$\dbR^d$, allows for a state- and measure-dependent uncontrolled
volatility and for more general drift and reward functions, and follows
directly from the discrete-time empirical-measure estimate combined
with a uniform-in-$N$ Euler approximation.


\section{Numerical experiments}\label{sec:numerical-experiments}

We compare the mean field and particle values in three controlled
examples: a scalar Markovian model, its common-noise extension, and the
path-dependent model of
Proposition~\ref{prop:explicit-path-feedback-gap}. The first two
illustrate the convergence in Theorem~\ref{thm:1}. In the third, we vary
the number of time steps to examine the dependence of the convergence
rate on path dimension in Theorem~\ref{thm:1-NM}.
Table~\ref{tab:numerical-parameters} collects the simulation settings.

\subsection{A controlled Markovian benchmark.}
Let \(p\in\dbN^*\), \(h=T/p\), and consider the scalar controlled particle
dynamics
\[
	X_{k+1}^{i}
	=
	X_k^{i}
	+h\left(-\kappa X_k^i+\lambda \bar X_k+a_k^i\right)
	+\si\sqrt{h}\,\xi_{k+1}^i,
	\qquad
	\bar X_k:=\frac1N\sum_{i=1}^N X_k^i,
\]
where \(a_k^i\in[-A,A]\), $A>0$, $\si>0$, and the $\xi_k^i$ are
independent standard Gaussian variables. We maximise the reward
\[
	\dbE\left[
		-\frac{c h}{N}\sum_{k=0}^{p-1}\sum_{i=1}^N |a_k^i|
		-\left|\bar X_p-\th\right|
	\right].
\]
Here $c\ge0$ is the intervention cost. We take \(X_0^i=0\) for every particle and the same initial state in the
mean field problem, where the empirical mean is replaced by the law mean.
For this model and its common-noise extension, we compute the value gap
\[
 \Delta_N:=\big|V_0(\m_{\bx_0}^N)-V_0^N(\bx_0)\big|,
 \qquad \bx_0=(0,\ldots,0).
\]
Write \(\bar a_k:=N^{-1}\sum_{i=1}^N a_k^i\) and
\(Z_{k+1}:=N^{-1/2}\sum_{i=1}^N\xi_{k+1}^i\).
The \(Z_k\) are independent standard Gaussian variables. 
The scalar reduction is exact for the full feedback control class: the mean
dynamics depend on the actions only through their average, while
\(N^{-1}\sum_i|a_k^i|\ge|\bar a_k|\). Every feasible average action can be
implemented by giving it to all particles, so a one-dimensional Bellman recursion
computes the value of the full particle control problem. The mean field reduction follows by
the same convexity argument. Writing
\(r:=1+h(\lambda-\kappa)\), the mean field mean satisfies
\[
	m_{k+1}=rm_k+h a_k,
\]
whereas the \(N\)-particle empirical mean satisfies
\[
	\bar X_{k+1}=r\bar X_k+h\bar a_k+\si\sqrt{\frac{h}{N}}\,Z_{k+1}.
\]
The next innovation \(Z_{k+1}\) is independent of the full particle
history up to time \(k\). Backward induction in the scalar Bellman
recursion therefore bounds the reward of every particle policy from
above. Equality is attained by applying a maximising scalar feedback
to all particles.

The controller regulates the population mean towards the terminal target,
balancing the tracking error against the cost of intervention. For the
chosen zero target, the mean field can stay exactly at the target without
acting, whereas the finite population retains sampling fluctuations.
The following calculation explains their effect on the optimal value.

\begin{proposition}[Rate and scaling of the Markovian benchmark]
\label{prop:numerical-markovian-rate}
For $\th=0$, $c\ge0$ and $\si>0$, with all particles initially at zero,
$V_0(\delta_0)=0$ and, for every $N\ge1$,
\begin{equation}\label{eq:numerical-markovian-rate-bounds}
 \si\sqrt{\frac{2h}{\pi N}}
 \le\Delta_N
 \le\si\sqrt{\frac{2h}{\pi N}
                    \sum_{j=0}^{p-1}r^{2j}}.
\end{equation}
For fixed model parameters, $\sqrt N\Delta_N$ is nonincreasing in $N$
and converges to a finite, strictly positive limit.
\end{proposition}
\proof
All rewards are nonpositive, and zero control keeps the mean field mean
at zero, proving $V_0(\delta_0)=0$. Conditional on the particle history
at time $p-1$, the terminal empirical mean is
$y+\si\sqrt{h/N}\,Z_p$, where $y=r\bar X_{p-1}+h\bar a_{p-1}$ is
known and $Z_p$ is an independent standard Gaussian. Symmetry and
convexity show that $\dbE|y+\si\sqrt{h/N}\,Z_p|$ is minimised at
$y=0$. Nonnegativity of the running cost therefore gives the lower bound
in \eqref{eq:numerical-markovian-rate-bounds}, for every admissible
feedback policy. Zero control gives a centred Gaussian terminal mean
with variance $(\si^2h/N)\sum_{j=0}^{p-1}r^{2j}$, proving the upper bound.

For the scaling assertion, define $\mathcal J_p(B)$ as the infimum of
\[
 \dbE\left[c h\sum_{k=0}^{p-1}|b_k|+|Y_p|\right],
 \qquad Y_{k+1}=rY_k+h b_k+\sqrt h\,Z_{k+1},\quad Y_0=0,
\]
over scalar feedback controls with $|b_k|\le B$, where the $Z_k$ are
independent standard Gaussians. The exact scalar
reduction and the rescaling
$Y_k=\sqrt N\bar X_k/\si$, $b_k=\sqrt N\bar a_k/\si$ give
\begin{equation}\label{eq:numerical-markovian-scaling}
 \sqrt N\Delta_N
 =\si\mathcal J_p\left(\frac{A\sqrt N}{\si}\right).
\end{equation}
The admissible control sets increase with $B$, so $\mathcal J_p(B)$ is
nonincreasing. The positive lower bound and finite upper bound in
\eqref{eq:numerical-markovian-rate-bounds} then give the stated limit. \qed

We compute the scalar value functions on a state grid, using linear
interpolation and analytic integration against the Gaussian transition.
The optimal action moves the uncontrolled next mean towards an interval
where zero control is optimal, subject to the action bound. Thus no
action grid or numerical Gaussian quadrature is needed.
In the left panel of Figure~\ref{fig:numerical-gaps}, the solid curve
shows the resulting value gaps, and the markers evaluate the computed
policies by independent Monte Carlo sampling. The remaining numerical
approximation is the state grid. For
$N\in\{16,64,512,2048\}$, the finest grid comparisons change the gaps by
less than $0.001\%$; doubling the state domain at fixed spacing changes
them by less than $0.00001\%$.

These bounds establish the $N^{-1/2}$ exponent for this benchmark, without
the logarithmic loss permitted by the general estimate of Theorem~\ref{thm:1}. The fitted
slope $-0.513$ in Table~\ref{tab:numerical-slopes} is consistent with
\eqref{eq:numerical-markovian-scaling}: as $N$ grows, the fixed action
bound becomes less restrictive relative to the sampling fluctuations.
Over the tested range, $\sqrt N\Delta_N$ decreases from approximately
$0.304$ to $0.282$, while zero control gives the constant $0.6995$.
The feedback therefore reduces the total expected loss, including the
running cost, by approximately $57$--$60\%$ relative to zero control.
The Monte Carlo estimates and dynamic-programming values differ by at
most $0.05\%$ in these runs.

\subsection{A controlled common-noise benchmark.}
We add common noise of amplitude $\si_0\ge0$ to the Markovian model,
using independent standard Gaussian innovations $\xi_k^0$ shared by all
particles and independent of the idiosyncratic noises:
\[
	X_{k+1}^{i}
	=
	X_k^{i}
	+h\left(-\kappa X_k^i+\lambda \bar X_k+a_k^i\right)
	+\si\sqrt{h}\,\xi_{k+1}^i
	+\si_0\sqrt{h}\,\xi_{k+1}^0 .
\]
Writing \(M_k\) for the population mean conditional on the common noise,
we obtain
\[
	M_{k+1}=rM_k+h a_k+\si_0\sqrt h\,\xi_{k+1}^0,
\]
whereas the particle empirical mean satisfies
\[
	\bar X_{k+1}
	=
	r\bar X_k+h\bar a_k+\si_0\sqrt h\,\xi_{k+1}^0
	+\si\sqrt{\frac hN}\,Z_{k+1}.
\]
The reward and initial state are unchanged. The same scalar reduction
applies, with noise amplitudes \(\si_0\) for the mean field problem and
\(\sqrt{\si_0^2+\si^2/N}\) for the particle problem. When \(\si_0=0\),
we recover the preceding Markovian model. The following estimate
explains why positive common noise can give faster convergence.

\begin{proposition}[Noise-amplitude comparison]
\label{prop:numerical-common-noise-rate}
For $\nu\ge0$, let $w_k^\nu(x)$ be the scalar value functions defined by
\begin{equation}\label{eq:numerical-noise-bellman}
 \begin{aligned}
 w_p^\nu(x)&=-|x-\th|,\\
 w_k^\nu(x)&=\sup_{|a|\le A}\left\{
       -c h|a|+\dbE\left[w_{k+1}^\nu
                 (rx+ha+\nu\sqrt h\,Z)\right]\right\},
 \end{aligned}
\end{equation}
where $Z$ is standard Gaussian and the recursion holds for
$k=p-1,\ldots,0$. For $\nu,\widetilde\nu\ge0$,
\begin{equation}\label{eq:numerical-noise-amplitude-lipschitz}
 \sup_x|w_0^\nu(x)-w_0^{\widetilde\nu}(x)|
 \le\Gamma_p|\nu-\widetilde\nu|,
 \qquad
 \Gamma_p:=\sqrt{\frac{2h}{\pi}}
                    \sum_{j=0}^{p-1}|r|^j.
\end{equation}
In particular, with $\nu_N:=\sqrt{\si_0^2+\si^2/N}$, the full value gap
of the common-noise benchmark satisfies, whenever $\si_0>0$,
\begin{equation}\label{eq:numerical-common-noise-bound}
 \Delta_N\le\Gamma_p(\nu_N-\si_0)
 =\frac{\Gamma_p\si^2}{N(\nu_N+\si_0)}
 \le\frac{\Gamma_p\si^2}{2\si_0N}.
\end{equation}
\end{proposition}
\proof
Using the same action and Gaussian innovation for two initial states in
\eqref{eq:numerical-noise-bellman}, backward induction gives
\[
 |w_k^\nu(x)-w_k^\nu(y)|\le|r|^{p-k}|x-y|,
\]
uniformly in $\nu$. Now set
$e_k:=\sup_x|w_k^\nu(x)-w_k^{\widetilde\nu}(x)|$, so $e_p=0$.
Compare the two Bellman expressions at the same state and action, and
couple their transitions with the same standard Gaussian $Z$. The
preceding Lipschitz estimate gives
\[
 e_k\le e_{k+1}
       +|r|^{p-k-1}\sqrt h\,|\nu-\widetilde\nu|\dbE|Z|
 =e_{k+1}+|r|^{p-k-1}\sqrt{\frac{2h}{\pi}}
                       |\nu-\widetilde\nu|.
\]
The running costs cancel in this comparison. Taking the suprema over
actions preserves the inequality, since the action sets coincide.
Summing over $k$ proves
\eqref{eq:numerical-noise-amplitude-lipschitz}.
The scalar reductions identify the mean field and particle values with
$w_0^{\si_0}(0)$ and $w_0^{\nu_N}(0)$, respectively. Substituting these
amplitudes and rationalising their difference proves
\eqref{eq:numerical-common-noise-bound}. \qed

The additional empirical noise has standard deviation of order
$N^{-1/2}$, but in the presence of a fixed positive Gaussian background
it changes the total scalar noise amplitude by only order $N^{-1}$.
Proposition~\ref{prop:numerical-common-noise-rate} transfers this smaller
perturbation to the optimised value over all $p$ steps. The bound is
specific to this scalar reduction and is not uniform as $\si_0\downarrow0$.

For $p=1$, $h=1$ and $\th=0$, symmetry and convexity of the terminal
loss, together with the nonnegative intervention cost, make zero control optimal.
The two terminal means are centred Gaussians
with standard deviations $\si_0$ and $\sqrt{\si_0^2+\si^2/N}$, so
\[
 \Delta_N^{(1)}=\sqrt{\frac2\pi}
       \left(\sqrt{\si_0^2+\frac{\si^2}{N}}-\si_0\right).
\]
For $\si_0=0$, this equals $\si\sqrt{2/(\pi N)}$.
For fixed $\si_0>0$, it is
$\sqrt{2/\pi}\,\si^2/(2\si_0N)+O(N^{-2})$.
In this one-step example, positive common noise spreads the terminal
mean around the point \(0\), where the absolute-value loss is not
differentiable. The transition between the two rates occurs around
\(N=\si^2/\si_0^2\). For \(\si=1\) and
\(\si_0=0.25,0.5,1\), these scales are \(16,4,1\), respectively.

For the numerical experiment, we compute both scalar value functions
and evaluate their policies by Monte Carlo sampling. We use the same
standard Gaussian innovations in the two simulations, multiplied by
their respective noise amplitudes. This preserves both marginal laws
and reduces the variance of their difference.

\begin{figure}[t]
\centering
\begin{subfigure}{0.48\textwidth}
	\centering
	\includegraphics[width=\linewidth]{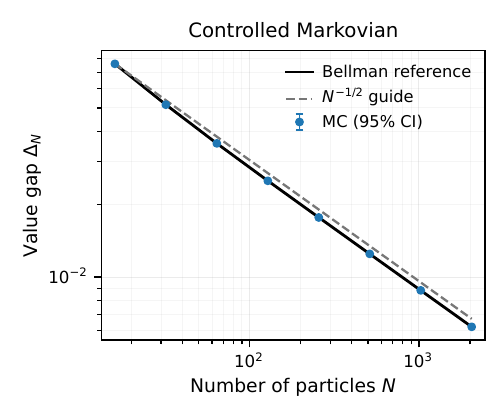}
	\caption{Controlled Markovian benchmark.}
\end{subfigure}
\hfill
\begin{subfigure}{0.48\textwidth}
	\centering
	\includegraphics[width=\linewidth]{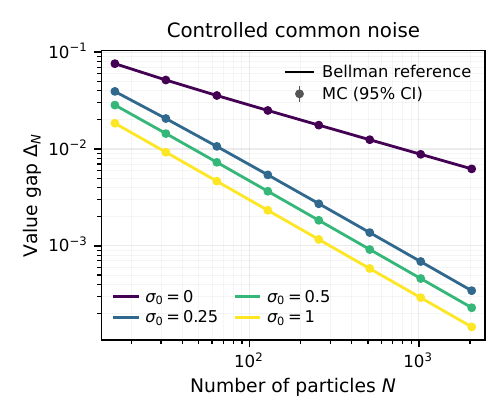}
	\caption{Controlled common-noise benchmark.}
\end{subfigure}
\caption{Value gaps for the Markovian model (left) and its common-noise
extension (right). Solid curves are computed by the scalar Bellman
recursion; markers are Monte Carlo estimates obtained by evaluating
the computed policies. Vertical bars show \(95\%\) Student confidence
intervals based on five independent seeds and account only for sampling
error. The dashed line in the left panel is an \(N^{-1/2}\) rate guide.}
\label{fig:numerical-gaps}
\end{figure}

The right panel of Figure~\ref{fig:numerical-gaps} shows the resulting
gaps. For \(\si_0=0.25,0.5,1\), the fitted slopes are
\(-0.979,-0.994,-0.998\), respectively
(Table~\ref{tab:numerical-slopes}). The closer agreement with
\(-1\) at larger common-noise amplitudes is consistent with the
one-step transition scales above. For fixed \(p\) and \(\si_0>0\),
\eqref{eq:numerical-common-noise-bound} gives an \(O(N^{-1})\) upper bound. 
The Monte Carlo gaps differ
from those computed by the Bellman recursion by at most \(0.39\%\).

\begin{table}[t]
\centering
\small
\begin{tabular}{|p{0.22\textwidth}|p{0.34\textwidth}|p{0.32\textwidth}|}
\hline
{\raggedright Experiment\par} & {\raggedright Main parameters\par}
& {\raggedright Reference and Monte Carlo setup\par} \\
\hline
{\raggedright Controlled Markovian\par}
& {\raggedright \(T=1\), \(p=12\), \(\kappa=0.45\), \(\lambda=0.15\),
\(\si=1\), \(A=1.2\), \(c=0.08\), \(\th=0\)\par}
& {\raggedright Scalar DP with 51,201 state points on $[-1.6,1.6]$,
analytic Gaussian integration and continuous actions;
\(N\in\{16,32,\ldots,2048\}\);
5 seeds, \(10^5\) samples/seed\par} \\
\hline
{\raggedright Controlled common noise\par}
& {\raggedright Same controlled model, with
\(\si_0\in\{0,0.25,0.5,1\}\)\par}
& {\raggedright Scalar DP with 102,401 state points on $[-3.2,3.2]$,
analytic Gaussian integration and continuous actions;
\(N\in\{16,32,\ldots,2048\}\);
5 seeds, \(10^5\) samples/seed\par} \\
\hline
{\raggedright Full-feedback path-law\par}
& {\raggedright \(\lambda=1\),
\(p\in\{2,4,6,8\}\), \(D=p+1\), midpoint initial grid\par}
& {\raggedright Analytic optimiser and
midpoint-law correction; certified tent supremum;
\(N=2^7,\ldots,2^{18}\); 50 repetitions per point\par} \\
\hline
\end{tabular}
\caption{Parameters for the three controlled experiments. The two
Markovian finite-\(N\) references use scalar dynamic programming; the
full-feedback path-law gap uses the analytic optimiser and a Monte Carlo
expectation of the terminal discrepancy.}
\label{tab:numerical-parameters}
\end{table}

\begin{table}[t]
\centering
\small
\begin{tabular}{|l|l|c|c|}
\hline
Experiment & Parameter & Reference slope & Monte Carlo slope \\
\hline
Controlled Markovian & -- & \(-0.513\) & \(-0.513\) \\
\hline
Controlled common noise & \(\si_0=0\) & \(-0.513\) & \(-0.513\) \\
\hline
Controlled common noise & \(\si_0=0.25\) & \(-0.979\) & \(-0.979\) \\
\hline
Controlled common noise & \(\si_0=0.5\) & \(-0.994\) & \(-0.994\) \\
\hline
Controlled common noise & \(\si_0=1\) & \(-0.998\) & \(-0.998\) \\
\hline
\end{tabular}
\caption{Least-squares slopes of the Markovian log--log value-gap plots
over \(N\in\{16,32,\ldots,2048\}\). Reference slopes are computed from
the solid curves in Figure~\ref{fig:numerical-gaps}; Monte Carlo slopes
are computed from the markers.}
\label{tab:numerical-slopes}
\end{table}


\subsection{An explicit full-feedback path-law value gap.}
We now consider the path-dependent model of
Proposition~\ref{prop:explicit-path-feedback-gap}, with \(\lambda=1\)
and midpoint initial positions. The proposition proves that
\(a_n^\star=\phi_n(X_{0:n})\) is optimal over all adapted particle
controls. We therefore estimate the value gap \(\Delta_N(p)\) in
\eqref{eq:explicit-path-feedback-gap} by simulating the corresponding
residual paths. For each sample of \(N\) paths, the tent discrepancy is
evaluated exactly at each visited resolution, and a deterministic tail
bound certifies the supremum over the remaining scales. The correction
\(H_D(\bar\n_N)\) is computed analytically.
%

\begin{figure}[!htbp]
\centering
\includegraphics[width=0.98\textwidth]{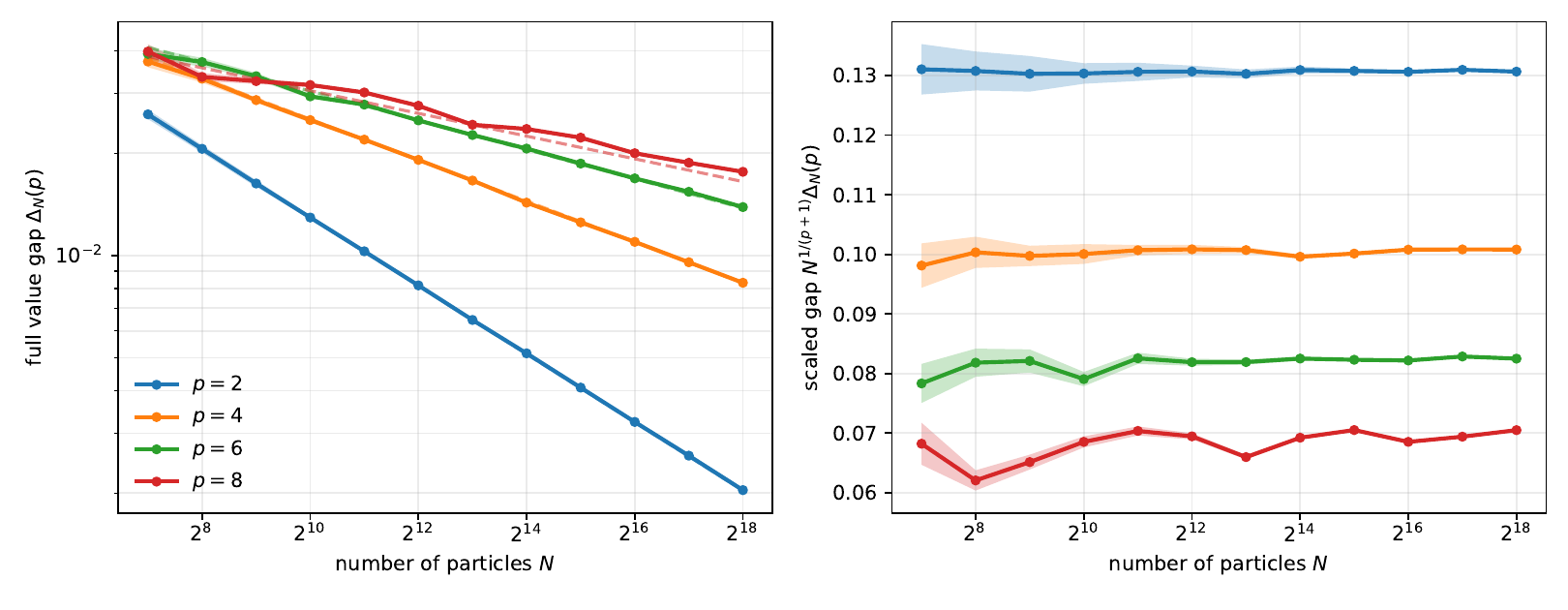}
\caption{Full-feedback path-law value gap from
Proposition~\ref{prop:explicit-path-feedback-gap}. Solid curves are means
over 50 independent repetitions per point, and shaded regions show mean
plus or minus one sample standard deviation. Left: \(\Delta_N(p)\), with
separately anchored dashed \(N^{-1/(p+1)}\) guides. Right: the same gaps
multiplied by \(N^{1/(p+1)}\). The payoff uses the fixed resolution
set \(\cS\).}
\label{fig:explicit-path-feedback-gap}
\end{figure}

Figure~\ref{fig:explicit-path-feedback-gap} uses \(p\in\{2,4,6,8\}\),
\(N=2^7,\ldots,2^{18}\), and 50 independent repetitions per point. Fits
over the full \(N\) range have slopes \(-0.333,-0.198,-0.138,-0.102\),
respectively, compared with the fixed-\(p\) guides
\(-1/(p+1)=-0.333,-0.200,-0.143,-0.111\). For \(p=8\), the scaled means in the right panel range from approximately
\(0.062\) to \(0.071\), and the fitted slope depends on the chosen range
of \(N\). These results illustrate the proved \(N^{-1/(p+1)}\) rate
for each fixed \(p\).

\begin{figure}[!htbp]
\centering
\includegraphics[width=0.98\textwidth]{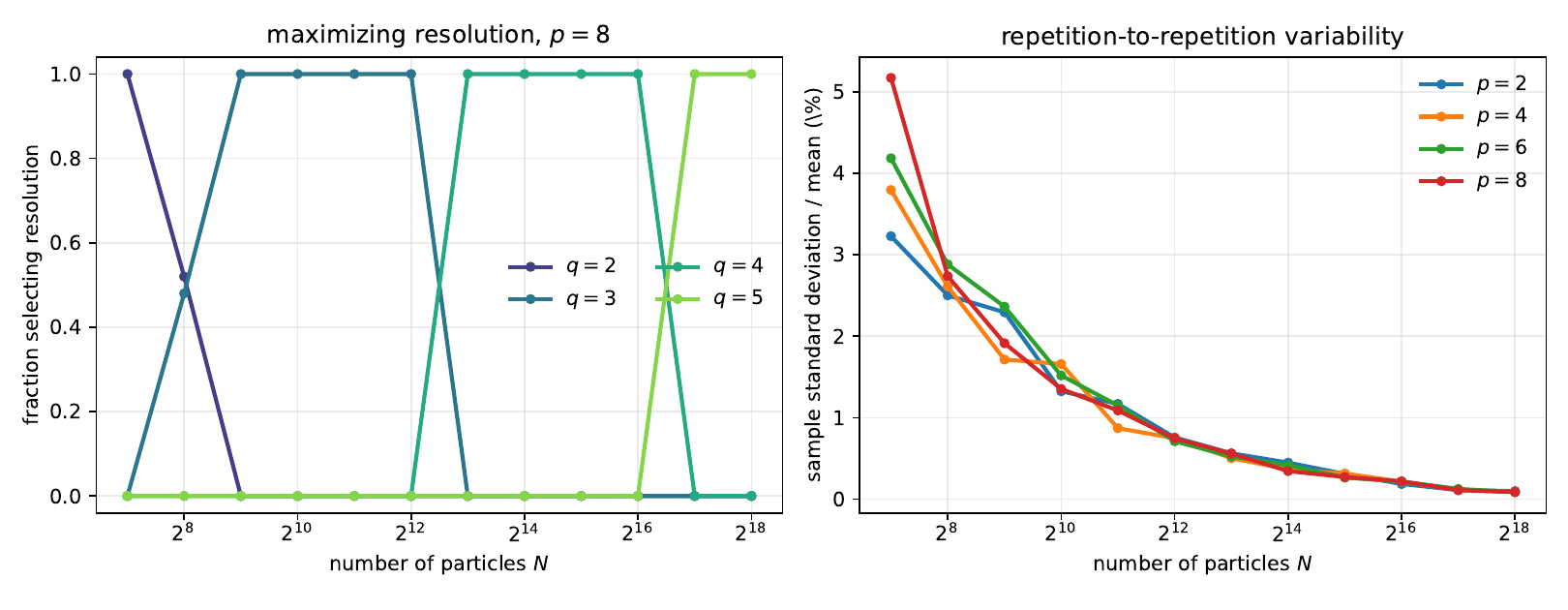}
\caption{Selected resolutions and sampling variability for the denser-scale
full-feedback experiment. Left: for \(p=8\), the fraction of 50 clouds at
each \(N\) whose sample discrepancy is largest at \(q=2,3,4,5\). The
midpoint-law correction is the same across clouds at fixed \(N\); the
selection refers to the sample payoff \(H_9(\widehat\nu_N)\). Right: sample
standard deviation divided by mean value gap, in percent, for each \(p\).}
\label{fig:explicit-path-feedback-variability}
\end{figure}

Figure~\ref{fig:explicit-path-feedback-variability} helps explain the
variation of the scaled gap. At resolution \(q\), the average number
of particles per cell is \(N/q^D\). Doubling \(q\) divides this number
by \(2^D\), which is \(512\) when \(p=8\). The intermediate resolutions
in \(\cS\) allow the maximising cell size to change in smaller
increments as \(N\) grows.

The left panel shows these changes at \(p=8\). Across the 50
repetitions, \(q=2\) is selected at \(N=128\), \(q=3\) at
\(N=2^9,\ldots,2^{12}\), \(q=4\) at
\(N=2^{13},\ldots,2^{16}\), and \(q=5\) at
\(N=2^{17},2^{18}\). At \(N=256\), the first two resolutions split the
repetitions almost evenly. The right panel shows that the sample
standard deviation divided by the mean decreases with \(N\).

\begin{figure}[!htbp]
\centering
\includegraphics[width=0.72\textwidth]{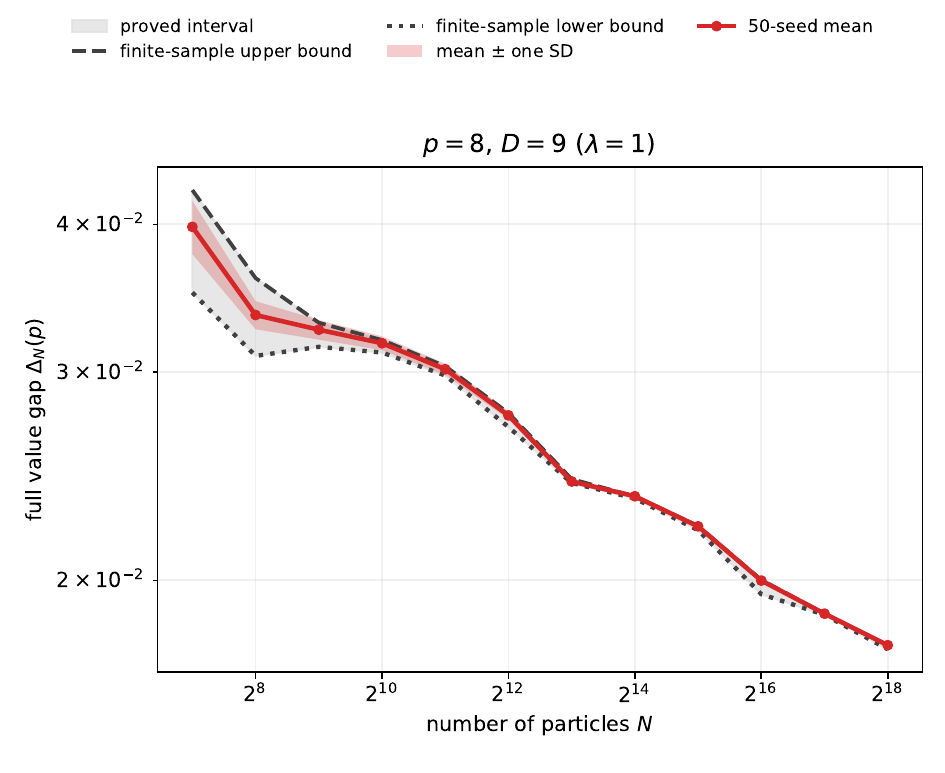}
\caption{Finite-$N$ bounds for the full-feedback path-law gap at $p=8$ and
$\lambda=1$. The solid curve and shaded region are the same 50-cloud mean
and one-sample-standard-deviation band as in
Figure~\ref{fig:explicit-path-feedback-gap}. The dotted lower and dashed
upper curves are the proved bounds in
\eqref{eq:explicit-path-feedback-finite-bounds}; the grey region lies
between them. At each $N$, the bounds use the initial segment
$q_{M-1}<8N^{1/9}\le q_M$ of the fixed resolution set. The upper bound
uses $R=512$ in the proved finite sum
\eqref{eq:explicit-path-feedback-deficit-sum} and a numerically selected $s>0$ in
\eqref{eq:explicit-path-feedback-upper-logsum}.}
\label{fig:explicit-path-feedback-finite-bounds}
\end{figure}

Figure~\ref{fig:explicit-path-feedback-finite-bounds} compares the same
50-cloud means with the bounds of
Corollary~\ref{cor:explicit-path-feedback-finite-bounds}. For $p=8$,
$N=2^{18}$ and $\lambda=1$, taking $M=16$ ($q_M=32$,
$q_{M+1}=39$), $R=512$ and $s=4800$ in
\eqref{eq:explicit-path-feedback-upper-logsum} gives, rounding outwards,
\[
 0.01748608\le\Delta_N(8)\le0.01762813.
\]
The sampled mean is $0.01762459$: the lower and upper bounds are
$0.79\%$ below and $0.0201\%$ above this mean. At the dominant resolution
$q=5$, the expected fraction of empty cells is $87.44\%$, and even the
largest deficit threshold removes only about $0.67\%$ of the cell side
along each face. These features help explain the close bounds. At $N=128$,
the upper bound is $0.042741$, rounded upwards, compared with a sampled
mean of $0.039789$; the finite-$N$ envelope is less sharp at small $N$.

The bounds concern the exact expectation. At $N=2^{14}$, the sampled
mean exceeds the upper bound by $6.16\times10^{-6}$, or $0.54$ estimated
standard errors, consistent with sampling uncertainty. The shaded bands
show sample standard deviations across clouds; the standard error of
the 50-cloud mean is this standard deviation divided by $\sqrt{50}$.

\medskip
\paragraph*{Acknowledgements.} Some of the experiments have used the HPC resources at NYU and NYU Shanghai.

\bibliography{ref}

\appendix
\section{Technical Lemmata}

\begin{lemma}[An extension of \citeauthor*{fournier2015rate} \cite{fournier2015rate}]\label{lem:FG}
	Let $N \in \dbN^*$, $1 \le q < q'$, and $\bZ := (Z_1, \dots, Z_N)$ be a sequence of independent $\dbR^d$-valued random variables such that $\m_k := \dbP \circ Z_k^{-1} \in \cP_{q'}(\dbR^d)$ for all $k \in [N]^*$. Then, 
    denoting $\m^N := \frac{1}{N}\sum_{k=1}^N \m_k$ and $\m_\bZ^N:=\frac1N\sum_{k=1}^N\delta_{Z_k}$:
	$$ 
        \dbE\Big[\cW_q(\m^N, \m_\bZ^N)\Big] \le CM_{q'}^{1/q'}(\m^N)R_N, 
    $$
	where \(M_r(\nu):=\int_{\dbR^d}|x|^r\nu(dx)\), with $C$ a constant independent of $N$ and:
	\begin{eqnarray*}
		R_N := \left\{\begin{array}{ll}
			N^{-1/2q} + N^{-(q'-q)/qq'} \quad                   & \mbox{if} \ q > d/2 \ \mbox{and} \ q' \neq 2q,            \\
			N^{-1/2q} (\log(1+N))^{1/q} + N^{-(q'-q)/qq'} \quad & \mbox{if} \ q = d/2 \ \mbox{and} \ q' \neq 2q,            \\
			N^{-1/d} + N^{-(q'-q)/qq'} \quad                    & \mbox{if} \ 0 \le q < d/2 \ \mbox{and} \ q' \neq \frac{dq}{d-q}.
		\end{array}\right.
	\end{eqnarray*}
For the critical case $q=1$ and $q'=2$, we have:
\begin{equation}\label{eq:FG-second-moment}
    \dbE\Big[\cW_1(\m^N,\m_\bZ^N)\Big]
    \le C M_2^{1/2}(\m^N)
    \begin{cases}
        N^{-1/2}(\log(1+N))^{1/2}, & d=1,\\[1mm]
        N^{-1/2}(\log(1+N))^{3/2}, & d=2,\\[1mm]
        N^{-1/d}, & d\ge3,
    \end{cases}
\end{equation}
where $C$ depends only on $d$. No moment of order greater than two
is required.

The same bounds hold conditionally under conditional independence.
\end{lemma}
\proof
We follow the proof of \citeauthor*{fournier2015rate} \cite[Theorem 1]{fournier2015rate}.
We first spell out the modification needed to pass
from i.i.d.\ samples to independent, non-identically distributed samples,
and then give the additional summation for $q=1$, $q'=2$. In that proof,
after the standard dyadic decomposition of \(\dbR^d\) into shells and cells,
the only probabilistic input is the following estimate: for each cell \(A\),
one needs a bound on
\[
	\dbE\big[|\m_\bZ^N(A)-\m^N(A)|\big].
\]
We now prove that the same cell estimate as in the i.i.d.\ case remains valid
with \(\m^N=N^{-1}\sum_{k=1}^N\m_k\).

Let \(A\subset\dbR^d\) be Borel and set \(p_k:=\m_k(A)\). Then
\[
	\m_\bZ^N(A)=\frac1N\sum_{k=1}^N\1_{\{Z_k\in A\}},
	\qquad
	\m^N(A)=\frac1N\sum_{k=1}^Np_k.
\]
The random variables \(\1_{\{Z_k\in A\}}\) are independent Bernoulli random
variables, hence
\[
	\dbE\big[\m_\bZ^N(A)-\m^N(A)\big]=0,
	\qquad
	{\rm Var}\big(\m_\bZ^N(A)\big)
	=
	\frac1{N^2}\sum_{k=1}^Np_k(1-p_k)
	\le
	\frac{\m^N(A)}{N}.
\]
By Cauchy-Schwarz's inequality,
\[
	\dbE\big[|\m_\bZ^N(A)-\m^N(A)|\big]
	\le
	\Big(\frac{\m^N(A)}{N}\Big)^{1/2}.
\]
We also have the trivial bound
\[
	\dbE\big[|\m_\bZ^N(A)-\m^N(A)|\big]
	\le
	\dbE[\m_\bZ^N(A)]+\m^N(A)
	=
	2\m^N(A).
\]
Therefore
\[
	\dbE\big[|\m_\bZ^N(A)-\m^N(A)|\big]
	\le
	\min\left\{
		2\m^N(A),
		\Big(\frac{\m^N(A)}{N}\Big)^{1/2}
	\right\}.
\]
This is precisely the binomial cell estimate used in
\citeauthor*{fournier2015rate} \cite{fournier2015rate}; the binomial
structure is not used elsewhere in the dyadic summation. The remaining
deterministic part of the proof is therefore unchanged after replacing the
common law of the i.i.d.\ sample by \(\m^N\). The hypotheses needed for this
part are \(1\le q<q'\) and \(M_{q'}(\m^N)<\infty\), both of which hold by
assumption. The case $M_{q'}(\m^N)=0$ is
immediate. Otherwise, scaling all variables by $M_{q'}(\m^N)^{-1/q'}$
reduces the proof to $M_{q'}(\m^N)=1$. For the rescaled laws and the
dyadic shells $B_\ell$ used there, the tail estimate is
\[
    \m^N(B_\ell)\le C2^{-q'\ell}.
\]
Plugging the cell and tail estimates into the dyadic bound of
\citeauthor*{fournier2015rate}, and then restoring the original scale,
gives
\[
	\dbE\big[\cW_q^q(\m_\bZ^N,\m^N)\big]
	\le
	C M_{q'}^{q/q'}(\m^N)
	\left\{
	\begin{array}{ll}
		N^{-1/2}+N^{-(q'-q)/q'} & \mbox{if } q>d/2,\\[2mm]
		N^{-1/2}\log(1+N)+N^{-(q'-q)/q'} & \mbox{if } q=d/2,\\[2mm]
		N^{-q/d}+N^{-(q'-q)/q'} & \mbox{if } q<d/2.
	\end{array}
	\right.
\]
Since \(q\ge1\), Jensen's
inequality gives
\[
	\dbE\big[\cW_q(\m_\bZ^N,\m^N)\big]
	\le
	\Big(\dbE\big[\cW_q^q(\m_\bZ^N,\m^N)\big]\Big)^{1/q},
\]
which yields the stated estimate for \(\dbE[\cW_q(\m^N,\m_\bZ^N)]\). \\

We now focus on the case $q=1$, $q'=2$. For $d\ge3$, the moment order two is strictly above the critical value
$d/(d-1)$, so the preceding noncritical estimate yields
\eqref{eq:FG-second-moment}. We now consider $d=1,2$.
The case $M_2(\m^N)=0$ is immediate; otherwise, by scaling, we may
assume that $M_2(\m^N)=1$. Set
\[
    B_0:=(-1,1]^d,\qquad
    B_j:=(-2^j,2^j]^d\setminus(-2^{j-1},2^{j-1}]^d,
    \quad j\ge1,\qquad u_j:=\m^N(B_j).
\]
Since $|x|\ge2^{j-1}$ on $B_j$ for $j\ge1$, we have
\[
    \sum_{j\ge0}2^{2j}u_j
    \le u_0+4\int_{\dbR^d}|x|^2\m^N(dx)\le5.
\]
The dyadic transportation bound of
\cite[Lemmas 5 and 6]{fournier2015rate}, combined with the cell
estimate above, gives
\[
    \dbE\big[\cW_1(\m_\bZ^N,\m^N)\big]
    \le C\sum_{j\ge0}2^j S_d(u_j),\qquad
    S_d(u):=\sum_{\ell\ge0}2^{-\ell}
       \min\left\{2u,\,2^{d\ell/2}\sqrt{\frac{u}{N}}\right\}.
\]
Indeed, at level $\ell$ each shell is partitioned into at most
$2^{d\ell}$ cells, and Cauchy--Schwarz bounds the sum of the square
roots of their masses by $2^{d\ell/2}\sqrt{u_j}$.
For $u\in[0,1]$, summation over $\ell$ yields
\[
    S_d(u)\le C\min\left\{u,\sqrt{\frac{u}{N}}\,h_d(Nu)\right\},
    \qquad h_1(t):=1,\quad h_2(t):=\log(2+t).
\]
Indeed, the fact that $S_d(u) \le Cu$ is immediate. For $d=1$, the other bound proceeds from a
geometric sum. For $d=2$, take
$L=\lceil\frac12\log_2(2+Nu)\rceil$ and split the sum at $L$ to obtain
\[
    S_2(u)\le (L+1)\sqrt{\frac{u}{N}}+2u\,2^{-L}
    \le C\sqrt{\frac{u}{N}}\log(2+Nu).
\]
Now set $K=\lceil\frac12\log_2 N\rceil$. On the first $K+1$ shells,
Cauchy--Schwarz and the summed moment bound give
\[
    \sum_{j=0}^{K}2^j\sqrt{u_j}
    \le\sqrt{K+1}\left(\sum_{j=0}^{K}2^{2j}u_j\right)^{1/2}
    \le C\sqrt{\log(1+N)}.
\]
On the remaining shells,
\[
    \sum_{j>K}2^j u_j
    \le 2^{-K}\sum_{j>K}2^{2j}u_j
    \le C N^{-1/2}.
\]
Since $u_j\le1$ and $h_d$ is nondecreasing, it follows that
\[
    \dbE\big[\cW_1(\m_\bZ^N,\m^N)\big]
    \le C N^{-1/2}
       \left(h_d(N)\sqrt{\log(1+N)}+1\right).
\]
This gives the factors $(\log(1+N))^{1/2}$ for $d=1$ and
$(\log(1+N))^{3/2}$ for $d=2$. Restoring the original scale proves
\eqref{eq:FG-second-moment}.

We next justify the conditional form used in the common-noise arguments. Let
\(\cG\) be a sigma-field such that, conditionally on \(\cG\), the random
variables \(Z_1,\ldots,Z_N\) are independent with conditional laws
\(\m_1^\cG,\ldots,\m_N^\cG\).
Since $(\dbR^d)^N$ is Polish, the vector $\bZ$
has a regular conditional distribution given $\cG$. By conditional
independence, this distribution equals
$\bigotimes_{k=1}^N\m_k^\cG$ almost surely. Applying the preceding
bounds to this product law, for almost every realisation, gives the
same conditional estimates, including \eqref{eq:FG-second-moment},
with $\m^N$ replaced by $N^{-1}\sum_{k=1}^N\m_k^\cG$ and with
unchanged constants. \qed \\ 


The following lemma refines the previous result for measures on discrete path spaces.
\begin{lemma}[A dimension-uniform empirical estimate on path spaces]
\label{lem:FG-path-uniform} Let $p \ge 2$, and $Z_1,\ldots,Z_N$ be independent $E_p$-valued random variables with
respective laws $\m_1,\ldots,\m_N\in\cP_2(E_p)$, and set
\[
 \m^N:=\frac1N\sum_{i=1}^N\m_i,
 \qquad
 \m_{\bZ}^N:=\frac1N\sum_{i=1}^N\delta_{Z_i}.
\]
Then there is a constant $C_d\ge0$, depending only on $d$, such that
\begin{equation}\label{eq:FG-uniform-path}
 \dbE\left[
 \cW_{1,\infty,p}\big(\m^N,\m_{\bZ}^N\big)
 \right]
 \le
 C_d M_{2,\infty,p}^{1/2}(\m^N)
 N^{-\frac1{d(p+1)}}.
\end{equation}
In particular, $C_d$ is independent of $p$, $N$, and the laws
$(\m_i)_{i\le N}$.
 
The estimate also holds
conditionally whenever the variables are conditionally independent.
\end{lemma}

\begin{proof}
We first work in $\dbR^D$, $D\ge3$, with
\[
 |x|_{\max}:=\max_{1\le j\le D}|x_j|,
 \qquad
 M_{2,\max}(\nu):=\int_{\dbR^D}|x|_{\max}^2\,\nu(dx).
\]
We shall prove that, for independent $\dbR^D$-valued variables
$Z_1,\ldots,Z_N$,
\begin{equation}\label{eq:FG-uniform-max}
 \dbE\!\left[
   \cW_{1,\max}(\m^N,\m_{\bZ}^N)
 \right]
 \le C M_{2,\max}^{1/2}(\m^N)N^{-1/D},
\end{equation}
where $C$ is independent of $D$, $N$, and the individual laws.
If $M_{2,\max}(\m^N)=0$, the result is immediate. Otherwise,
by scaling, it suffices to consider
\[
 M_{2,\max}(\m^N)=1.
\]

\smallskip
\noindent
\emph{Step 1: The deterministic transport decomposition.}
As in \cite[Section~3]{fournier2023explicit}, set
\[
 B_0:=(-1,1]^D,
 \qquad
 B_j:=(-2^j,2^j]^D\setminus(-2^{j-1},2^{j-1}]^D,
 \quad j\ge1.
\]
Let $\mathcal Q_\ell$ be the dyadic partition of $B_0$ into
$2^{D\ell}$ cubes of side length $2^{1-\ell}$. Thus
$\mathcal Q_0=\{B_0\}$, the partitions are nested, and
\[
    \#\mathcal Q_\ell=2^{D\ell},
    \qquad
    \operatorname{diam}_{\max}(C^\ell)=2^{1-\ell},
    \quad C^\ell\in\mathcal Q_\ell.
\]
For $C^\ell\in\mathcal Q_\ell$, set
\[
    C_j^\ell:=(2^jC^\ell)\cap B_j,
    \qquad
    u_j:=\m^N(B_j),
    \qquad
    v_j:=\m_{\bZ}^N(B_j).
\]
We use the convention $0/0=0$.

For each $j$, start with
\[
    t_{j,B_0}:=u_j\wedge v_j.
\]
Recursively, if
$C^{\ell+1}\in\mathcal Q_{\ell+1}$ and
$C^\ell\in\mathcal Q_\ell$ are such that
$C^{\ell+1}\subset C^\ell$, set
\[
    t_{j,C^{\ell+1}}
    :=
    t_{j,C^\ell}
    \left(
        \frac{\m^N(C_j^{\ell+1})}{\m^N(C_j^\ell)}
        \wedge
        \frac{\m_{\bZ}^N(C_j^{\ell+1})}
             {\m_{\bZ}^N(C_j^\ell)}
    \right).
\]
The quantity $t_{j,C^\ell}$ is the mass kept together inside
$C_j^\ell$. In particular,
\[
    0\le t_{j,C^\ell}
    \le
    \m^N(C_j^\ell)\wedge\m_{\bZ}^N(C_j^\ell).
\]
The mass separated between levels $\ell$ and $\ell+1$ is
\[
    r_{j,\ell}
    :=
    \frac12
    \sum_{C^\ell\in\mathcal Q_\ell}
    t_{j,C^\ell}
    \sum_{\substack{
        C^{\ell+1}\in\mathcal Q_{\ell+1}\\
        C^{\ell+1}\subset C^\ell
    }}
    \left|
        \frac{\m^N(C_j^{\ell+1})}{\m^N(C_j^\ell)}
        -
        \frac{\m_{\bZ}^N(C_j^{\ell+1})}
             {\m_{\bZ}^N(C_j^\ell)}
    \right|.
\]
Since the child masses sum to the parent mass,
\[
 r_{j,\ell}
 =
 \sum_{F\in\mathcal Q_\ell}t_{j,F}
 -
 \sum_{C\in\mathcal Q_{\ell+1}}t_{j,C}.
\]
Consequently, for every integer $K\ge1$,
\begin{equation}\label{eq:FG-split-mass}
 \sum_{\ell=0}^{K-1}r_{j,\ell}
 \le u_j\wedge v_j.
\end{equation}

The coupling construction is the same as in
\cite[Proposition~3.2]{fournier2023explicit}.
The mass $r_{j,\ell}$ is transported inside a cell of diameter
at most $2^{j+1-\ell}$, while the mass remaining at level $K$
is transported over a distance at most $2^{j+1-K}$.
The unmatched masses of the sets $B_j$ contribute at most
$\sum_j2^j|u_j-v_j|$, by the triangle inequality through the origin.
Hence
\begin{align}
 \cW_{1,\max}(\m^N,\m_{\bZ}^N)
 &\le
 \sum_{j\ge0}2^j|u_j-v_j|
 +2\sum_{j\ge0}2^j
       \sum_{\ell=0}^{K-1}2^{-\ell}r_{j,\ell}
 \notag\\
 &\quad
 +2^{1-K}\sum_{j\ge0}2^j(u_j\wedge v_j).
 \label{eq:FG-deterministic-decomposition}
\end{align}
No independence or identical-distribution assumption enters
this construction.

Set
\[
 \rho_{j,\ell}:=\dbE[r_{j,\ell}],
 \qquad
 U_N:=\sum_{j\ge0}2^j\dbE[|u_j-v_j|].
\]
Taking expectations in
\eqref{eq:FG-deterministic-decomposition} gives
\begin{equation}\label{eq:FG-expected-decomposition}
 \dbE[\cW_{1,\max}(\m^N,\m_{\bZ}^N)]
 \le
 U_N
 +2\sum_{j\ge0}2^j
      \sum_{\ell=0}^{K-1}2^{-\ell}\rho_{j,\ell}
 +2^{1-K}\sum_{j\ge0}2^ju_j.
\end{equation}

\smallskip
\noindent
\emph{Step 2: The probabilistic estimates.}
We now establish the counterparts of
\cite[(4.5), (4.7), and (4.6)]{fournier2023explicit}:
\begin{align}
 U_N
 &\le K_N,
 \label{eq:FG-U-bound}\\
 \rho_{j,\ell}
 &\le
 \frac12\sum_{F\in\mathcal Q_\ell}
 \sum_{\substack{C\in\mathcal Q_{\ell+1}\\C\subset F}}
 \dbE\!\left[
   \left|
     \m_{\bZ}^N(C_j)
     -
     \frac{\m^N(C_j)}{\m^N(F_j)}
     \m_{\bZ}^N(F_j)
   \right|
 \right],
 \label{eq:FG-rho-child-bound}\\
 \rho_{j,\ell}
 &\le
 \frac12
 \left(\frac{2^{D(\ell+1)}u_j}{N}\right)^{1/2},
 \label{eq:FG-rho-count-bound}
\end{align}
where
\[
 K_N
 :=
 \left(
   2(1-u_0)\wedge\sqrt{\frac{1-u_0}{N}}
 \right)
 +
 \sum_{j\ge1}2^j
 \left(
   2u_j\wedge\sqrt{\frac{u_j}{N}}
 \right).
\]
We also have, directly from \eqref{eq:FG-split-mass},
\begin{equation}\label{eq:FG-rho-mass-bound}
 \sum_{\ell=0}^{K-1}\rho_{j,\ell}\le u_j.
\end{equation}

To prove \eqref{eq:FG-U-bound}, let $A\subset\dbR^D$ be Borel,
and write $p_i:=\m_i(A)$ and $\overline p:=\m^N(A)$.
Independence gives
\begin{align*}
 \dbE[\m_{\bZ}^N(A)]&=\overline p,\\
 \operatorname{Var}(\m_{\bZ}^N(A))
 &=
 \frac1{N^2}\sum_{i=1}^Np_i(1-p_i)\\
 &=
 \frac1N\left(
   \overline p-\frac1N\sum_{i=1}^Np_i^2
 \right)
 \le \frac{\overline p(1-\overline p)}{N}.
\end{align*}
Together with the elementary bounds obtained from $A$ and $A^c$,
this yields
\begin{equation}\label{eq:FG-shell-fluctuation}
 \dbE\!\left[
   |\m_{\bZ}^N(A)-\m^N(A)|
 \right]
 \le
 2\overline p
 \wedge 2(1-\overline p)
 \wedge
 \left(\frac{\overline p(1-\overline p)}N\right)^{1/2}.
\end{equation}
Applying this estimate to $B_0$ and to $B_j$, $j\ge1$, proves
\eqref{eq:FG-U-bound}.

Next, we prove \eqref{eq:FG-rho-child-bound}. Let
$C^\ell\in\mathcal Q_\ell$ and
$C^{\ell+1}\in\mathcal Q_{\ell+1}$ be such that
$C^{\ell+1}\subset C^\ell$. Since
\[
    t_{j,C^\ell}
    \le \m_{\bZ}^N(C_j^\ell),
\]
we have
\[
    t_{j,C^\ell}
    \left|
        \frac{\m^N(C_j^{\ell+1})}{\m^N(C_j^\ell)}
        -
        \frac{\m_{\bZ}^N(C_j^{\ell+1})}
             {\m_{\bZ}^N(C_j^\ell)}
    \right|
    \le
    \left|
        \m_{\bZ}^N(C_j^{\ell+1})
        -
        \frac{\m^N(C_j^{\ell+1})}{\m^N(C_j^\ell)}
        \m_{\bZ}^N(C_j^\ell)
    \right|.
\]
Summing over $C^{\ell+1}\subset C^\ell$, then over
$C^\ell\in\mathcal Q_\ell$, and taking expectations yields
\[
    \rho_{j,\ell}
    \le
    \frac12
    \sum_{C^\ell\in\mathcal Q_\ell}
    \sum_{\substack{
        C^{\ell+1}\in\mathcal Q_{\ell+1}\\
        C^{\ell+1}\subset C^\ell
    }}
    \dbE\!\left[
        \left|
            \m_{\bZ}^N(C_j^{\ell+1})
            -
            \frac{\m^N(C_j^{\ell+1})}{\m^N(C_j^\ell)}
            \m_{\bZ}^N(C_j^\ell)
        \right|
    \right].
\]

It remains to prove \eqref{eq:FG-rho-count-bound}.
This is where we replace the conditional binomial argument
of \cite{fournier2023explicit}.
For Borel sets $A\subset B$ with $\m^N(B)>0$, set
\[
 \theta:=\frac{\m^N(A)}{\m^N(B)},
 \qquad
 Y_i:=\1_{\{Z_i\in A\}}-\theta\1_{\{Z_i\in B\}}.
\]
The variables $Y_i$ need not be individually centred, but
\[
 \sum_{i=1}^N\dbE[Y_i]
 =N\bigl(\m^N(A)-\theta\m^N(B)\bigr)=0.
\]
Moreover,
\begin{align*}
 \sum_{i=1}^N\dbE[Y_i^2]
 &=
 N(1-\theta)^2\m^N(A)
 +N\theta^2\bigl(\m^N(B)-\m^N(A)\bigr)\\
 &=
 N\m^N(B)\theta(1-\theta)
 \le N\m^N(A).
\end{align*}
Thus independence and the Cauchy--Schwarz inequality imply
\begin{align}
 \dbE\!\left[
   |\m_{\bZ}^N(A)-\theta\m_{\bZ}^N(B)|
 \right]
 &=
 \frac1N\dbE\!\left[\left|\sum_{i=1}^NY_i\right|\right]
 \notag\\
 &\le
 \frac1N\left(\sum_{i=1}^N\operatorname{Var}(Y_i)\right)^{1/2}
 \le \left(\frac{\m^N(A)}N\right)^{1/2}.
 \label{eq:FG-child-parent-fluctuation}
\end{align}
If $\m^N(B)=0$, both empirical masses vanish almost surely.

Applying \eqref{eq:FG-child-parent-fluctuation} with
$A=C_j$ and $B=F_j$ in
\eqref{eq:FG-rho-child-bound}, we obtain
\begin{align*}
 \rho_{j,\ell}
 &\le
 \frac1{2\sqrt N}
 \sum_{C\in\mathcal Q_{\ell+1}}\sqrt{\m^N(C_j)}\\
 &\le
 \frac1{2\sqrt N}
 \left(
   \#\mathcal Q_{\ell+1}
   \sum_{C\in\mathcal Q_{\ell+1}}\m^N(C_j)
 \right)^{1/2}\\
 &=
 \frac12
 \left(\frac{2^{D(\ell+1)}u_j}{N}\right)^{1/2}.
\end{align*}
This proves \eqref{eq:FG-rho-count-bound}.
The two variance computations above are the only probabilistic
modifications needed for independent, non-identically distributed
variables.

\smallskip
\noindent
\emph{Step 3: Summation with a dimension-uniform constant.}
Rather than optimise the numerical constant as in
\cite{fournier2023explicit}, we sum the preceding bounds directly.

By \eqref{eq:FG-rho-mass-bound} and
\eqref{eq:FG-rho-count-bound},
\[
 \sum_{\ell=0}^{K-1}2^{-\ell}\rho_{j,\ell}
 \le S_D(u_j),
\]
where, for $u\in[0,1]$,
\[
 S_D(u)
 :=
 \sum_{\ell\ge0}2^{-\ell}
 \left(
   u\wedge
   2^{D(\ell+1)/2-1}\sqrt{\frac uN}
 \right).
\]
We claim that
\begin{equation}\label{eq:FG-uniform-series}
 S_D(u)\le C u^{1-1/D}N^{-1/D},
 \qquad D\ge3,
\end{equation}
with an absolute constant $C$.

If $Nu\le1$, then
\[
 S_D(u)\le2u\le2u^{1-1/D}N^{-1/D}.
\]
If $Nu>1$, set
\[
 L:=\left\lfloor\frac{\log_2(Nu)}D\right\rfloor.
\]
Using the square-root bound for $\ell<L$ and the bound by $u$
for $\ell\ge L$, we obtain
\begin{align*}
 S_D(u)
 &\le
 2^{D/2-1}\sqrt{\frac uN}
 \sum_{\ell=0}^{L-1}2^{(D/2-1)\ell}
 +u\sum_{\ell\ge L}2^{-\ell}\\
 &\le
 \frac{1}{1-2^{1-D/2}}
 \sqrt{\frac uN}\,2^{(D/2-1)L}
 +2^{1-L}u\\
 &\le
 \left(
   \frac1{1-2^{-1/2}}+4
 \right)u^{1-1/D}N^{-1/D}.
\end{align*}
Here we used $D\ge3$ and
$2^{DL}\le Nu<2^{D(L+1)}$.
This proves \eqref{eq:FG-uniform-series}. The mass-fluctuation term has the same rate.
Indeed, for $D\ge3$,
\[
 2u\wedge\sqrt{\frac uN}
 \le
 (2u)^{1-2/D}
 \left(\sqrt{\frac uN}\right)^{2/D}
 \le 2u^{1-1/D}N^{-1/D}.
\]
Therefore, since $N^{-1/2}\le N^{-1/D}$,
\[
 K_N
 \le
 N^{-1/D}
 \left(
   1+2\sum_{j\ge1}2^ju_j^{1-1/D}
 \right).
\]
Substituting these estimates into
\eqref{eq:FG-expected-decomposition} gives
\begin{align}
 \dbE[\cW_{1,\max}(\m^N,\m_{\bZ}^N)]
 &\le
 CN^{-1/D}
 \left(
   1+\sum_{j\ge0}2^ju_j^{1-1/D}
 \right)
 \notag\\
 &\quad
 +2^{1-K}\sum_{j\ge0}2^ju_j.
 \label{eq:FG-before-moment-sum}
\end{align}

The normalisation $M_{2,\max}(\m^N)=1$ implies
\[
 \sum_{j\ge0}2^{2j}u_j
 \le
 u_0+4\int_{\dbR^D}|x|_{\max}^2\,\m^N(dx)
 \le5.
\]
Hölder's inequality, with conjugate exponents
$D/(D-1)$ and $D$, now yields
\begin{align*}
 \sum_{j\ge0}2^ju_j^{1-1/D}
 &=
 \sum_{j\ge0}
 (2^{2j}u_j)^{1-1/D}\,
 2^{-j(1-2/D)}\\
 &\le
 \left(\sum_{j\ge0}2^{2j}u_j\right)^{1-1/D}
 \left(\sum_{j\ge0}2^{-j(D-2)}\right)^{1/D}\\
 &\le
 5^{1-1/D}
 \bigl(1-2^{-(D-2)}\bigr)^{-1/D},
\end{align*}
which is bounded uniformly in $D$. Note also that $\sum_j2^ju_j<\infty$.
Letting $K\to\infty$ in \eqref{eq:FG-before-moment-sum} then proves, for some constant $C$ independent of $D$,
\[
 \dbE[\cW_{1,\max}(\m^N,\m_{\bZ}^N)]
 \le CN^{-1/D}
\]
under the normalisation.
Rescaling the variables proves \eqref{eq:FG-uniform-max}.

\smallskip
\noindent
\emph{Step 4: Path spaces and conditional estimates.}
Identify $E_p=(\dbR^d)^{p+1}$ with $\dbR^D$,
where $D=d(p+1)$, and define
\[
 |\o|_{\max}
 :=
 \max_{\substack{0\le k\le p\\1\le j\le d}}|\omega_k^j|.
\]
Since $|\omega|_{\max}
 \le|\omega|_{\infty,p}
 \le\sqrt d\,|\omega|_{\max},$
we have:
\[
 \cW_{1,\infty,p}(\nu,\nu')
 \le\sqrt d\,\cW_{1,\max}(\nu,\nu'),
 \qquad
 M_{2,\max}(\nu)\le M_{2,\infty,p}(\nu).
\]
Since $p\ge2$ implies $D\ge3$,
\eqref{eq:FG-uniform-max} gives
\eqref{eq:FG-uniform-path}, with $C_d=C\sqrt d$.

Finally, suppose that $Z_1,\ldots,Z_N$ are independent
conditionally on a sigma-field $\cG$.
Let $\m_i^{\cG}$ be their regular conditional laws and set
\[
 \overline\m^{\cG}:=\frac1N\sum_{i=1}^N\m_i^{\cG}.
\]
The conditional law of $(Z_1,\ldots,Z_N)$ is
$\bigotimes_{i=1}^N\m_i^{\cG}$ almost surely.
Applying the preceding deterministic-law estimate to this
product law gives
\[
 \dbE\!\left[
   \cW_{1,\infty,p}
      (\overline\m^{\cG},\m_{\bZ}^N)
   \,\middle|\,\cG
 \right]
 \le
 C_d M_{2,\infty,p}^{1/2}(\overline\m^{\cG})
 N^{-1/[d(p+1)]},
\]
with the same constant. This proves the conditional assertion.
\end{proof}

\section{Proofs for the explicit path-dependent example}
\label{app:explicit-path-feedback-bounds}

\subsection{Optimal feedback and convergence rate}
\label{app:explicit-path-feedback-proof}

We use the model and notation of
Section~\ref{subsec:explicit-path-feedback-example}. We prove Proposition~\ref{prop:explicit-path-feedback-gap}.

\proof
First, consider any admissible feedback policy, and couple its controlled
paths with paths under $\boldsymbol a^\star$ using identical initial states
and innovations $\xi_{n+1}^i$. Put
$\delta_n^i:=a_n^i-\phi_n(X_{0:n}^i)$ along the arbitrary controlled path.
By the definition of $R$, the corresponding residual paths are
\[
 R(X_{0:p}^i)=(x_i,\xi_1^i+\delta_0^i,\ldots,
                         \xi_p^i+\delta_{p-1}^i),
 \qquad
 R(X_{0:p}^{i,\star})=(x_i,\xi_1^i,\ldots,\xi_p^i).
\]
The coupling by particle index and \eqref{eq:multiscale-path-lipschitz} give,
pathwise, writing $m_{R(\bX)}^N=N^{-1}\sum_i\delta_{R(X_{0:p}^i)}$,
\[
 H_D\big(m_{R(\bX)}^N\big)
 \ge H_D\big(m_{R(\bX^\star)}^N\big)
       -\frac1N\sum_{i=1}^N\max_{0\le n<p}|\delta_n^i|.
\]
Since $\rho>\lambda$ and
$\max_n|\delta_n^i|\le\sum_n|\delta_n^i|$, the reward of the arbitrary
policy is no larger than that of $\boldsymbol a^\star$ for each realisation.
This establishes optimality even when every action depends on the full
particle history. In the mean-field problem, coupling the two residual laws
by the common initial state and innovations gives
$\cW_{1,\infty,p}(R_\#\cL(X_{0:p}^a),
R_\#\cL(X_{0:p}^{\star}))
\le\dbE[\max_n|a_n-\phi_n(X_{0:n})|]$; the same penalty comparison proves
mean-field optimality. Both arguments apply from any intermediate stopped
path.

Under the optimal feedback, every future residual coordinate equals its
innovation. The map $R$ is Lipschitz on stopped paths with constant at most
$1+\sup_n\operatorname{Lip}(B_n)+\sup_n\operatorname{Lip}(\phi_n)$.
Coupling two initial stopped-path laws and then using the same future
innovations therefore shows that all $V_n$ have a common
$\cW_{1,\infty,n}$-Lipschitz constant, independent of $p$. Moreover,
$|X_{n+1}|\le1+A+\sup_n\|B_n\|_\infty$ under every policy, so the
second-moment condition of Assumption~\ref{assum:thm1-NM}{\rm(ii)} holds
uniformly in $p$. Finally, the explicit optimal-policy formula and
\eqref{eq:multiscale-path-lipschitz} make $V_0^N$ continuous in its initial
configuration. This verifies Assumption~\ref{assum:thm1-NM}.

For the specified $\bx$, optimality gives
$V_0(m_{\bx}^N)=-\lambda H_D(\bar\n_N)$ and
$V_0^N(\bx)=-\lambda\dbE[H_D(\widehat\n_N)]$.
Convexity of $H_D$ and $\dbE\widehat\n_N=\bar\n_N$ prove the last
inequality in \eqref{eq:explicit-path-feedback-gap}. For the upper bound, write
$S_q(\n,\n'):=\sum_{Q\in\cQ_q}|\int\psi_{q,Q}\,d(\n-\n')|$.
The triangle inequality and the definition of $H_D$ give
\[
 \Delta_N(p)/\lambda
 \le\dbE\sup_{q\in\cS} S_q(\widehat\n_N,\bar\n_N)
 \le\sum_{q\in\cS}\dbE S_q(\widehat\n_N,\bar\n_N).
\]
At resolution $q$, put $h=1/q$ and $K=h^{-D}$. Conditional on any fixed
initial midpoint, the future coordinates are uniform, and integration of
the minimum of their distances to the cell boundary gives
\[
 \dbE\sum_{Q\in\cQ_q}\psi_{q,Q}(Z_i)
 \le\frac{h}{2D},\qquad
 \dbE\sum_{Q\in\cQ_q}\psi_{q,Q}(Z_i)^2
 \le\frac{h^2}{2D(D+1)},
 \quad Z_i=(x_i,\xi_1^i,\ldots,\xi_p^i).
\]
Using independence and Cauchy--Schwarz for the $K$ centred cell sums,
and alternatively bounding their absolute values by the sums of their
nonnegative terms, yields
\[
 \dbE S_q(\widehat\n_N,\bar\n_N)
 \le\min\!\left\{
 \frac{q^{D/2-1}}{\sqrt{2D(D+1)N}},\qquad
 \frac{1}{Dq}\right\}.
\]
Write $a=D/2-1>0$ and $j_0=\lfloor(\log_2N)/D\rfloor$.
There are at most four distinct $q\in\cS$ in each octave
$[2^j,2^{j+1})$. For $j<j_0$, bound $q^a$ by $2^{(j+1)a}$ and sum the
first term geometrically. For $j\ge j_0$, bound $q^{-1}$ by $2^{-j}$
and sum the second term. Since
$2^{j_0}\le N^{1/D}<2^{j_0+1}$, this gives the conservative bound
\begin{equation}\label{eq:explicit-path-feedback-upper-constant}
 \Delta_N(p)\le\lambda C_D^{\rm dense}N^{-1/D}.
\end{equation}
Both terms in the definition of $C_D^{\rm dense}$ decrease with $D\ge3$,
so $C_D^{\rm dense}\le C_3^{\rm dense}$, proving the stated uniformity in $p$.

For the lower bound, the midpoint coupling of $m_{\bx}^N$ with $U[0,1]$
and identical future innovations gives
\begin{equation}\label{eq:explicit-path-feedback-initial-error}
 H_D(\bar\n_N)\le\cW_{1,\infty,p}(\bar\n_N,U_D)
 \le\frac{1}{4N}.
\end{equation}
Choose $j=\lceil(\log_2 N)/D\rceil$ and the admissible dyadic
resolution $q=2^j\in\cS$. With $h=1/q$,
$N^{-1/D}/2<h\le N^{-1/D}$ and $Nh^D\le1$. Each cube of $\cQ_q$ contains
at most $Nh+1$ of the fixed initial positions in its first coordinate.
For any one such cube, the probability that none of its eligible particles
has all $D-1$ innovation coordinates in the cube is at least
$(1-h^{D-1})^{Nh+1}$. In fact, with $u=h^{D-1}\le1/4$, we have
$(Nh+1)u\le Nh^D+h^{D-1}\le5/4$ and hence
\[
 (1-u)^{Nh+1}\ge
 \exp\!\left(-\frac{(Nh+1)u}{1-u}\right)\ge e^{-5/3}.
\]
Every empty cube contributes
$h^{D+1}/[2(D+1)]$ to $H_D(\widehat\n_N)$ by
\eqref{eq:multiscale-tent-integral}. Summing over the $h^{-D}$ cubes yields
\[
 \dbE H_D(\widehat\n_N)
 \ge\frac{h}{2(D+1)}(1-h^{D-1})^{Nh+1}
 \ge\frac{e^{-5/3}}{4(D+1)}N^{-1/D}.
\]
Subtracting \eqref{eq:explicit-path-feedback-initial-error} and using
$N^{1-1/D}\ge2(D+1)e^{5/3}$ proves the stated lower bound for
$D=p+1\ge3$. \qed

\subsection{Finite-sample bounds}

We retain the notation of
Proposition~\ref{prop:explicit-path-feedback-gap}. In particular,
\(D=p+1\), \(x_i=(i-\tfrac12)/N\), and
\(Z_i=(x_i,\xi_1^i,\ldots,\xi_p^i)\), so that
\(\widehat\nu_N=N^{-1}\sum_{i=1}^N\delta_{Z_i}\).

\begin{corollary}[Finite-sample bounds]\label{cor:explicit-path-feedback-finite-bounds}
Write $\cS=\{q_1<q_2<\cdots\}$ and fix integers $M\ge2$ and $R\ge1$.
For $q\ge2$, set $a_q=\lfloor N/q\rfloor$, $r_q=N-a_qq$, and
\[
 F_{N,p}(q):=\frac{(q-r_q)(1-q^{-p})^{a_q}
                    +r_q(1-q^{-p})^{a_q+1}}q,
 \qquad
 \ell_{N,p}(q):=\frac{F_{N,p}(q)}{(D+1)q}-\frac1{2N}.
\]
Also define
\[
 b_N(q):=\min\left\{
 \frac{q^{D/2-1}}{\sqrt{2D(D+1)N}},\frac1{Dq}\right\},
 \qquad
 \tau_M:=\frac{1/2+1/[2(D+1)]}{q_{M+1}}.
\]
For $q\in\cS$, set $\beta_q:=q^{-(D+1)}/[2(D+1)]$. For
$0<t\le\beta_q$, define
\[
 w_q(t):=(q^{-1}-2Nt)_+,\qquad
 G_{N,q}(t):=\big(1-w_q(t)^{D-1}\big)^{(Nw_q(t)-1)_+}.
\]
Using $R$ equally spaced deficit thresholds, define the finite sum
\begin{equation}\label{eq:explicit-path-feedback-deficit-sum}
 u_{N,R}(q):=\frac1{(D+1)qR}
       \sum_{r=1}^R G_{N,q}\left(\frac{r\beta_q}{R}\right),
 \qquad
 \widehat b_{N,R}(q):=\min\{b_N(q),u_{N,R}(q)\}.
\end{equation}
For the fluctuation bound, set
\[
 v_{N,q}:=\frac1{2D(D+1)Nq^2},\qquad
 c_{N,q}:=\frac{D+1}{2DNq},
\]
and, for $s>0$, put
\begin{equation}\label{eq:explicit-path-feedback-log-moment}
 K_{N,q}(s):=\min\left\{
 \frac{s^2}{8Nq^2},\quad
 \frac{v_{N,q}}{c_{N,q}^2}
       \big(e^{s c_{N,q}}-1-s c_{N,q}\big)\right\}.
\end{equation}
Then, writing
\begin{equation}\label{eq:explicit-path-feedback-upper-logsum}
 U_{N,M,R}(s):=\frac1s\log\left(
 e^{s\tau_M}+\sum_{j=1}^M
 \exp\left\{s\widehat b_{N,R}(q_j)+K_{N,q_j}(s)\right\}\right),
\end{equation}
for every $N\ge1$ and $p\ge2$ we have
\begin{equation}\label{eq:explicit-path-feedback-finite-bounds}
 \lambda\max\left\{0,\max_{2\le j\le M}\ell_{N,p}(q_j)\right\}
 \le\Delta_N(p)
 \le\lambda\inf_{s>0}U_{N,M,R}(s).
\end{equation}
The choices of $M$, $R$ and $s$ affect only the evaluation of these
bounds; the payoff still uses every resolution in $\cS$. Any fixed $s>0$ in
\eqref{eq:explicit-path-feedback-upper-logsum} gives a valid upper bound.
\end{corollary}
\proof
\emph{Lower bound.} At a fixed resolution $q$, write
$Y_Q=\int\psi_{q,Q}\,d\widehat\nu_N$ and
$b=\int\psi_{q,Q}\,dU_D$. The identity
\[
 \sum_Q|Y_Q-b|=\sum_Q(Y_Q-b)+2\sum_Q(b-Y_Q)_+
\]
and $\left|\sum_Q\dbE(Y_Q-b)\right|\le H_D(\bar\nu_N)$ give
\[
 \Delta_N(p)/\lambda
 \ge 2b\,\dbE[\text{number of empty cubes}]-2H_D(\bar\nu_N).
\]
Exactly $r_q$ first-coordinate cells contain $a_q+1$ initial midpoints,
and the remaining $q-r_q$ contain $a_q$. Conditional on eligibility in
such a cell, each particle chooses any specified future-coordinate cell
with probability $q^{-p}$. Thus $F_{N,p}(q)$ is the expected fraction of
empty cubes. Substituting the tent integral and
\eqref{eq:explicit-path-feedback-initial-error} proves the lower bound.

\emph{Expected discrepancy at a fixed resolution.} Put
$A_q=\sum_{Q\in\cQ_q}|\int\psi_{q,Q}\,d(\widehat\nu_N-U_D)|$ and
$X_q=A_q-H_D(\bar\nu_N)$. The proof of
Proposition~\ref{prop:explicit-path-feedback-gap} gives
$\dbE X_q\le b_N(q)$, since
$X_q\le S_q(\widehat\nu_N,\bar\nu_N)$. To obtain a second bound on
this mean, use the identity above with $b=\beta_q$. For a threshold
$0<t\le\beta_q$ with $w_q(t)>0$, a particle in the concentric subcube
of $Q$ of side $w_q(t)$ satisfies $\psi_{q,Q}(Z_i)\ge Nt$. Its
contribution alone makes $Y_Q\ge t$. Hence $Y_Q<t$ requires this
central subcube to be empty. Its first-coordinate interval contains at
least $(Nw_q(t)-1)_+$ initial midpoints. Each eligible particle independently
places its $D-1$ future coordinates in the central intervals with
probability $w_q(t)^{D-1}$. Therefore $\dbP(Y_Q<t)\le G_{N,q}(t)$.
If $w_q(t)=0$, this inequality follows from $G_{N,q}(t)=1$.

The deficit is the integral of its threshold indicators. Since
$G_{N,q}$ is nondecreasing, the right Riemann sum bounds this integral
from above:
\[
 \dbE(\beta_q-Y_Q)_+
 =\int_0^{\beta_q}\dbP(Y_Q<t)\,dt
 \le\int_0^{\beta_q}G_{N,q}(t)\,dt
 \le\frac{\beta_q}{R}\sum_{r=1}^R
                     G_{N,q}\left(\frac{r\beta_q}{R}\right).
\]
Summing over all $q^D$ cubes and using
$\sum_Q\dbE(Y_Q-\beta_q)\le H_D(\bar\nu_N)$ gives
$\dbE X_q\le u_{N,R}(q)$, and hence
$\dbE X_q\le\widehat b_{N,R}(q)$. Every finite $R$ gives a valid
upper bound; $R=1$ charges the full deficit whenever the smallest central
subcube is empty. The finite sums converge to the integral as
$R\to\infty$. Their excess over $2q^D\int_0^{\beta_q}G_{N,q}(t)\,dt$
is at most $1/[(D+1)qR]$.

\emph{Fluctuations at a fixed resolution.} Replacing one independent
residual sample changes $X_q$ by at most $1/(Nq)$: the old and new points
each contribute to at most one tent, of height at most $1/(2q)$. The
bounded-differences exponential-moment estimate therefore gives, for $s>0$,
\[
 \dbE e^{s(X_q-\dbE X_q)}\le e^{s^2/(8Nq^2)}.
\]
We also retain the smaller second moments of the tent contributions.
Let $h=1/q$ and $T_i:=\sum_Q\psi_{q,Q}(Z_i)$. A point contributes to
at most one tent, so $0\le T_i\le h/2$. Uniformity of the $D-1$ future
coordinates gives
$\dbP(T_i>t)\le(1-2qt)^{D-1}$ for $0\le t\le h/2$. Integrating
this tail, and then its product with $2t$, yields
\begin{equation}\label{eq:explicit-path-feedback-tent-moments}
 \dbE T_i\le\frac{h}{2D},\qquad
 \dbE T_i^2\le\frac{h^2}{2D(D+1)}.
\end{equation}

To use these moments for the nonlinear quantity $A_q$, reveal the
independent samples one at a time. Write
$\mathcal G_i:=\sigma(Z_1,\ldots,Z_i)$, with $\mathcal G_0$ trivial, and
\[
 d_i:=\dbE[A_q\mid\mathcal G_i]
             -\dbE[A_q\mid\mathcal G_{i-1}].
\]
Remove the $i$th atom without changing the denominator $N$, defining
\[
 A_q^{(-i)}:=\sum_Q\left|
       \frac1N\sum_{j\ne i}\psi_{q,Q}(Z_j)-\beta_q\right|.
\]
The triangle inequality gives $|A_q-A_q^{(-i)}|\le T_i/N$.
Independence gives
$\dbE[A_q^{(-i)}\mid\mathcal G_i]
 =\dbE[A_q^{(-i)}\mid\mathcal G_{i-1}]$.
Thus $g_i:=\dbE[A_q-A_q^{(-i)}\mid\mathcal G_i]$ satisfies
$d_i=g_i-\dbE[g_i\mid\mathcal G_{i-1}]$ and $|g_i|\le T_i/N$.
The conditional second moment of $d_i$ is the conditional variance of
$g_i$, which is bounded by $\dbE[g_i^2\mid\mathcal G_{i-1}]$.
Independence of $Z_i$ from $\mathcal G_{i-1}$ and
\eqref{eq:explicit-path-feedback-tent-moments} therefore imply
\[
 \dbE[d_i^2\mid\mathcal G_{i-1}]
 \le\frac{\dbE T_i^2}{N^2}\le\frac{v_{N,q}}N,
 \qquad
 d_i\le\frac{h/2+\dbE T_i}{N}\le c_{N,q}.
\]
For $x\le c$ and $s,c>0$,
\[
 e^{sx}\le1+sx+
       \frac{x^2}{c^2}\big(e^{sc}-1-sc\big),
\]
as follows from
$e^{sx}-1-sx=s^2x^2\int_0^1(1-u)e^{sux}\,du$.
Apply this inequality conditionally to the centred increments $d_i$,
using the preceding bounds on $d_i$ and its conditional second moment.
Iterating over $i$ and using
$\sum_i d_i=X_q-\dbE X_q$ yields
\[
 \log\dbE e^{s(X_q-\dbE X_q)}
 \le\frac{v_{N,q}}{c_{N,q}^2}
        \big(e^{s c_{N,q}}-1-s c_{N,q}\big).
\]
Together with the bounded-differences estimate, this gives
$\dbE e^{s(X_q-\dbE X_q)}\le e^{K_{N,q}(s)}$.

\emph{Maximum over resolutions.} Since
$A_q\le[1/2+1/(2(D+1))]/q$, all resolutions beyond $q_M$
contribute at most $\tau_M$. Applying the exponential-moment bound to
$X_{q_1},\ldots,X_{q_M}$ and the constant $\tau_M$ yields
\[
 \dbE\max(X_{q_1},\ldots,X_{q_M},\tau_M)
 \le\frac1s\log\left(e^{s\tau_M}
               +\sum_{j=1}^M\dbE e^{sX_{q_j}}\right)
 \le U_{N,M,R}(s).
\]
The first inequality follows by bounding the exponential of the maximum
by the sum of exponentials and applying Jensen's inequality to the
logarithm. It requires no independence across resolutions. This maximum
bounds $\Delta_N(p)/\lambda$ in expectation. Taking the infimum over
$s>0$ proves the upper bound. \qed

The bounds have a direct occupancy interpretation.
At a fixed resolution, the identity in the proof counts the empty-cell
deficits twice: in expectation, their missing mass is accompanied by
excess mass in other cells, up to the deterministic midpoint-law correction.
The lower bound omits the deficits of occupied cells whose tent mass is
below $\beta_q$, and the possible gain from choosing the resolution
separately for each cloud. When the mean count per cell $N/q^D$ is small,
most cells are empty, and a single particle away from the cell faces
already supplies the target tent mass. At threshold $t$, the central
subcube removes a strip of width $Nt$ along each face. Integrating over
thresholds measures the size of a possible deficit, rather than charging
its full size whenever the smallest central subcube is empty. Several
small particle contributions can also add up to the target mass; the
upper bound remains conservative because it only uses the certificate
supplied by one particle.

The fluctuation estimate improves for a different reason. The largest
possible tent height is $h/2$, but a typical point in a high-dimensional
cube is close to at least one face. The uniform future coordinates give
moment bounds of order $h/D$ and $h^2/D^2$. The martingale argument
transfers these moments to the discrepancy even though it is a nonlinear
function of all particles. Thus the upper bound need not charge typical
clouds for the largest possible change of one particle. These moments are
analytic model bounds, independent of the Monte Carlo estimates. This
improvement
matters especially at small $N$: fluctuations are bounded at an
$N^{-1/2}$ scale for each fixed resolution, faster than the principal
$N^{-1/D}$ gap. Competition between resolutions can still contribute,
and neither refinement asserts equality of the bounds and the value gap.

\section{Uniform time discretisation for path-dependent particle control}
\label{sec:filippov-time-discretisation}

We use the setting and notation of
Sections~\ref{subsec:uncontrolled-volatility}
and~\ref{subsec:discrete-time-approximations}.
This appendix establishes a time-discretisation estimate, uniform in $N$,
for the particle problem \eqref{N-uncontrolled-vol-pb} and its Euler
approximation \eqref{eq:metric-N-euler-value}.
The argument adapts that of \citeauthor{bokanowski2026numerical}
\cite{bokanowski2026numerical} to the $N$-particle framework, using the
Filippov convexity condition in
Assumption~\ref{assum:filippov-time-discretisation}, without requiring
time regularity of an optimal control.

Write $\dbF^N=(\cF_t^N)_{t\le T}$ for the augmented joint Brownian
filtration underlying $\cA_N$ in
Section~\ref{subsec:uncontrolled-volatility}.
For a fixed initial configuration $\bx\in(\dbR^d)^N$, denote by
$J^N(\bx,\balpha)$ and $J^{N,\pi}(\bx,\balpha^\pi)$ the expected
rewards inside the suprema in \eqref{N-uncontrolled-vol-pb} and
\eqref{eq:metric-N-euler-value} at $n=0$, respectively.
For a continuous path $\omega$, we use the shorthand
$\ell_{\pi,k}(\omega):=\ell_{\pi,k}(\omega_{t_0},\ldots,\omega_{t_k})$
for the interpolation map of
Section~\ref{subsec:discrete-time-approximations}.

\begin{lemma}[Uniform time-discretisation error]\label{lem:filippov-time-discretisation}
Let Assumption \ref{assum:filippov-time-discretisation} hold. Then there is a
constant $C\ge0$, depending only on $T,d$ and $L$, such that, for every
$N\ge1$, every uniform grid $\pi$ with $|\pi|\le1$, and every
$\bx\in(\dbR^d)^N$,
\begin{equation}\label{eq:filippov-value-error}
 \left|V_0^N(\bx)-U_0^{N,\pi}(\bx)\right|
 \le C\big(1+m_2^N(\bx)\big)|\pi|^{1/4}.
\end{equation}
In particular, the constant is independent of the number of particles.
\end{lemma}

\proof
Throughout the proof, $C$ denotes a constant which may change from line to
line but is independent of $N$, $\pi$, and the controls.
The empirical coupling estimate \eqref{eq:metric-bridge}, together with
the linear growth implied by
Assumption~\ref{assum:filippov-time-discretisation} and standard SDE
and Euler estimates, yields
\begin{equation}\label{eq:filippov-moment-estimate}
 \sup_{\balpha\in\cA_N}
\frac1N\sum_{i=1}^N\dbE\left[|X^{i,\balpha}|_\infty^2\right]+
 \sup_{\balpha^\pi\in\cA_N^\pi}
 \frac1N\sum_{i=1}^N\dbE\left[
 |\ell_\pi(X^{i,\pi,\balpha^\pi})|_\infty^2
 \right]
 \le C\big(1+m_2^N(\bx)\big).
\end{equation}
Due to the normalisation in $m_2^N$ and to
\eqref{eq:metric-bridge}, the constant $C$ is indeed independent of $N$.

\textit{Step 1: From a continuous-time control to a grid control.}
Fix $\balpha\in\cA_N$ and write $\bX:=\bX^{\balpha}$. For every $k<p$ and
$i\in[N]^*$, set
\[
 \o_k^i:=\ell_{\pi,k}(X^{i,\balpha}), \qquad
 \bo_k:=(\o_k^1,\ldots,\o_k^N), \qquad
 m_k:=m_{\bo_k}^N.
\]
Define the $\cF_{t_k}^N$-measurable random variables
\begin{align*}
 B_k^i
 :=\frac{1}{|\pi|}\dbE\left[
 \int_{t_k}^{t_{k+1}}
 b_{t_k}(\o_k^i,m_k,\a_t^i)dt
 \,\middle|\,\cF_{t_k}^N\right], \quad F_k^i
 :=\frac{1}{|\pi|}\dbE\left[
 \int_{t_k}^{t_{k+1}}
 f_{t_k}(\o_k^i,m_k,\a_t^i)dt
 \,\middle|\,\cF_{t_k}^N\right].
\end{align*}
For fixed $(t_k,\o_k^i,m_k)$, the random vector $\big(b_{t_k}(\o_k^i,m_k,\a_t^i),
 f_{t_k}(\o_k^i,m_k,\a_t^i)\big)$
takes its values in the closed convex set $\cK(t_k,\o_k^i,m_k)$ by Assumption \ref{assum:filippov-time-discretisation} (iv). Its time
average belongs to this set by convexity, and its conditional expectation
given $\cF_{t_k}^N$ still belongs to it because this random closed convex set
is $\cF_{t_k}^N$-measurable. After fixing $\cF_{t_k}^N$-measurable versions of $B_k^i$ and $F_k^i$,
define
\[
 \Phi_k^i(a)
 :=
 \left|
 b_{t_k}(\o_k^i,m_k,a)-B_k^i
 \right|^2
 +
 \left(
 F_k^i-f_{t_k}(\o_k^i,m_k,a)
 \right)_+^2,
 \qquad a\in\dbA.
\]
The map $(\omega,a)\mapsto\Phi_k^i(\omega,a)$ is
$\cF_{t_k}^N\otimes\cB(\dbA)$-measurable and is continuous in $a$.
Moreover, the preceding inclusion in
$\cK(t_k,\o_k^i,m_k)$ implies that
$\min_{a\in\dbA}\Phi_k^i(a)=0$ almost surely.
Hence, by the measurable maximum theorem
\cite[Theorem 18.19, p.~605]{aliprantis2006infinite},
there exists an $\cF_{t_k}^N$-measurable minimiser
$\overline\a_{t_k}^{i,\pi}$.
Therefore,
\begin{align}
 B_k^i
 =b_{t_k}(\o_k^i,m_k,\overline\a_{t_k}^{i,\pi}), \quad F_k^i
 \le f_{t_k}(\o_k^i,m_k,\overline\a_{t_k}^{i,\pi}).
 \label{eq:filippov-drift-projection}
\end{align}
Applying this construction separately to each particle gives a grid control
$\overline\balpha^\pi\in\cA_N^\pi$. This coordinatewise construction is
possible because the interaction involves only the empirical distribution of
the state paths, which is frozen at time $t_k$ in
\eqref{eq:filippov-drift-projection}.

Let
\[
 \overline\bX^\pi:=\bX^{\pi,\overline\balpha^\pi}
 =\big(\overline X^{1,\pi},\ldots,\overline X^{N,\pi}\big)
\]
be the Euler scheme \eqref{eq:metric-N-euler} driven by
$\overline\balpha^\pi$. We also introduce its continuous Euler--Maruyama
interpolation. For $t\in[t_k,t_{k+1}]$, set
\begin{align}\label{eq:filippov-continuous-euler-interpolation}
 \widetilde X_t^{i,\pi}
 :=\overline X_{t_k}^{i,\pi}
 +b_{t_k}(\overline\o_k^i,\overline m_k,
 \overline\a_{t_k}^{i,\pi})(t-t_k)
 \nonumber+\si_{t_k}(\overline\o_k^i,\overline m_k)
 (W_t^i-W_{t_k}^i),
\end{align}
where
\[
 \overline\o_k^i:=\ell_{\pi,k}(\overline X^{i,\pi}), \qquad
 \overline\bo_k:=(\overline\o_k^1,\ldots,\overline\o_k^N), \qquad
 \overline m_k:=m_{\overline\bo_k}^N.
\]
Then $\widetilde X_{t_k}^{i,\pi}=\overline X_{t_k}^{i,\pi}$ for every $k$.
Moreover, on each interval $[t_k,t_{k+1}]$, the difference between
$\widetilde X^{i,\pi}$ and the affine interpolation of the Euler values is a
Brownian bridge multiplied by the frozen diffusion coefficient. It follows
from \eqref{eq:filippov-moment-estimate} that
\begin{align}\label{eq:filippov-interpolation-error}
 \sup_{t\le T}\dbE\left[
 m_2^N\big(\widetilde\bX_t^\pi-\ell_\pi(\overline\bX^\pi)_t\big)
 \right]
 +\frac1N\sum_{i=1}^N\dbE\left[
 |\widetilde X^{i,\pi}-\ell_\pi(\overline X^{i,\pi})|_2^2
 \right]\le C\big(1+m_2^N(\bx)\big)|\pi|.
\end{align}

We next compare $\bX$ and $\widetilde\bX^\pi$. Put
\[
 e_k:=\dbE\left[
 m_2^N\big(\bX_{t_k}-\widetilde\bX_{t_k}^\pi\big)
 \right], \qquad k\in[p].
\]
The standard increment estimates and the definition of the affine
interpolation imply
\begin{align}
 &\sup_{t\in[t_k,t_{k+1}]}
 \dbE\left[
 m_2^N(\bX_t-\bX_{t_k})
 +m_2^N(\widetilde\bX_t^\pi-\widetilde\bX_{t_k}^\pi)
 \right]
 \le C\big(1+m_2^N(\bx)\big)|\pi|,
 \label{eq:filippov-increment-estimate}\\
 &\frac1N\sum_{i=1}^N\dbE\left[
 |X_{\cdot\wedge t_k}^{i,\balpha}-\o_k^i|_2^2\right]
 \le C\big(1+m_2^N(\bx)\big)|\pi|,
 \label{eq:filippov-path-projection-estimate}\\
 &\frac1N\sum_{i=1}^N\dbE\left[
 |\o_k^i-\overline\o_k^i|_2^2\right]
 \le C\left(e_k+|\pi|\sum_{\ell=0}^ke_\ell\right).
 \label{eq:filippov-interpolated-path-stability}
\end{align}
The term $e_k$ in the last display comes from the constant extension of the
stopped paths after $t_k$, while the sum controls their difference on the
previous grid intervals.

For $t\in[t_k,t_{k+1}]$, set
$\delta X_t^i:=X_t^{i,\balpha}-\widetilde X_t^{i,\pi}$. We decompose the
drift difference as
\[
 \delta b_t^i=r_{k,t}^i+\beta_{k,t}^i+q_k^i,
\]
where
\begin{align*}
 &r_{k,t}^i
 :=b_t\left(X_{\cdot\wedge t}^{i,\balpha},
 m_{\bX_{\cdot\wedge t}}^N,\a_t^i\right)
 -b_{t_k}(\o_k^i,m_k,\a_t^i), \ 
 \beta_{k,t}^i
 :=b_{t_k}(\o_k^i,m_k,\a_t^i)
 -b_{t_k}(\o_k^i,m_k,\overline\a_{t_k}^{i,\pi}), \\
 &q_k^i
 :=b_{t_k}(\o_k^i,m_k,\overline\a_{t_k}^{i,\pi})
 -b_{t_k}(\overline\o_k^i,\overline m_k,
 \overline\a_{t_k}^{i,\pi}).
\end{align*}
By \eqref{eq:filippov-drift-projection},
\begin{equation}\label{eq:filippov-centred-residual}
 \dbE\left[
 \int_{t_k}^{t_{k+1}}\beta_{k,t}^idt
 \,\middle|\,\cF_{t_k}^N\right]=0.
\end{equation}
The diffusion difference is
\[
 \delta\si_t^i
 :=\si_t\left(X_{\cdot\wedge t}^{i,\balpha},
 m_{\bX_{\cdot\wedge t}}^N\right)
 -\si_{t_k}(\overline\o_k^i,\overline m_k),
\]
and is decomposed through the intermediate point $(t_k,\o_k^i,m_k)$.

Applying It\^o's formula to $|\delta X_t^i|^2$, summing over $i$, and dividing
by $N$ gives
\begin{align}\label{eq:filippov-ito-identity}
 e_{k+1}
 =e_k
 +\frac{2}{N}\sum_{i=1}^N\dbE\int_{t_k}^{t_{k+1}}
 \delta X_t^i\cdot\delta b_t^idt
 +\frac{1}{N}\sum_{i=1}^N\dbE\int_{t_k}^{t_{k+1}}
 \|\delta\si_t^i\|_F^2dt.
\end{align}
Assumption \ref{assum:filippov-time-discretisation},
\eqref{eq:metric-bridge}, and
\eqref{eq:filippov-path-projection-estimate}--
\eqref{eq:filippov-interpolated-path-stability} give, uniformly for
$t\in[t_k,t_{k+1}]$,
\begin{align}
 \frac{1}{N}\sum_{i=1}^N\dbE\left[|r_{k,t}^i|^2\right]
 &\le C\big(1+m_2^N(\bx)\big)|\pi|^{1/2},
 \label{eq:filippov-r-bound}\\
 \frac{1}{N}\sum_{i=1}^N\dbE\left[|q_k^i|^2\right]
 &\le C\left(e_k+|\pi|\sum_{\ell=0}^ke_\ell\right),
 \label{eq:filippov-q-bound}\\
 \frac{1}{N}\sum_{i=1}^N\dbE\left[\|\delta\si_t^i\|_F^2\right]
 &\le C\left(
 \big(1+m_2^N(\bx)\big)|\pi|^{1/2}
 +e_k+|\pi|\sum_{\ell=0}^ke_\ell
 \right).
 \label{eq:filippov-sigma-bound}
\end{align}
Indeed, the squared time increment in the first and third estimates is
$|t-t_k|^{1/2}$, while the remaining terms are controlled by the $L^2$ path
projection estimates above.

For the term containing $\beta_{k,t}^i$, write
\[
 \delta X_t^i=\delta X_{t_k}^i+
 (\delta X_t^i-\delta X_{t_k}^i).
\]
The contribution of the first term vanishes by
\eqref{eq:filippov-centred-residual}, since $\delta X_{t_k}^i$ is
$\cF_{t_k}^N$-measurable. For the second one, Cauchy--Schwarz,
\eqref{eq:filippov-increment-estimate}, and the linear growth of $b$ yield
\begin{equation}\label{eq:filippov-centred-term-bound}
 \left|\frac{2}{N}\sum_{i=1}^N\dbE\int_{t_k}^{t_{k+1}}
 (\delta X_t^i-\delta X_{t_k}^i)\cdot\beta_{k,t}^idt\right|
 \le C\big(1+m_2^N(\bx)\big)|\pi|^{3/2}.
\end{equation}
Young's inequality, \eqref{eq:filippov-increment-estimate},
\eqref{eq:filippov-r-bound}, and \eqref{eq:filippov-q-bound} give
\begin{align}\label{eq:filippov-drift-bound}
 \frac{2}{N}\sum_{i=1}^N\dbE\int_{t_k}^{t_{k+1}}
 \delta X_t^i\cdot(r_{k,t}^i+q_k^i)dt
 \le{}&C|\pi|e_k+C\big(1+m_2^N(\bx)\big)|\pi|^{3/2}
 \\
 &+C|\pi|^2\sum_{\ell=0}^ke_\ell.
\end{align}
Finally, integrating \eqref{eq:filippov-sigma-bound} over the interval gives
the same right-hand side for the diffusion contribution in
\eqref{eq:filippov-ito-identity}. Combining these estimates, we obtain
\begin{align}\label{eq:filippov-state-recurrence}
 e_{k+1}
 \le (1+C|\pi|)e_k
 +C\big(1+m_2^N(\bx)\big)|\pi|^{3/2}
 +C|\pi|^2\sum_{\ell=0}^ke_\ell.
\end{align}
For completeness, the exponent $3/2$ comes from the time regularity
$|t-t_k|^{1/4}$ after squaring and integrating over an interval of length
$|\pi|$; the same order also bounds the product of the centred drift residual
with the state increment on the interval.

Let $\overline e_k:=\max_{0\le\ell\le k}e_\ell$. Since
$|\pi|\sum_{\ell=0}^ke_\ell\le T\overline e_k$, the discrete Gronwall
inequality applied to \eqref{eq:filippov-state-recurrence} gives
\begin{equation}\label{eq:filippov-grid-state-error}
 \max_{0\le k\le p}e_k
 \le C\big(1+m_2^N(\bx)\big)|\pi|^{1/2}.
\end{equation}
Combining \eqref{eq:filippov-increment-estimate},
\eqref{eq:filippov-interpolation-error}, and
\eqref{eq:filippov-grid-state-error}, we conclude that
\begin{align}\label{eq:filippov-continuous-state-error}
 &\sup_{t\le T}\dbE\left[
 m_2^N\big(\bX_t-\ell_\pi(\overline\bX^\pi)_t\big)
 \right]
 +\frac1N\sum_{i=1}^N\dbE\left[
 |X^{i,\balpha}-\ell_\pi(\overline X^{i,\pi})|_2^2\right]
 \\
 &\qquad\le C\big(1+m_2^N(\bx)\big)|\pi|^{1/2}.
\end{align}

We now compare the rewards. On each interval $[t_k,t_{k+1}]$, decompose
\begin{align*}
 f_t\left(X_{\cdot\wedge t}^{i,\balpha},
 m_{\bX_{\cdot\wedge t}}^N,\a_t^i\right)
 -f_{t_k}(\overline\o_k^i,\overline m_k,
 \overline\a_{t_k}^{i,\pi})=&
 \Big[f_t\left(X_{\cdot\wedge t}^{i,\balpha},
 m_{\bX_{\cdot\wedge t}}^N,\a_t^i\right)
 -f_{t_k}(\o_k^i,m_k,\a_t^i)\Big]
 \\
 &+
 \Big[f_{t_k}(\o_k^i,m_k,\a_t^i)
 -f_{t_k}(\o_k^i,m_k,\overline\a_{t_k}^{i,\pi})\Big]\\&+
 \Big[f_{t_k}(\o_k^i,m_k,\overline\a_{t_k}^{i,\pi})
 -f_{t_k}(\overline\o_k^i,\overline m_k,
 \overline\a_{t_k}^{i,\pi})\Big].
\end{align*}
By \eqref{eq:filippov-drift-projection}, the expectation of the time integral
of the middle term is nonpositive. The first and third terms are bounded by global Lipschitz continuity in
Assumption~\ref{assum:filippov-time-discretisation},
\eqref{eq:metric-bridge}, the reconstruction estimates,
and \eqref{eq:filippov-continuous-state-error}.
In particular, their integrated expected absolute values are bounded
by $C(1+m_2^N(\bx))^{1/2}|\pi|^{1/4}$. We retain the coarser factor $1+m_2^N(\bx)$
in the statement. Hence
\begin{align}\label{eq:filippov-running-cost-error}
 &\dbE\left[
 \frac1N\sum_{i=1}^N\int_0^T
 f_t\left(X_{\cdot\wedge t}^{i,\balpha},
 m_{\bX_{\cdot\wedge t}}^N,\a_t^i\right)dt
 \right]
 \\
 &\qquad\le
 \dbE\left[
 \frac1N\sum_{i=1}^N\sum_{k=0}^{p-1}
 f_{t_k}(\overline\o_k^i,\overline m_k,
 \overline\a_{t_k}^{i,\pi})|\pi|
 \right]
 +C\big(1+m_2^N(\bx)\big)|\pi|^{1/4}. \nonumber 
\end{align}
For the terminal reward, the first-order coupling gives explicitly
\[
 \dbE\left[\left|g(m_{\bX_\cdot}^N)
       -g(m_{\ell_\pi(\overline\bX^\pi)}^N)\right|\right]
 \le L\left(\frac1N\sum_{i=1}^N\dbE\left[
       |X^i-\ell_\pi(\overline X^{i,\pi})|_2^2\right]\right)^{1/2}.
\]
Together with \eqref{eq:filippov-continuous-state-error}, this yields

\begin{align}\label{eq:filippov-terminal-cost-error}
 &\dbE\left[
 \left|g(m_{\bX_\cdot}^N)
 -g(m_{\ell_\pi(\overline\bX^\pi)}^N)\right|
 \right]
 \le C\big(1+m_2^N(\bx)\big)|\pi|^{1/4}.
\end{align}
Combining \eqref{eq:filippov-running-cost-error} and
\eqref{eq:filippov-terminal-cost-error} yields
\[
 J^N(\bx,\balpha)
 \le J^{N,\pi}(\bx,\overline\balpha^\pi)
 +C\big(1+m_2^N(\bx)\big)|\pi|^{1/4}.
\]
Taking the supremum over $\balpha\in\cA_N$ gives
\begin{equation}\label{eq:filippov-first-value-direction}
 V_0^N(\bx)
 \le U_0^{N,\pi}(\bx)
 +C\big(1+m_2^N(\bx)\big)|\pi|^{1/4}.
\end{equation}

\textit{Step 2: From a grid control to a continuous-time control.}
Fix $\balpha^\pi\in\cA_N^\pi\subset\cA_N$. Let $\bX$ be the solution of
\eqref{N-uncontrolled-vol-dynamics} under this control and write
$\bX^\pi:=\bX^{\pi,\balpha^\pi}$ for the Euler scheme
\eqref{eq:metric-N-euler}. The preceding state comparison can
be repeated with the same control in the two systems. The centred residual
$\beta_{k,t}^i$ is then absent, so the argument is in fact simpler, and it
gives
\begin{align*}\label{eq:filippov-reverse-state-error}
 &\sup_{t\le T}\dbE\left[
 m_2^N\big(\bX_t-\ell_\pi(\bX^\pi)_t\big)
 \right]
 +\frac1N\sum_{i=1}^N\dbE\left[
 |X^i-\ell_\pi(X^{i,\pi,\balpha^\pi})|_2^2\right]
 \\
 &\qquad\le C\big(1+m_2^N(\bx)\big)|\pi|^{1/2},
\end{align*}
uniformly over $\balpha^\pi\in\cA_N^\pi$. The same running and terminal
reward estimates, now used in absolute value, imply
\[
 J^{N,\pi}(\bx,\balpha^\pi)
 \le J^N(\bx,\balpha^\pi)
 +C\big(1+m_2^N(\bx)\big)|\pi|^{1/4}.
\]
Taking the supremum over the grid controls gives
\begin{equation}\label{eq:filippov-second-value-direction}
 U_0^{N,\pi}(\bx)
 \le V_0^N(\bx)
 +C\big(1+m_2^N(\bx)\big)|\pi|^{1/4}.
\end{equation}
The conclusion follows from
\eqref{eq:filippov-first-value-direction} and
\eqref{eq:filippov-second-value-direction}. \qed

\begin{corollary}[Mean field time-discretisation error]
\label{cor:metric-MF-time-error}
Under Assumption~\ref{assum:filippov-time-discretisation}, the open-loop
mean field values in \eqref{uncontrolled-vol-pb} and
\eqref{eq:metric-MF-euler-value} satisfy
\[
 |V_0(\mu)-U_0^\pi(\mu)|
       \le C(1+m_2(\mu))^{1/2}|\pi|^{1/4},
 \qquad\mu\in\cP_2(\dbR^d),
\]
with a constant independent of the grid.
\end{corollary}
\proof
The $|\pi|^{1/4}$ estimate is precisely the mean field Euler
approximation result of \cite[Theorem~3.6]{bokanowski2026numerical}.
Their theorem is stated for a fixed initial law, so we only record the
dependence on that law which is needed below. Under the globally
Lipschitz assumptions used here, the moment estimates entering their
proof give, uniformly over admissible controls,
\[
 \dbE[|X|_\infty^2]
 +\dbE[|\ell_\pi(X^\pi)|_\infty^2]
 \le C(1+m_2(\mu)).
\]
Keeping this factor in their state-comparison argument yields a
quadratic approximation error bounded by
\[
 C(1+m_2(\mu))|\pi|^{1/2}.
\]
Since our running and terminal rewards are globally Lipschitz for
$|\cdot|_2$ and $\cW_{1,2}$, respectively, and
$\cW_{1,2}\le \cW_{2,2}$, the reward comparison obtained by
Cauchy--Schwarz is bounded by
\[
 C(1+m_2(\mu))^{1/2}|\pi|^{1/4}.
\]
Combining the two comparison inequalities established in \cite[Theorem~3.6]{bokanowski2026numerical} provides the claimed estimate. \qed

\begin{remark}\label{rem:filippov-information-structure}\begin{enumerate}[label={\rm(\roman*)}]
\item 
The values in Lemma~\ref{lem:filippov-time-discretisation} use open-loop
controls. Their identification with particle path feedbacks is given
in Proposition~\ref{prop:C-identification}. On the mean field side, the
corresponding feedbacks select probability measures on $\dbA$;
ordinary deterministic $\dbA$-valued feedbacks are not identified
with the open-loop class. This distinction does not enter the
uniform-in-$N$ time-discretisation estimate.

\item
Corollary~\ref{cor:metric-MF-time-error} is the specialisation of
\cite[Theorem~3.6]{bokanowski2026numerical} needed here. The short
argument following the statement only makes explicit the dependence
of the constant on the initial second moment; no passage to the limit
in the particle problem is used.

\item The fact that $\si$ is not controlled is essential for the simple convexity
condition \eqref{eq:filippov-convex-set}. The diffusion may nevertheless
depend on time, on the stopped state path, and on its empirical distribution.
If the diffusion were controlled, the Filippov condition and the projection
argument would have to incorporate the covariance generated by the control.
\end{enumerate}
\end{remark}

\section{Proof of Lemma \ref{lem:metric-Euler-values}}
\label{sec:metric-Euler-regularity}
Throughout this appendix,
Assumption~\ref{assum:filippov-time-discretisation} holds, there is no common noise, and all mean field laws
are unconditional. We use the open-loop information structure specified
in Section~\ref{subsec:uncontrolled-volatility}. In particular, an independent private random seed is
available at the initial date.

The plan of the proof is the following:
\begin{enumerate}
\item We define randomised counterparts to the discrete time problems \eqref{eq:metric-MF-euler-value} and \eqref{eq:metric-N-euler-value}.
\item We show that the value functions of the non-randomised and randomised problems are equal.
\item We show that Theorem~\ref{thm:1-NM} applies to the value functions of the randomised problems. 
\end{enumerate}

\subsection{The two randomised control problems}
For $k\in[p]$ and $\eta\in\cP_1(E_k)$, write
\[
 \rho_k(\eta):=(\ell_{\pi,k})_\#\eta \in \cP_1(\cX),
 \qquad \mathsf Q:=\cP(\dbA).
\]
The space $\mathsf Q$ is equipped with the weak topology and is compact.
Fix a Borel sampling map
\[
 \mathsf S:\mathsf Q\times[0,1]\longrightarrow \dbA,
 \qquad \mathsf S(q,U)\sim q\quad\text{when }U\sim\operatorname{Unif}[0,1].
\]
Such a map exists for a standard Borel action space. For
$\omega\in E_k$, $\eta\in\cP_1(E_k)$, $a\in \dbA$ and
$z\in\dbR^d$, set
\begin{equation}\label{eq:C-euler-map}
 F_k^\pi(\omega,\eta,a,z)
 :=\omega_k+| \pi |\,b_{t_k}\bigl(\ell_{\pi,k}\omega,\rho_k(\eta),a\bigr)
       +\sigma_{t_k}\bigl(\ell_{\pi,k}\omega,\rho_k(\eta)\bigr)z.
\end{equation}
The concatenation $(\omega,F_k^\pi(\omega,\eta,a,z))$ belongs to
$E_{k+1}$. Gaussian increments below have law
$\lambda_{|\pi |}:=\cN(0,| \pi | I_d)$.

\paragraph{The mean field problem.}
For an initial date $n$, the admissible randomised feedback policies are
\[
 \mathfrak Q_n^\pi:=
 \left\{\mathbf q=(q_k)_{k=n}^{p-1}:
 q_k:E_k\times\cP_1(E_k)\longrightarrow\mathsf Q
 \text{ is Borel measurable}\right\}.
\]
Thus, a feedback control is a function of both the path
and its law. Fix $m\in\cP_1(E_n)$ and
$\mathbf q\in\mathfrak Q_n^\pi$. Assuming $(\O, \dbP)$ is large enough, consider an $E_n$-valued random variable $H_n$ such that $\dbP \circ H_n^{-1} =m$, as well as mutually independent pairs
$(Z_{k+1},U_{k+1})$, $k=n,\ldots,p-1$, with distribution
$\lambda_{| \pi |}\otimes\operatorname{Unif}[0,1]$, independent of $H_n$.
We then define the dynamics $(H)_{k = n, \dots, p}$:
\begin{equation}\label{eq:C-mf-randomised-dynamics}
\begin{aligned}
 \eta_k&:=\cL(H_k),
 &Q_k&:=q_k(H_k,\eta_k),
 &a_k&:=\mathsf S(Q_k,U_{k+1}),\\
 H_{k+1}&:=\bigl(H_k,F_k^\pi(H_k,\eta_k,a_k,Z_{k+1})\bigr),
 &&\eta_n=m.
\end{aligned}
\end{equation}
The processes $H$ and $Q$ are adapted to the filtration $\widehat \dbF = (\widehat \cF_k)_{k=n, \dots, p}$:
\[
 \widehat \cF_k=\sigma\bigl(H_n,(Z_j,U_j):n<j\le k\bigr).
\]

The reward and value of this problem are then defined by:
\begin{equation}\label{eq:C-mf-randomised-value}
\begin{aligned}
 \widehat J_n^\pi(m,\mathbf q)
 &:=\dbE\!\left[
 | \pi | \sum_{k=n}^{p-1}\int_\dbA
 f_{t_k}\bigl(\ell_{\pi,k}H_k,\rho_k(\eta_k),a\bigr)Q_k(da)
 \right]+g\bigl(\rho_p(\eta_p)\bigr),\\
 \widehat U_n^\pi(m)
 &:=\sup_{\mathbf q\in\mathfrak Q_n^\pi}
       \widehat J_n^\pi(m,\mathbf q).
\end{aligned}
\end{equation}

\paragraph{The particle problem.}
For $N\ge1$, define
\[
 \mathfrak Q_n^{N,\pi}:=
 \left\{\mathbf q^N=(q_k^N)_{k=n}^{p-1}:
 q_k^N:E_k^N\longrightarrow\mathsf Q^N
 \text{ is Borel measurable}\right\}.
\]
Given
$\bo\in E_n^N$ and
$\mathbf q^N\in\mathfrak Q_n^{N,\pi}$, take pairs
$(Z_{k+1}^i,U_{k+1}^i)$ with law
$\lambda_{| \pi |}\otimes\operatorname{Unif}[0,1]$, independent across particles
and dates, and define
\begin{equation}\label{eq:C-particle-randomised-dynamics}
\begin{aligned}
 \bH_n&=\bo,
 &(Q_k^1,\ldots,Q_k^N)&:=q_k^N(\bH_k), \q a_k^i&:=\mathsf S(Q_k^i,U_{k+1}^i), \\
 H_{k+1}^i&:=\bigl(H_k^i,
       F_k^\pi(H_k^i,\m_{\bH_k}^N,a_k^i,Z_{k+1}^i)\bigr),
\end{aligned}
\end{equation}
with $i \in [N]^*$. We define the filtration $\widehat \dbF^N := (\widehat \cF_k^N)_{k=n, \dots, p}$:
\[
 \widehat \cF_k^N:=\sigma\bigl((Z_j^i,U_j^i):1\le i\le N,\ n<j\le k\bigr).
\]
Both processes $\bH$ and $k \mapsto (Q_k^1,\ldots,Q_k^N)$ are $\widehat \dbF^N$-adapted; the
uniforms $(U_{k+1}^i)_{i\le N}$ are then revealed before the Gaussian
increments $(Z_{k+1}^i)_{i\le N}$.
We then define the reward and value function:
\begin{equation}\label{eq:C-particle-randomised-value}
\begin{aligned}
 \widehat J_n^{N,\pi}(\bo,\mathbf q^N)
 &:=\dbE\!\left[
 \frac hN\sum_{i=1}^N\sum_{k=n}^{p-1}\int_\dbA
 f_{t_k}\bigl(\ell_{\pi,k}H_k^i,\rho_k(\m_{\bH_k}^N),a\bigr)Q_k^i(da)
 +g\bigl(\rho_p(\m_{\bH_p}^N)\bigr)\right],\\
 \widehat U_n^{N,\pi}(\bo)
 &:=\sup_{\mathbf q^N\in\mathfrak Q_n^{N,\pi}}
          \widehat J_n^{N,\pi}(\bo,\mathbf q^N).
\end{aligned}
\end{equation}

\subsection{Equality of the value functions}
\begin{proposition}\label{prop:C-identification}
For every $n\in[p]$, $m\in\cP_1(E_n)$,
$N\ge1$ and $\bo\in E_n^N$,
\begin{equation}\label{eq:C-identification}
 \widehat U_n^\pi(m)=U_n^\pi(m),
 \qquad
 \widehat U_n^{N,\pi}(\bo)
       =U_n^{N,\pi}(\bo).
\end{equation}
\end{proposition}
\begin{proof}
\emph{Mean field problem.}
For $\eta\in\cP_1(E_k)$, denote
\[
    \Gamma_k(\eta)
    :=
    \left\{
        \lambda\in\cP_1(E_k\times\dbA):
        (\operatorname{pr}_{E_k})_\#\lambda=\eta
    \right\}.
\]
Here $\operatorname{pr}_{E_k}:E_k\times\dbA\to E_k$, $\operatorname{pr}_{E_k}(\omega,a)=\omega$, is the history projection.
For $\lambda\in\Gamma_k(\eta)$, define
\begin{equation}\label{eq:C-law-transition}
\begin{aligned}
 \Psi_k^\pi(\lambda)
 &:=\int_{E_k\times \dbA}\int_{\dbR^d}
       \delta_{(\omega,F_k^\pi(\omega,\eta,a,z))}
       \,\lambda_h(dz)\,\lambda(d\omega,da),\\
 r_k^\pi(\lambda)
 &:=| \pi | \int_{E_k\times \dbA}
 f_{t_k}\bigl(\ell_{\pi,k}\omega,\rho_k(\eta),a\bigr)
       \,\lambda(d\omega,da).
\end{aligned}
\end{equation}
The dynamic programming principle for the open-loop problem reads
\begin{equation}\label{eq:C-open-loop-mf-DPP}
    U_k^\pi(\eta)
    =
    \sup_{\lambda\in\Gamma_k(\eta)}
    \left\{
        r_k^\pi(\lambda)
        +U_{k+1}^\pi\bigl(\Psi_k^\pi(\lambda)\bigr)
    \right\},
\end{equation}
with terminal condition $U_p^\pi(\eta)=g(\rho_p(\eta))$.
Indeed, any
$\alpha^\pi_{t_k}$ determines
\[
    \lambda
    :=\dbP \circ (H_k,\alpha^\pi_{t_k})^{-1}
    \in\Gamma_k(\eta),
    \qquad \eta=\dbP \circ H_k^{-1}.
\]
Conversely, let $\lambda\in\Gamma_k(\eta)$ and write, by
disintegration,
\[
    \lambda(d\omega,da)=\eta(d\omega)\,q(\omega,da).
\]
Let $U_{k+1}$ be a uniform random variable, independent of the current
history $H_k$, and measurable with respect to the private random seed
available in the filtration $\dbF$. Define
\[
    \alpha^\pi_{t_k}
    :=
    \mathsf S\bigl(q(H_k),U_{k+1}\bigr).
\]
Since $H_k$ and the private seed are available at time $t_k$,
$\alpha^\pi_{t_k}$ is an admissible open-loop action. Moreover,
\[
    \dbP \circ \bigl(\alpha^\pi_{t_k}\mid H_k\bigr)^{-1}
    =q(H_k,\cdot),
\]
and therefore
\[
    \cL(H_k,\alpha^\pi_{t_k})(d\omega,da)
    =\eta(d\omega)\,q(\omega,da)
    =\lambda(d\omega,da).
\]
Thus every $\lambda\in\Gamma_k(\eta)$ can be realised by an
admissible open-loop action. This establishes \eqref{eq:C-open-loop-mf-DPP}.

Now, the dynamic programming principle for the randomised problem provides:
\begin{equation}\label{eq:C-randomised-mf-DPP}
\begin{aligned}
    \widehat U_k^\pi(\eta)
    =
    \sup_{q:E_k\to\cP(\dbA)}
    \Bigg\{
        &| \pi | \int_{E_k}\int_{\dbA}
        f_{t_k}\bigl(
            \ell_{\pi,k}\omega,\rho_k(\eta),a
        \bigr)
        q(\omega,da)\,\eta(d\omega)
        \\
        &\qquad
        +\widehat U_{k+1}^\pi
        \bigl(\Psi_k^\pi(\eta(d\omega)q(\omega,da))\bigr)
    \Bigg\},
\end{aligned}
\end{equation}
where the supremum is over Borel kernels. By disintegration,
\[
    \bigl\{
        \eta(d\omega)q(\omega,da):
        q:E_k\to\cP(\dbA)\ \text{is Borel-measurable}
    \bigr\}
    =
    \Gamma_k(\eta).
\]
Hence \eqref{eq:C-open-loop-mf-DPP} and
\eqref{eq:C-randomised-mf-DPP} have the same Bellman operator.
Since their terminal values coincide, backward induction gives
\[
    \widehat U_k^\pi(\eta)=U_k^\pi(\eta),
    \qquad k=n,\ldots,p.
\]

\smallskip
\noindent
\emph{$N$-particle problem.}
We argue by backward induction. At time $p$, both values are equal to $g\bigl(\rho_p(m_{\bo}^N)\bigr).$
Assume that
\[
    \widehat U_{k+1}^{N,\pi}=U_{k+1}^{N,\pi}.
\]
Fix $\bo=(\omega^1,\ldots,\omega^N)\in E_k^N$, set
$\eta^N:=m_{\bo}^N$, and, for
$\boldsymbol a=(a_1,\ldots,a_N)\in\dbA^N$ and
$\boldsymbol z=(z_1,\ldots,z_N)\in(\dbR^d)^N$, define
\[
    \bo^{\boldsymbol a,\boldsymbol z}
    :=
    \Bigl(
        \bigl(\omega^i,
        F_k^\pi(\omega^i,\eta^N,a_i,z_i)\bigr)
    \Bigr)_{i=1}^N.
\]
By the classical dynamic programming principle for the finite-dimensional
particle problem,
\begin{align}
    U_k^{N,\pi}(\bo)
    =
    \sup_{\boldsymbol a\in\dbA^N}
    \Bigg\{
    \frac{h}{N}\sum_{i=1}^N
    f_{t_k}\bigl(
        \ell_{\pi,k}\omega^i,\rho_k(\eta^N),a_i
    \bigr)+
    \int_{(\dbR^d)^N}
    U_{k+1}^{N,\pi}
    \bigl(\bo^{\boldsymbol a,\boldsymbol z}\bigr)
    \,\lambda_h^{\otimes N}(d\boldsymbol z)
    \Bigg\}.
    \label{eq:particle-DPP-C}
\end{align}
On the other hand, the randomised Bellman equation gives
\begin{align*}
    \widehat U_k^{N,\pi}(\bo)
    =
    \sup_{\boldsymbol q\in\cP(\dbA)^N}
    \int_{\dbA^N}
    \Bigg[
    &\frac{h}{N}\sum_{i=1}^N
    f_{t_k}\bigl(
        \ell_{\pi,k}\omega^i,\rho_k(\eta^N),a_i
    \bigr)
    \\
    &\quad+
    \int_{(\dbR^d)^N}
    U_{k+1}^{N,\pi}
    \bigl(\bo^{\boldsymbol a,\boldsymbol z}\bigr)
    \,\lambda_h^{\otimes N}(d\boldsymbol z)
    \Bigg]
    \bigotimes_{i=1}^N q^i(da_i),
\end{align*}
where we used the induction hypothesis. Since the average of the integrand cannot exceed its supremum,
\[
\sup_{\boldsymbol q\in\cP(\dbA)^N}
\int_{\dbA^N}\Phi(\boldsymbol a)
\,\bigotimes_{i=1}^N q^i(da_i)
\le
\sup_{\boldsymbol a\in\dbA^N}\Phi(\boldsymbol a).
\]
Conversely, for every $\boldsymbol a=(a_1,\ldots,a_N)\in\dbA^N$,
choosing $q^i=\delta_{a_i}$ yields the reverse inequality. Hence
\[
\sup_{\boldsymbol q\in\cP(\dbA)^N}
\int_{\dbA^N}\Phi(\boldsymbol a)
\,\bigotimes_{i=1}^N q^i(da_i)
=
\sup_{\boldsymbol a\in\dbA^N}\Phi(\boldsymbol a).
\]
Together with \eqref{eq:particle-DPP-C}, this yields
\[
    \widehat U_k^{N,\pi}(\bo)=U_k^{N,\pi}(\bo),
\]
and the conclusion follows by backward induction.

\end{proof}

\subsection{Uniform regularity and moment estimates}
Recall that $\cW_{1,\infty,n}$ is induced by $|\cdot|_{\infty,n}$ on $E_n$.
The interpolation maps satisfy
\begin{equation}\label{eq:metric-grid-pushforward}
 \bigl|\ell_{\pi,n}\omega-\ell_{\pi,n}\omega'\bigr|_\infty
 \le |\omega-\omega'|_{\infty,n},
 \qquad
 \cW_{1,2}(\rho_n(m),\rho_n(m'))
 \le\sqrt T\,\cW_{1,\infty,n}(m,m').
\end{equation}
These bounds are uniform in the number of dates; no inverse estimate
from the $L^2$ path norm to the uniform norm is needed.

\begin{lemma}\label{lem:C-regularity}
There exists a constant $C$, independent of $n, N$ and $\pi$, such that:
\begin{equation}\label{eq:metric-Euler-W1-regularity}
 |U_n^\pi(m)-U_n^\pi(m')|
 \le C \cW_{1,\infty,n}(m,m'),
 \qquad \mbox{for all} \ m,m'\in\cP_1(E_n),
\end{equation}
and
\begin{equation}\label{eq:C-particle-continuity}
 |U_n^{N,\pi}(\bo)-U_n^{N,\pi}(\bo')|
 \le C\left(\frac1N\sum_{i=1}^N
      |\omega^i-(\omega')^i|_{\infty,n}^2\right)^{1/2} \qquad \mbox{for all} \ \bo,\bo'\in E_n^N.
\end{equation}
We also have the estimate:
\begin{equation}\label{eq:C-particle-moments}
 \sup_{\balpha^\pi\in\cA_N^\pi}
 \frac1N\sum_{i=1}^N
 \dbE\!\left[
   |X^{i,\pi,\balpha}_\cdot|_{\infty,p}^2
 \right] + \sup_{\mathbf q^N\in\mathfrak Q_n^{N,\pi}}
 \frac1N\sum_{i=1}^N\dbE[|H_p^i|_{\infty,p}^2]
 \le C\bigl(1+m_2^N(\bo)\bigr),
\end{equation}
where $\bX^{\pi, \balpha}$ is defined by \eqref{eq:metric-N-euler} and $\bH$ by \eqref{eq:C-particle-randomised-dynamics}.
\end{lemma}
\begin{proof}
We first establish \eqref{eq:metric-Euler-W1-regularity}.
Fix $m,m'\in\cP_1(E_n)$ and $\gamma\in\Pi(m,m')$.
By richness of the initial sigma-field $\cG$, we may assume without
loss of generality that there exist $\cG$-measurable random variables
$\xi,\xi'$ such that $\dbP \circ (\xi,\xi')^{-1}=\gamma,$
with $\cG$ independent of the Brownian motion. For a given $\a \in \cA^\pi$, we then denote by $X$ and $X'$ the dynamics \eqref{eq:metric-MF-euler} controlled by $\a$ and starting from $\xi$ and $\xi'$, respectively. Then, for $k\ge n$, set
\[
    R_k:=\max_{0\le j\le k}
    |X^\pi_{t_j}-X^{\prime,\pi}_{t_j}|,
    \qquad
    e_k:=\dbE[R_k],
\]
and
\[
    d_k:=
    \cW_{1,2}\!\left(
        \cL(\ell_{\pi,k}(X^\pi)),
        \cL(\ell_{\pi,k}(X^{\prime,\pi}))
    \right).
\]
Since $(X^\pi_{t_0},\ldots,X^\pi_{t_n})=\xi$ and
$(X^{\prime,\pi}_{t_0},\ldots,X^{\prime,\pi}_{t_n})=\xi'$,
\[
    e_n
    =
    \dbE[|\xi-\xi'|_{\infty,n}]
    =:D_\gamma.
\]
Using the coupling given by the two processes themselves,
\[
    d_k
    \le
    \dbE\!\left[
        |\ell_{\pi,k}(X^\pi)
          -\ell_{\pi,k}(X^{\prime,\pi})|_2
    \right]
    \le
    \sqrt T\,e_k.
\]

Since the two systems use the same open-loop control, their actions
coincide at every grid date. Hence, writing
\begin{align*}
    \delta b_k
    &:=
    b_{t_k}\!\left(
        \ell_{\pi,k}(X^\pi),
        \cL(\ell_{\pi,k}(X^\pi)),
        \alpha^\pi_{t_k}
    \right)
    -
    b_{t_k}\!\left(
        \ell_{\pi,k}(X^{\prime,\pi}),
        \cL(\ell_{\pi,k}(X^{\prime,\pi})),
        \alpha^\pi_{t_k}
    \right),\\
    \delta\sigma_k
    &:=
    \sigma_{t_k}\!\left(
        \ell_{\pi,k}(X^\pi),
        \cL(\ell_{\pi,k}(X^\pi))
    \right)
    -
    \sigma_{t_k}\!\left(
        \ell_{\pi,k}(X^{\prime,\pi}),
        \cL(\ell_{\pi,k}(X^{\prime,\pi}))
    \right),
\end{align*}
the Lipschitz assumptions give
\[
    |\delta b_k|+\|\delta\sigma_k\|_F
    \le C(R_k+d_k).
\]

For $k\ge n$,
\[
    X^\pi_{t_k}-X^{\prime,\pi}_{t_k}
    =
    \xi_n-\xi_n'
    +h\sum_{j=n}^{k-1}\delta b_j
    +\sum_{j=n}^{k-1}\delta\sigma_j\Delta W_{j+1}.
\]
Therefore, by the Burkholder--Davis--Gundy inequality,
\[
    e_k
    \le
    D_\gamma
    +Ch\sum_{j=n}^{k-1}e_j
    +C\dbE\!\left[
        \left(h\sum_{j=n}^{k-1}R_j^2\right)^{1/2}
    \right]
    +C\left(
        h\sum_{j=n}^{k-1}e_j^2
    \right)^{1/2}.
\]
Since $R_j\le R_k$ and $e_j\le e_k$ for $j\le k$,
Young's inequality and the monotonicity of $j \mapsto e_j$ give, for every $\theta>0$,
\begin{align*}
    \dbE\!\left[
        \left(h\sum_{j=n}^{k-1}R_j^2\right)^{1/2}
    \right]
    &\le
    \theta e_k
    +\frac{h}{4\theta}\sum_{j=n}^{k-1}e_j,\\
    \left(
        h\sum_{j=n}^{k-1}e_j^2
    \right)^{1/2}
    &\le
    \theta e_k
    +\frac{h}{4\theta}\sum_{j=n}^{k-1}e_j.
\end{align*}
Choosing $\theta$ sufficiently small and absorbing the corresponding
terms into the left-hand side yields
\[
    e_k
    \le
    2D_\gamma
    +Ch\sum_{j=n}^{k-1}e_j.
\]
The discrete Gronwall inequality therefore provides
\begin{equation}\label{eq:metric-first-moment-stability}
    \dbE\!\left[
        \max_{0\le k\le p}
        |X^\pi_{t_k}-X^{\prime,\pi}_{t_k}|
    \right]
    \le CD_\gamma,
\end{equation}
where $C$ is independent of the grid, the initial date, and the
control.
Then, the Lipschitz assumptions on $f$ and $g$ yield
\begin{align*}
 &\bigl|J_n^\pi(m,\alpha^\pi)
        -J_n^\pi(m',\alpha^\pi)\bigr|\\
 &\quad\le
 Lh\sum_{k=n}^{p-1}
 \Bigg(
   \dbE\!\left[
      |\ell_{\pi,k}(X^\pi)
        -\ell_{\pi,k}(X^{\prime,\pi})|_2
   \right]
   +d_k
 \Bigg)
 +Ld_p.
\end{align*}
Using $d_k\le\sqrt T\,e_k$ and
\[
    |\ell_{\pi,k}(X^\pi)
      -\ell_{\pi,k}(X^{\prime,\pi})|_2
    \le \sqrt T\,R_k,
\]
together with \eqref{eq:metric-first-moment-stability}, we obtain
\[
    \bigl|J_n^\pi(m,\alpha^\pi)
        -J_n^\pi(m',\alpha^\pi)\bigr|
    \le CD_\gamma.
\]
The estimate is uniform in $\alpha^\pi$, hence
\[
    |U_n^\pi(m)-U_n^\pi(m')|
    \le CD_\gamma.
\]
Taking the infimum over $\gamma\in\Pi(m,m')$ gives
\[
    |U_n^\pi(m)-U_n^\pi(m')|
    \le
    C\cW_{1,\infty,n}(m,m').
\]

To prove \eqref{eq:C-particle-continuity}, we use the same
open-loop vector of controls and the same Brownian motions in both
particle systems. The coupling with matching particle labels gives
\[
 \cW_{1,2}^2\!\left(
 m^N_{\ell_{\pi,k}(\bX^\pi)},
 m^N_{\ell_{\pi,k}(\bX'^\pi)}\right)
 \le\frac1N\sum_{i=1}^N
 |\ell_{\pi,k}(X^{i,\pi})-\ell_{\pi,k}(X'^{i,\pi})|_2^2.
\]
Componentwise martingale estimates followed by averaging and
Gronwall yield
\[
 \frac1N\sum_{i=1}^N\dbE\!\left[
 \max_{0\le k\le p}|X^{i,\pi}_{t_k}-X'^{i,\pi}_{t_k}|^2\right]
 \le\frac CN\sum_{i=1}^N
       |\omega^i-(\omega')^i|_{\infty,n}^2.
\]
Comparing the rewards and taking suprema over controls proves
\eqref{eq:C-particle-continuity}.

We now prove \eqref{eq:C-particle-moments}.
We give the details for $\bX^{\pi, \balpha}$; the case of $H$
is handled similarly. Fix $\balpha^\pi\in\cA_N^\pi$ and, for $k\ge n$, set
\[
 M_k:=
 \frac1N\sum_{i=1}^N
 \dbE\!\left[
   \max_{0\le j\le k}|X^{i,\pi,\balpha}_{t_j}|^2
 \right].
\]
In particular,$
 M_n=m_2^N(\bo).$
For brevity, write
\begin{align*}
 b_k^i
 &:=
 b_{t_k}\!\left(
   \ell_{\pi,k}(X^{i,\pi,\balpha}),
   m^N_{\ell_{\pi,k}(\bX^{\pi,\balpha})},
   \alpha^{i,\pi}_{t_k}
 \right),\\
 \sigma_k^i
 &:=
 \sigma_{t_k}\!\left(
   \ell_{\pi,k}(X^{i,\pi,\balpha}),
   m^N_{\ell_{\pi,k}(\bX^{\pi,\balpha})}
 \right).
\end{align*}
The Lipschitz assumptions imply the uniform linear growth estimate
\[
 |b_k^i|^2+\|\sigma_k^i\|_F^2
 \le C\left(
  1+
  |\ell_{\pi,k}(X^{i,\pi,\balpha})|_2^2
  +
  \cW_{1,2}^2\!\left(
    m^N_{\ell_{\pi,k}(\bX^{\pi,\balpha})},\delta_0
  \right)
 \right).
\]
Now
\[
 |\ell_{\pi,k}(X^{i,\pi,\balpha})|_2^2
 \le
 T\max_{0\le j\le k}|X^{i,\pi,\balpha}_{t_j}|^2,
\]
while
\begin{align*}
 \cW_{1,2}^2\!\left(
    m^N_{\ell_{\pi,k}(\bX^{\pi,\balpha})},\delta_0
 \right)
 =
 \left(
   \frac1N\sum_{i=1}^N
   |\ell_{\pi,k}(X^{i,\pi,\balpha})|_2
 \right)^2\le
 \frac1N\sum_{i=1}^N
 |\ell_{\pi,k}(X^{i,\pi,\balpha})|_2^2.
\end{align*}
Consequently,
\begin{equation}\label{eq:C-averaged-coefficient-moment}
 \frac1N\sum_{i=1}^N
 \dbE\!\left[|b_k^i|^2+\|\sigma_k^i\|_F^2\right]
 \le C(1+M_k).
\end{equation}

For $n\le \ell\le k$, the Euler recursion gives
\[
 X^{i,\pi,\balpha}_{t_\ell}
 =
 \omega_n^i
 +h\sum_{j=n}^{\ell-1}b_j^i
 +\sum_{j=n}^{\ell-1}\sigma_j^i\Delta W_{j+1}^i.
\]
Hence, by Cauchy--Schwarz for the drift sum and the discrete
martingale maximal inequality for the stochastic sum,
\begin{align*}
 M_k
 &\le
 C m_2^N(\bo)
 +Ch\sum_{j=n}^{k-1}
 \frac1N\sum_{i=1}^N
 \dbE\!\left[
   |b_j^i|^2+\|\sigma_j^i\|_F^2
 \right]\\
 &\le
 C\bigl(1+m_2^N(\bo)\bigr)
 +Ch\sum_{j=n}^{k-1}M_j,
\end{align*}
where we used \eqref{eq:C-averaged-coefficient-moment} and
$h(k-n)\le T$. Discrete Gronwall therefore yields
\[
 \sup_{\balpha^\pi\in\cA_N^\pi}
 \frac1N\sum_{i=1}^N
 \dbE\!\left[
   |X^{i,\pi,\balpha}_\cdot|_{\infty,p}^2
 \right]
 \le
 C\bigl(1+m_2^N(\bo)\bigr).
\]
\end{proof}

\subsection{Derivation of the particle rate}
We now put the explicitly defined randomised problems into the
framework of Theorem~\ref{thm:1-NM}. The action space is $\mathsf Q=\cP(\dbA)$
and the idiosyncratic noise is $(Z_{k+1},U_{k+1})$, with law
$\lambda_h\otimes\operatorname{Unif}[0,1]$. There is no common noise.
For $\nu\in\cP_1(E_k\times\mathsf Q)$, denote its history
marginal by $\nu_{E_k}$ and define
\begin{equation}\label{eq:metric-randomised-transition}
\begin{aligned}
 \widehat F_k^\pi(\omega,\nu,q,(z,u))
 &:=F_k^\pi(\omega,\nu_{E_k},\mathsf S(q,u),z)\\
 &=\omega_k+h\,b_{t_k}\bigl(\ell_{\pi,k}\omega,
                 \rho_k(\nu_{E_k}),\mathsf S(q,u)\bigr)
       +\sigma_{t_k}\bigl(\ell_{\pi,k}\omega,
                 \rho_k(\nu_{E_k})\bigr)z,
\end{aligned}
\end{equation}
\begin{equation}\label{eq:metric-randomised-reward}
 \widehat f_k^\pi(\omega,\nu,q)
 :=h\int_\dbA f_{t_k}\bigl(\ell_{\pi,k}\omega,
                        \rho_k(\nu_{E_k}),a\bigr)q(da),
 \qquad g^\pi(\eta):=g(\rho_p(\eta)).
\end{equation}
For the mean field system,
$\nu_k=\cL(H_k,Q_k)$; for the particle system,
$\nu_k^N=N^{-1}\sum_i\delta_{(H_k^i,Q_k^i)}$.
Their history marginals are precisely $\eta_k$ and $\m_{\bH_k}^N$.
Thus these transition and reward maps define exactly the two values
in \eqref{eq:C-mf-randomised-value} and
\eqref{eq:C-particle-randomised-value}. By Proposition~\ref{prop:C-identification} and
Lemma~\ref{lem:C-regularity}, these values satisfy Assumption~\ref{assum:thm1-NM}:
the mean field values are uniformly Lipschitz on
$\cP_1(E_n)$, the particle values are continuous, and the
particle second-moment bound is uniform in the grid. Theorem~\ref{thm:1-NM}
therefore gives
\[
 \bigl|\widehat U_0^{N,\pi}(\bx)
       -\widehat U_0^\pi(m_\bx^N)\bigr|
 \le C\bigl(1+m_2^N(\bx)\bigr)\,p\,N^{-1/[d(p+1)]}.
\]
Finally, \eqref{eq:C-identification} proves
\eqref{ineq1-path-dep}, completing the proof of
Lemma~\ref{lem:metric-Euler-values}.

\end{document}